\documentclass[11pt]{amsart}
\usepackage[T1]{fontenc}
\usepackage[utf8]{inputenc}
\usepackage{lmodern,amssymb,mathtools,mathrsfs}
\usepackage[margin=1.12in]{geometry}
\usepackage[expansion=false]{microtype}
\usepackage{enumitem}
\usepackage{booktabs,longtable,array}
\usepackage{xcolor}
\definecolor{CrossRef}{RGB}{0,0,115}
\definecolor{Literature}{RGB}{0,0,115}
\definecolor{WebLink}{RGB}{0,0,115}
\usepackage[unicode,bookmarksnumbered,colorlinks=true,
  linkcolor=CrossRef,citecolor=Literature,urlcolor=WebLink]{hyperref}

\makeatletter
\@ifundefined{subjclassname@2020}{%
  \@namedef{subjclassname@2020}{\textup{2020} Mathematics Subject Classification}}{}
\makeatother

\theoremstyle{plain}
\newtheorem{theorem}{Theorem}[section]
\newtheorem{prop}[theorem]{Proposition}
\newtheorem{lemma}[theorem]{Lemma}
\newtheorem{cor}[theorem]{Corollary}
\newtheorem{conjecture}[theorem]{Conjecture}
\newtheorem{mainthm}{Theorem}

\theoremstyle{definition}
\newtheorem{definition}[theorem]{Definition}
\newtheorem{example}[theorem]{Example}
\theoremstyle{remark}
\newtheorem{remark}[theorem]{Remark}
\numberwithin{equation}{section}
\setlist[enumerate]{label=\textup{(\arabic*)},leftmargin=2.2em}
\setlist[itemize]{leftmargin=1.6em}

\DeclareMathOperator{\Conf}{Conf}
\DeclareMathOperator{\Isom}{Isom}
\DeclareMathOperator{\Ric}{Ric}
\DeclareMathOperator{\Scal}{Scal}
\DeclareMathOperator{\tr}{tr}
\DeclareMathOperator{\diver}{div}
\DeclareMathOperator{\grad}{grad}
\DeclareMathOperator{\vol}{vol}
\DeclareMathOperator{\diag}{diag}
\DeclareMathOperator{\id}{id}
\DeclareMathOperator{\spann}{span}
\DeclareMathOperator{\pr}{pr}
\DeclareMathOperator{\ad}{ad}
\DeclareMathOperator{\Per}{Per}

\newcommand{\R}{\mathbb R}
\newcommand{\Z}{\mathbb Z}
\newcommand{\ComplexNumbers}{\mathbb C}
\newcommand{\dd}{\mathrm d}
\newcommand{\dV}{\mathrm{d}V}
\newcommand{\Lie}{\mathcal L}
\newcommand{\ip}[2]{\langle #1,#2\rangle}

\newcommand{\wt}{\widetilde}
\newcommand{\wh}{\widehat}
\newcommand{\pa}{\partial}
\newcommand{\Sch}{\mathsf P}        
\newcommand{\Jt}{\mathsf J}         
\newcommand{\TT}{\mathcal T}        
\newcommand{\Dt}{\mathbb D}         
\newcommand{\KK}{\mathcal K}
\newcommand{\RR}{\mathcal R}
\newcommand{\QQ}{\mathcal Q}
\newcommand{\cA}{\mathcal A}
\newcommand{\cB}{\mathcal B}
\newcommand{\cC}{\mathcal C}
\newcommand{\cF}{\mathcal F}
\newcommand{\WD}{\mathscr D}        
\newcommand{\fa}{\mathfrak a}
\newcommand{\fn}{\mathfrak n}

\newcommand{\eps}{\varepsilon}
\newcommand{\T}{\mathsf T}
\newcommand{\Mo}{\mathsf M}          
\newcommand{\ul}{\underline}
\newcommand{\arxiv}[1]{\href{https://arxiv.org/abs/#1}{arXiv:#1}}

\allowdisplaybreaks[1]
\title[Conformal transformations of Lorentzian manifolds]
{Conformal transformations of closed real analytic Lorentzian manifolds}

\author{Yijie Miao}
\address{School of Mathematics, Southeast University, Nanjing 211189, P. R. China}
\email{yijiemiao@seu.edu.cn}

\author{Bin Shen}
\address{School of Mathematics, Southeast University, Nanjing 211189, P. R. China}
\email{shenbin@seu.edu.cn}

\author{Hui Zhang}
\address{School of Mathematics, Southeast University, Nanjing 211189, P. R. China}
\email{huizhang@mail.nankai.edu.cn}

\hypersetup{
  pdfauthor={Yijie Miao, Bin Shen, Hui Zhang},
  pdftitle={Conformal transformations of closed real analytic Lorentzian manifolds},
  pdfsubject={Lorentzian Lichnerowicz conjecture},
  pdfkeywords={Lorentzian geometry, conformal group, tractor calculus, null foliation}
}

\begin{document}

\begin{abstract}
Let $(M,g)$ be a closed connected real analytic Lorentzian manifold of dimension at least
three. We prove the Lorentzian Lichnerowicz conjecture in this setting. If $(M,g)$ is
not locally conformally flat, its full conformal group preserves a smooth metric in $[g]$.
In this case we study the common zero set of a family of scalar conformal invariants
constructed from the tractor curvature. If nonempty, it is a finite disjoint union of
closed null hypersurfaces or all of $M$. In the first case we construct local conformal
vector fields along the null generators. In the second we use the holonomy of a null
foliation and a completeness theorem for the space of generators. For closed connected
smooth Brinkmann manifolds of dimension at least three, we also exhibit a Brinkmann
metric in the conformal class whose isometry group is the full conformal group.
\end{abstract}

\maketitle

\setcounter{tocdepth}{1}
{\small\tableofcontents}
\clearpage

\section{Introduction}\label{sec:intro}

\subsection{Essential conformal groups}\label{ss:essential}
Let $M$ be a closed manifold, that is, compact and without boundary, and let $g$ be a
pseudo-Riemannian metric on $M$. The \emph{conformal class} of $g$ is
\begin{equation*}
      [g]=\{\Omega^2g:\ \Omega\in C^\infty(M),\ \Omega>0\}.
\end{equation*}
A diffeomorphism $f$ of $M$ is \emph{conformal} if $f^*g=\lambda_f^2g$ with a positive function
$\lambda_f$, called the \emph{conformal factor} of $f$. The conformal maps form a group
$\Conf(M,[g])$, and $\lambda_{f_1f_2}=(\lambda_{f_1}\circ f_2)\,\lambda_{f_2}$.
In dimension at least three this is a Lie group in the $C^\infty$ topology
\cite[Ch.~IV]{Ko}.

When does a subgroup $G\subset\Conf(M,[g])$ consist of isometries of some metric $\Omega^2g\in [g]$? Since $f^*(\Omega^2g)=(\Omega\circ f)^2\lambda_f^2\,g$, this is the case if and only if there
is a positive smooth function $\Omega$ with
\begin{equation}\label{scale}
        \Omega=\lambda_f\,(\Omega\circ f)\qquad\text{for all }f\in G .
\end{equation}
If \eqref{scale} has a solution, $G$ is called \emph{inessential}. Otherwise $G$ is called
\emph{essential}. There is a simple obstruction. If $f(p)=p$, then \eqref{scale} gives
$\lambda_f(p)=1$.

For example, the dilation $x\mapsto2x$ of $\R^n$ extends to a conformal map of the round sphere
$S^n$, and its conformal factor at the fixed point $0$ is not one. Hence $\Conf(S^n)$ is essential.
For closed connected Riemannian manifolds of dimension at least two, the following theorem
characterizes this example up to conformal equivalence.

\begin{theorem}[Obata and Ferrand {\cite{Ob,Fe}}]\label{ferrandobata}
Let $(M,g)$ be a closed connected Riemannian manifold of dimension $n\ge2$. If $\Conf(M,[g])$ is essential,
then $(M,g)$ is conformally diffeomorphic to the round sphere $S^n$.
\end{theorem}

The conjecture goes back to Lichnerowicz \cite{Li}. Obata \cite{Ob} proved the result
for the identity component of the conformal group, and Ferrand \cite{Fe} proved it for
the full group. For a connected noncompact Riemannian manifold the corresponding
exceptional model in Ferrand's theorem is Euclidean space.
See also Alekseevskii \cite{Al1} on connected groups and Schoen \cite{Sc} for a different proof.
On a closed Riemannian manifold a closed subgroup of the conformal group is inessential
if and only if it is compact. Indeed, averaging the metric over a compact subgroup gives
an invariant metric in the conformal class. Conversely, the isometry group of any
Riemannian metric on a closed manifold is compact.

\subsection{Lorentzian signature}\label{ss:lorentzian}
For Lorentzian metrics the situation is different in two respects.

First, the isometry group of a closed Lorentzian manifold may be noncompact. A flat torus
$\R^n/\Z^n$ with a Lorentzian form that is preserved by an element of $\mathrm{GL}(n,\Z)$ with an eigenvalue of modulus greater than one
is an example. Thus a noncompact conformal group need not be essential. D'Ambra \cite{DA} proved
that the isometry group is compact if $M$ is simply connected and $g$ is analytic. Connected
isometry groups were studied by Adams and Stuck \cite{AS1,AS2} and
by Zeghib \cite{Zid}. See also \cite{Ze1,Ze2} for the dynamics of
isometries of closed Lorentzian manifolds.

Second, in each dimension $n\ge3$ Frances \cite{Fr1} constructed closed Lorentzian manifolds
of infinitely many topological types with essential conformal group. His examples are locally
conformally flat, meaning that $g$ is locally of the form $\Omega^2g_0$ with $g_0$ flat.
The following conjecture goes back to a question of D'Ambra and Gromov \cite[Section~7.6]{DG}.

\begin{conjecture}[Lorentzian Lichnerowicz conjecture]\label{LLC}
Let $(M,g)$ be a closed connected Lorentzian manifold of dimension $n\ge3$. If $\Conf(M,[g])$ is essential,
then $(M,g)$ is locally conformally flat.
\end{conjecture}

Neither compactness nor the signature can be dropped. Alekseevski \cite{Al2} found Lorentzian
metrics on $\R^n$ that are not locally conformally flat and admit essential flows. Frances
\cite{Fr3} constructed closed manifolds of every signature $(p,q)$ with $p,q\ge2$ that are not
locally conformally flat and have an essential conformal group. For a survey of the Riemannian
and Lorentzian cases see \cite{Fr2}. Essential conformal vector fields in arbitrary signature
are studied in \cite{KR}.

\subsection{Main results of this paper}\label{ss:results}
\begin{mainthm}\label{main}
Let $(M,g)$ be a closed connected real analytic Lorentzian manifold of dimension $n\ge3$. If $(M,g)$
is not locally conformally flat, then there is a positive smooth function $\Omega$ on $M$ such that
\begin{equation*}
        \Omega=\lambda_f\,(\Omega\circ f),\quad\forall f\in\Conf(M,[g]).
\end{equation*}
Hence $\Conf(M,[g])=\Isom(M,\Omega^2g)$. In particular, if $\Conf(M,[g])$ is essential, then $(M,g)$
is locally conformally flat.
\end{mainthm}

The theorem concerns the full conformal group. We make no assumption on its identity component or on
its group of components, which can be infinite. The function $\Omega$ is smooth. We do not claim
that it can be chosen analytic. Remark~\ref{connected} shows why $M$ is assumed to be connected.

\begin{remark}\label{dimthree}
Frances and Melnick \cite[Theorem~1.2]{FM2} proved the real analytic case in dimension
three for the identity component of the conformal group. The passage to the full group
requires an argument even when that component is trivial. In dimension three the Cotton
tensor takes the place of the Weyl tensor. There is also a difficulty with the
holonomy of a compact null leaf. Its screen has only one dimension, and we
use the action of the stabilizer of the leaf on the covering transformations
in Section~\ref{ss:rankone}.
\end{remark}

Our second result concerns a class of smooth metrics. Following \cite[Definition~1.2(1)]{MZ} we call a
Lorentzian metric with a nowhere vanishing parallel null vector field a \emph{Brinkmann metric}.
The next theorem requires neither a curvature condition nor analyticity.

\begin{mainthm}\label{brink}
Let $(M,g)$ be a closed connected smooth Lorentzian manifold of dimension $n\ge3$ with a parallel
null vector field $k\ne0$. Then there is a smooth function $\Omega>0$ such that
\begin{equation*}
     \Conf(M,[g])=\Isom(M,\Omega^2g)\qquad\text{and}\qquad\nabla^{\Omega^2g}k=0 .
\end{equation*}
\end{mainthm}

The function $\Omega$ is explicit. If the periods of the closed one-form $g(k,\cdot)$ are dense in
$\R$, then $\Omega=1$. Otherwise the integral of $g(k,\cdot)$ defines a fibration $\pi$ of $M$ over
a circle with parameter $u$. We denote by $\pi_*\dV_g$ the measure on the circle that is obtained by
integration over the fibers. Then
\begin{equation*}
       \Omega=(V\circ\pi)^{-1/(n-2)},\qquad\pi_*\dV_g=V(u)\,|\dd u| .
\end{equation*}
A conformal map need not preserve the line spanned by $k$. The proof shows that every image of $k$
under a conformal map is parallel for $\Omega^2g$.

\subsection{Earlier work}\label{ss:earlier}
Several results confirm the conjecture under additional assumptions on the group. Bader and Nevo
\cite{BN} and Frances and Zeghib \cite{FZ} studied conformal actions of simple Lie groups of large
real rank in arbitrary signature, and Frances and Melnick \cite{FM1} those of connected nilpotent Lie groups.
For a closed connected smooth Lorentzian manifold of dimension at least three,
let $G^0$ denote the identity component of the conformal group. Pecastaing \cite[Corollary~1.4]{Pe2}
proved that the manifold is locally conformally flat if $G^0$ is essential and its Lie
algebra contains a noncompact simple Lie subalgebra.

For analytic metrics more is known. Melnick and Pecastaing \cite[Theorem~1.1]{MP} proved that
$\Conf(M,[g])$ is compact if $M$ is simply connected. The result of \cite{FM2} in dimension three
was mentioned above. Recently Dumitrescu, Frances, Melnick, Pecastaing and Zeghib
\cite[Theorem~1.2]{DFMPZ} proved a local version in every dimension $n\ge3$. If a closed connected analytic Lorentzian
manifold is not conformally flat, then every conformal vector field $Y$ on it is \emph{locally
inessential}. This means that every point has a neighborhood on which $Y$ is a Killing field for
some metric in the conformal class.

The step from this statement to Theorem~\ref{main} is not formal. In \cite{DFMPZ} the metric may
depend on the vector field and on the neighborhood. In \eqref{scale} one function $\Omega$ must
serve all points and all elements of the group, including those outside of the identity component.
In fact, on the Lorentzian Hopf manifold, which is conformally flat, there is a conformal vector
field that is locally inessential near its zeros but not inessential \cite[Section~2.1]{DFMPZ}.

Brinkmann metrics go back to \cite{Br}. Mehidi and Zeghib \cite[Theorem~1.4]{MZ}
proved that closed Brinkmann manifolds are geodesically complete. Leistner and
Schliebner \cite[Theorem~B]{LS} had proved this for compact pp-waves, that is, Brinkmann
manifolds locally of the form $2\,\dd u\,\dd v+2F(u,x)\,\dd u^2+|\dd x|^2$
in coordinates adapted to the parallel field. For the dynamics of compact locally
homogeneous plane waves see \cite{HKMZ}. Mehidi \cite[Theorem~1.3]{Me} proved that the
conformal groups of closed conformal quotients of simply connected nonflat homogeneous plane waves are
inessential. Theorem~\ref{brink} contains no homogeneity assumption, but it assumes the existence of
a global parallel field for a metric in the class.

\subsection{Outline of the proof of Theorem~\ref{main}}\label{ss:outline}
Let $G=\Conf(M,[g])$ and suppose that $(M,g)$ is not locally conformally flat. We may assume that
$G$ is not compact, because otherwise an average of $f^*g$ over $G$ is an invariant metric.

\subsubsection*{Scalar invariants}
We use the family of scalar conformal invariants in Definition~\ref{scalar}.
Each nonzero member $\phi$ has weight $-a<0$ and satisfies
$\phi=\lambda_f^a\,(\phi\circ f)$. Therefore $|\phi|^{2/a}g$ is an invariant metric on
$\{\phi\ne0\}$. In Lorentzian signature all members of this family can vanish at points
where the conformal curvature is nonzero. This happens, for example, on
pp-waves with nonzero conformal curvature. Let
\begin{equation*}
        \Sigma=\{p\in M:\ \phi(p)=0\text{ for all scalar invariants }\phi\}.
\end{equation*}
To control $\Sigma$ we work with the tractor bundle $\TT$, a vector bundle of rank $n+2$ with a
parallel metric of signature $(2,n)$ and a canonical null section $X$. From the tractor curvature we
form a tensor $\KK$ of weight $-1$. For a suitable odd integer $b$ we define $T_0=\KK^{\otimes b}$
and $T_{j+1}=\Dt T_j$, where $\Dt$ is the Thomas operator. Contraction of the newest index with $X$
gives
\begin{equation*}
      \iota_XT_{j+1}=c_jT_j,\qquad c_j\ne0 .
\end{equation*}
In particular $T_{j+1}$ determines all previous tensors. If $\Sigma=\varnothing$, a finite sum of
powers of scalar invariants gives $\Omega$, see \eqref{emptyscale}. If $p\in\Sigma$, the
Hilbert--Mumford criterion applies to the tuples $(X,T_0,\dots,T_s)(p)$. We use it for all $s$ and
obtain a unique null line $\ell_p\subset X(p)^\perp$, distinct from $\R X(p)$, with
respect to which all $T_j(p)$ have positive degree. Its projection is a null line
$L_p\subset T_pM$. We show that the hyperplanes $L_p^\perp$
are tangent to analytic null hypersurfaces. It follows that $\Sigma$ is empty, or a finite union of
closed null hypersurfaces, or equal to $M$.

\subsubsection*{Closed null hypersurfaces}
Let $N$ be a component of $\Sigma\ne M$, defined by $u=0$. Along $N$ there are coordinates $(x,v)$,
$x\in\R^{n-2}$, such that the null generators are the $v$-lines. Changes of coordinates and
conformal maps have the form
\begin{equation*}
      \wt x=\Mo(x),\qquad\wt v=cB(x)v+q(x),
\end{equation*}
where $\Mo$ is a M\"obius transformation with factor $B$ and $c$ is constant. A scalar invariant has
an expansion $\phi=u^r(s+O(u))$ with
\begin{equation*}
      s=c^{-r}B^{a+r}\,(\wt s\circ f),
\end{equation*}
and $s$ is a polynomial in $v$. This controls the distortion of $\Mo$ and leads to a dichotomy.
Either the transverse holonomy along the generators is uniformly bounded, or there is an attracting
closed generator, and then the return map shows that $G$ is compact. In the first case we compare
the curvature along a complete generator with its parallel translates. This produces commuting local
conformal vector fields $E_y$ with
\begin{equation*}
     E_y|_N=\ip y{\bar X}\,\pa_v,\qquad h(E_y,E_{y'})=u^2\ip y{y'}+O(u^3),
\end{equation*}
where $y$ runs through a space $\cA$ with a bilinear form. If this form is Lorentzian, we divide by
the fields and obtain a Riemannian metric with a singularity of a standard form at $u=0$. If it is
degenerate, we use the rescaling $(u,x,v)\mapsto(\eps u,x,v/\eps)$. In both cases we find an
invariant metric that is smooth across $N$.

\subsubsection*{The null foliation}
If $\Sigma=M$, there is a foliation by null hypersurfaces. The conformal class contains locally the
metrics
\begin{equation*}
      h=\rho^2g=2\,\dd u\big(\dd v+A_i(u,x)\dd x^i+(b(u,x)v+F(u,x))\dd u\big)+|\dd x|^2 .
\end{equation*}
Conformal maps act by $\wt u=U(u)$ and $\wt x=B(u)O(u)x+c(u)$. We put $t=U'$. A curvature array
$\cC$ and its derivatives in $x$ satisfy
\begin{equation*}
       \pa^j\cC=B^{\,j+\kappa}\,t^{\,\varsigma}\,\pi_j(O)\big((\pa^j\wt\cC)\circ f\big)
\end{equation*}
with fixed exponents $\kappa,\varsigma$. We expand $\pa^j\cC$ in $u$ at each leaf. If on every leaf
some first coefficient is not a polynomial in $x$, we compare two ranges of orders $j$ and get
$\Omega$. If there is a compact leaf with polynomial coefficients and a noncompact stabilizer, we show that
its holonomy is trivial. We interpolate the deck transformations of its universal
cover by formal one-parameter groups. When $n=3$, nontrivial normal holonomy
would force the lifts of the stabilizer to act formally on $(u,x)$ by a single
one-parameter group. This would bound their differentials at a single
source point after choosing the lifts, and imply compactness. Trivial holonomy gives a fibration over a circle.
The action on the circle then gives
$\Omega$. In the remaining case one derivative $\pa^d\cC$ has no zero and $\pa^{d+1}\cC=0$. Then
\begin{equation*}
       t=B^{-q},\qquad q=\frac{d+\kappa}\varsigma\ge0,
\end{equation*}
and there is an invariant Weyl connection with a one-form $\beta$. By comparing paths in the leaves
with their images under $G$ we control the integrals of $\beta$.
When the factors are uniformly bounded, an integral formula shows
that almost every leaf has a complete transverse space. For $q>0$ this contradicts the existence of
contracting holonomy. For $q=0$ we show that $\beta=b_*\alpha+\dd w_0$ with a closed invariant form
$\alpha$, and $\Omega=e^{w_0}$.

\subsubsection*{Completeness}
The following estimate is used in Sections~\ref{sec:radius} and~\ref{sec:complete}. Let $\mathsf Q$
be a manifold with a local diffeomorphism $x\colon\mathsf Q\to\R^m$. Let $\delta(q)$ be the largest
radius of a ball about $x(q)$ on which $x$ has an inverse through $q$. If $\delta<\infty$, then
\begin{equation*}
       \Delta\,\delta^{-a}\ge a(a+2-m)\,\delta^{-a-2}\qquad(a>0).
\end{equation*}
The inequality holds in the sense of distributions. In Section~\ref{sec:radius} a vector density constructed from $\delta^{-a}$
has an additional divergence term controlled by time averages. In
Section~\ref{sec:complete} the correction cancels under changes of
charts, and testing the divergence against one forces the radius
to be infinite almost everywhere.

\medskip
Table~\ref{tab:cases} lists the cases and the resulting functions $\Omega$.

\begin{table}[ht]
\caption{The cases in the proof of Theorem~\ref{main}.}\label{tab:cases}
\small
\begin{tabular}{@{}llll@{}}
\toprule
Case & Objects used & Function $\Omega$ & Sections\\
\midrule
$\Sigma=\varnothing$ & scalar invariants $\phi_i$ & \eqref{emptyscale} & \ref{sec:zero}\\
$\varnothing\ne\Sigma\ne M$, Lorentzian type & quotient metric $\gamma$ & \eqref{lorgerms}, \eqref{gluedscale} & \ref{sec:normal}--\ref{sec:tube}\\
$\varnothing\ne\Sigma\ne M$, degenerate type & rescaling at $N$ & \eqref{deggerms}, \eqref{polygerms}, \eqref{gluedscale} & \ref{sec:radical}--\ref{sec:remove}\\
$\Sigma=M$, a nonpolynomial $\psi_j$ on every leaf & arrays $\pa^j\cC$ & $\rho S$, see \eqref{twosumsC} & \ref{sec:walker}, \ref{sec:lead}\\
$\Sigma=M$, an exceptional leaf & fibration over $\R/\Z$ & $e^w\varrho_1^{1/n}$ & \ref{sec:cover}--\ref{sec:circle}\\
$\Sigma=M$, $\pa^{d+1}\cC=0\ne\pa^d\cC$, $q>0$ & Weyl connection & fibration or $\rho S$ & \ref{sec:weyl}--\ref{sec:complete}\\
$\Sigma=M$, $\pa^{d+1}\cC=0\ne\pa^d\cC$, $q=0$ & $\beta=b_*\alpha+\dd w_0$ & $e^{w_0}$ & \ref{sec:periods}\\
\bottomrule
\end{tabular}
\end{table}

\subsection{Organization of the paper}\label{ss:organization}
In Section~\ref{sec:prelim}, we recall the basic properties of conformal maps
and the standard tractor bundle. In Section~\ref{sec:zero}, we introduce the
scalar conformal invariants and their common zero set $\Sigma$. If
$\Sigma=\varnothing$, we construct an invariant metric directly from these
invariants. Otherwise, we associate a null line to each point of $\Sigma$.
In Section~\ref{sec:analytic}, we show that a nonempty proper $\Sigma$ is a finite
disjoint union of closed null hypersurfaces. When $\Sigma=M$, we obtain a
foliation of $M$ by null hypersurfaces.

In Sections~\ref{sec:normal}--\ref{sec:remove}, we treat the case
$\varnothing\ne\Sigma\ne M$. In Section~\ref{sec:radius}, we prove a completeness
theorem for the space of generators, and apply this theorem again in
Sections~\ref{sec:lead} and~\ref{sec:circle}.

We turn to the case $\Sigma=M$ in Section~\ref{sec:walker}, where we obtain a local
normal form for the metric in a suitable scale. In Section~\ref{sec:lead}, we study
the first nonzero normal coefficients along the leaves. In
Sections~\ref{sec:cover} and~\ref{sec:formal}, we prove that every exceptional leaf
has trivial holonomy. In Section~\ref{sec:circle}, we use the resulting fibration
over the circle to construct an invariant metric whenever such a leaf exists.
In Sections~\ref{sec:weyl}--\ref{sec:periods}, we use an invariant Weyl
connection to settle the remaining case and complete the proof of Theorem~\ref{main}.
We give the main arguments specific to dimension three in
Sections~\ref{ss:arrays}, \ref{ss:rankone} and~\ref{ss:affine}.

In Section~\ref{sec:brink}, we prove Theorem~\ref{brink} independently of
Theorem~\ref{main}.

\subsection{Notation}\label{ss:notation}
Throughout the paper, \emph{smooth} means $C^\infty$ and \emph{analytic} means real
analytic. We put $n=\dim M$ and $m=n-2$ (Section~\ref{sec:prelim}). We write $a\asymp b$ if
$C^{-1}b\le a\le Cb$ for a uniform constant $C>0$.

A nonzero vector $v$ is \emph{null} if $g(v,v)=0$. A subspace is \emph{totally
isotropic} if the metric vanishes on it. For a null line $L$ in a Lorentzian vector
space, $L^\perp/L$ is positive definite. Let $k,l$ be null vectors with $\ip kl=1$.
A \emph{boost} sends $k$ to $tk$ and $l$ to $t^{-1}l$ for some $t>0$ and fixes
$\{k,l\}^\perp$ pointwise. A \emph{null rotation} has the form
\begin{equation*}
   k\mapsto k,\qquad e\mapsto e-\ip ez\,k\quad(e\perp k,l),\qquad l\mapsto l+z-\tfrac12\ip zz\,k\qquad(z\perp k,l).
\end{equation*}
A \emph{homothety} is a conformal map with constant conformal factor.
A \emph{similarity} of $\R^m$ is a map $x\mapsto BOx+x_0$ with $B>0$ and $O\in O(m)$.
A \emph{germ} along a subset is represented by an object defined near the subset.
Two representatives define the same germ if they agree on a neighborhood of the subset.

\begingroup
\setlist[itemize]{label=$\bullet$,leftmargin=1.6em,nosep,topsep=3pt}
For tensors and conformal maps on $(M,g)$, we use the following notation.
\begin{itemize}
\item $\sharp$ and $\flat$ denote the musical isomorphisms, $\iota$ denotes contraction,
$\Lie$ the Lie derivative and $A^\T$ the transpose of $A$.
\item $\lambda_f$ is the conformal factor of $f$ and $\xi_f=\dd\log\lambda_f$,
as in \eqref{system}.
\item $\Sch$, $W$ and $C$ are the Schouten, Weyl and Cotton tensors, respectively
(Section~\ref{ss:conv}).
\end{itemize}

We write tractors in the splitting determined by $g$.
\begin{itemize}
\item $\TT$ is the standard tractor bundle. We write $X=(0,0,1)$, $Y=(1,0,0)$
and $Z(v)=(0,v^\flat,0)$ (Section~\ref{ss:tractors}).
\item $Q_f$ is the action of $f$ on tractors, and $\Theta_u$ generates the null
rotation $\exp(\Theta_u)$, as in \eqref{natural} and \eqref{Theta}.
\item $\RR$ denotes the tractor curvature \eqref{curvT}, and $\KK$ the tensor
obtained by converting its form indices to tractor indices as in \eqref{Kdef}.
\item $\Dt$ is the Thomas operator \eqref{thomas}. For a fixed odd integer
$b>(n-2)/2$, we put $T_0=\KK^{\otimes b}$ and $T_{j+1}=\Dt T_j$
(Definition~\ref{Tj}).
\item $\nu_\ell$ and $\nu_E$ denote the degrees with respect to a null line $\ell$
and a totally isotropic plane $E$, respectively (Definition~\ref{degreedef}).
\item $\Sigma$ is the common zero set of the scalar conformal invariants
of Definition~\ref{scalar}.
\end{itemize}

At each point of $\Sigma$, we denote by $\ell\subset X^\perp$ the null line of
Proposition~\ref{line}, by $L\subset TM$ its image and by $H$ the hyperplane
$L^\perp$ (Section~\ref{ss:curvcons}). Along a null hypersurface $N$ tangent to $H$,
we use the following notation.
\begin{itemize}
\item $\QQ=\ell^\perp/\ell$ is the flat bundle over $N$ in \eqref{Qbundle},
and $\bar X$ is the class of $X$ in $\QQ$.
\item $K=Z(k)$ is a local parallel generator of $\ell$. In an adapted chart,
$k=\pa_v$ and $\theta=h(k,\cdot)$ is the conormal (Section~\ref{ss:adapted}).
\item $\Mo$ is the M\"obius transformation in \eqref{mob}, $B$ its conformal
factor, and $c$ and $q$ are given by $\wt v=cB(x)v+q(x)$.
\item $\Lambda(p,t)$ is the transverse multiplier of the generator flow on $TN/L$
in \eqref{coc}.
\item $A_E$ is the infinitesimal action of a conformal vector field $E$ on
tractors \eqref{kill}.
\item $\cA\subset\QQ$ is the parallel subbundle whose local parallel sections
$y$ parametrize the vertical fields $E_y$ (Proposition~\ref{vertical}).
\item $\mathsf Q$ denotes the space of generators of $\wt N$, the universal cover of $N$
(Section~\ref{ss:setting}). We denote its radius function by $\delta$
(Section~\ref{ss:radius}).
\end{itemize}

When $\Sigma=M$, we write $\cF$ for the null foliation tangent to $H$
(Section~\ref{sec:walker}). In Walker charts we use the following notation.
\begin{itemize}
\item $\rho$ determines the scale $h=\rho^2g$, and $A$, $b$ and $F$ are the
coefficients in \eqref{walkform}.
\item $B$, $O$, $t$ and $K$ describe a conformal map in \eqref{wchange}.
Here $P=BO$, $t=U'$ and $K=B^2/t$.
\item $\cC$ is the curvature array in \eqref{arrays}, $\cC_j=\pa^j\cC$ its
array of derivatives in $x$, and $\kappa$ and $\varsigma$ the exponents in
\eqref{arraylaw}.
\item For $\cC_j\not\equiv0$, we write $Z_j$ for the union of the leaves
on which $\cC_j$ vanishes identically. Along a given leaf, $r_j$ is the normal order of
vanishing of $\cC_j$ and $\psi_j$ its first nonzero normal coefficient
(Section~\ref{ss:leadcoef}).
\item $\alpha$ and $\beta$ are the global one-forms in \eqref{alpha} after
the normalization of Section~\ref{ss:weylnorm}, and $\WD$ is the Weyl connection
in \eqref{WDdef}.
\end{itemize}
\endgroup

\section{Preliminaries}\label{sec:prelim}

From here to the end of Section~\ref{sec:periods} we assume that $(M,g)$ is a closed connected real
analytic Lorentzian manifold of dimension $n\ge3$ which is not locally conformally flat.
We put
\begin{equation*}
   G=\Conf(M,[g]),\qquad m=n-2\ge1 .
\end{equation*}
The signature is $(-,+,\dots,+)$. Bounds and lengths without further comment refer to a fixed
auxiliary Riemannian metric on $M$. We write $a\asymp b$ if $C^{-1}b\le a\le Cb$ with a constant
$C>0$ that does not depend on the parameters under discussion. Volumes are taken with respect to
densities, so no orientation of $M$ is needed.

\subsection{Curvature conventions}\label{ss:conv}
Let $\nabla$ be the Levi-Civita connection of $g$ and
\begin{equation*}
 R(U,V)=[\nabla_U,\nabla_V]-\nabla_{[U,V]},\qquad R_{abcd}=g(R(e_c,e_d)e_b,e_a),\qquad
 \Ric_{bd}=g^{ac}R_{abcd}.
\end{equation*}
The \emph{Schouten tensor} $\Sch$, its trace $\Jt$ and the \emph{Cotton tensor} $C$ are
\begin{equation*}
 \Jt=\frac{\Scal}{2(n-1)},\qquad \Sch=\frac{1}{n-2}\,({\Ric}-\Jt g),\qquad
 C_{aij}=\nabla_i\Sch_{ja}-\nabla_j\Sch_{ia}.
\end{equation*}
The \emph{Weyl tensor} $W$ is defined by
\begin{equation}\label{decomp}
 R_{abcd}=W_{abcd}+g_{ac}\Sch_{bd}+g_{bd}\Sch_{ac}-g_{ad}\Sch_{bc}-g_{bc}\Sch_{ad}.
\end{equation}
For $n\ge4$ the metric $g$ is locally conformally flat if and only if $W=0$
\cite[Theorem~1.165]{Be}, \cite[Section~2]{GN}. For $n=3$ the Weyl tensor is identically
zero, since the space of algebraic curvature tensors has dimension six and
the Schouten part of \eqref{decomp} already has this dimension. In this case
the obstruction is $C$, which differs by a sign from the convention in
\cite[Section~4.1]{FM2}. We recall the argument below.

Let $\wt g=e^{2\omega}g$ and $\Upsilon=\dd\omega$. The connection and the Schouten tensor change by
\begin{equation}\label{confchange}
 \begin{split}
 \wt\nabla_UV&=\nabla_UV+\Upsilon(U)V+\Upsilon(V)U-g(U,V)\Upsilon^\sharp,\\
 \wt\Sch&=\Sch-\nabla\Upsilon+\Upsilon\otimes\Upsilon-\tfrac12|\Upsilon|_g^2\,g .
 \end{split}
\end{equation}
Let $f$ be a conformal map, $f^*g=\lambda_f^2g$, and put $\xi_f=\dd\log\lambda_f$. Then
$f\colon(M,\lambda_f^2g)\to(M,g)$ is an isometry. Hence \eqref{confchange} with
$\omega=\log\lambda_f$ gives
\begin{equation}\label{system}
 \begin{split}
 (\nabla Df)(U,V)&=Df\big(\xi_f(U)V+\xi_f(V)U-g(U,V)\xi_f^\sharp\big),\\
 \nabla\xi_f&=\Sch-f^*\Sch+\xi_f\otimes\xi_f-\tfrac12|\xi_f|_g^2\,g .
 \end{split}
\end{equation}
Thus the triple $(f,Df,\xi_f)$, which is equivalent to the two-jet of $f$, solves a closed system of
first order. Along radial segments in an analytic chart this is an ordinary differential equation
that depends analytically on the endpoint. Therefore conformal maps of analytic metrics are
analytic.

\subsection{Compactness in the conformal group}\label{ss:compact}
We give $G$ the $C^\infty$ topology. The next lemma is the usual properness of the action on the
Cartan bundle.

\begin{lemma}\label{twojets}
Let $p_i\in M$ and $f_i\in G$. If
\begin{equation}\label{compactness}
   Df_i(p_i),\qquad Df_i(p_i)^{-1},\qquad \xi_{f_i}(p_i)
\end{equation}
are bounded, then $(f_i)$ has a subsequence that converges in $G$.
\end{lemma}
\begin{proof}
For $n\ge3$ the conformal structure determines a parallelism on its Cartan bundle
$\mathfrak B\to M$, a subbundle of the bundle of two-frames. See
\cite[Proposition~1.6.4 and Theorem~1.6.7]{CS} and, in Lorentzian signature,
\cite[Theorem~3.1 and the discussion following it]{MP}. An element
$f\in G$ acts on $\mathfrak B$ through $(f,Df,\xi_f)$. It preserves the parallelism, hence also the
Riemannian metric on $\mathfrak B$ for which the parallelism is orthonormal. Let $\delta$ be the
distance of this metric. Choose $b_i\in\mathfrak B$ over $p_i$ in a fixed compact set. By
\eqref{compactness} the points $f_ib_i$ also lie in a compact set. After passing to a subsequence,
$b_i\to b$ and $f_ib_i\to b'$. Since $\mathfrak B$ has finitely many components, we may also assume
that all $f_i$ permute them in the same way. Then
\begin{equation*}
        \delta(f_ib,f_ib_i)=\delta(b,b_i)\longrightarrow0,\qquad\text{so}\qquad f_ib\longrightarrow b' .
\end{equation*}
Restrict to the connected component through $b$ and compose on the left
with $f_{i_0}^{-1}$ for a fixed index in this subsequence. The resulting
automorphisms of the parallelism preserve this component and their
values at $b$ converge within it. The closed evaluation embedding for a
connected absolute parallelism \cite[Theorem~I.3.2]{Ko} gives convergence
of the automorphisms and their inverses there. Right translations of this
component cover $\mathfrak B$, since the base is connected. Equivariance
therefore gives convergence on the whole bundle. The limits descend to
inverse diffeomorphisms, conformal by the first-order equation. So the
subsequence converges in $G$.
\end{proof}

In particular $G$ is a Lie group with countably many components. If $G$ is compact with normalized
Haar measure $\mu$, then
\begin{equation*}
     \int_Gf^*g\,\dd\mu(f)=\Big(\int_G\lambda_f^2\,\dd\mu(f)\Big)g
\end{equation*}
is an invariant metric in $[g]$. \emph{We assume from now on that $G$ is not compact.}

\subsection{Finite index subgroups and finite covers}\label{ss:finite}
Several times we replace $G$ by a closed subgroup $G_1$ of finite index. This is harmless. If $G_1$
preserves $g_1\in[g]$, then $f^*g_1$ depends only on the coset $G_1f$, and
\begin{equation}\label{cosetaverage}
      g_2=\sum_{G_1f\,\in\,G_1\backslash G}f^*g_1\in[g]
\end{equation}
is preserved by $G$.

We also pass to double covers in order to orient a null line bundle. Let $\pi\colon\wh M\to M$ be
such a cover. Every $f\in G$ has a canonical lift $\wh f$, which preserves the tautological
orientation. If the lifts preserve $\wh\Omega^2\pi^*g$, then
\begin{equation*}
     \Omega^2(p)=\sum_{\wh p\in\pi^{-1}(p)}\wh\Omega^2(\wh p)
\end{equation*}
defines a metric $\Omega^2g$ preserved by $G$, because $\wh f$ maps the fiber over $p$ onto the
fiber over $f(p)$. If $\wh M$ is not connected, we first restrict to the stabilizer of a component.
The canonical lift is continuous. Convergence of a subsequence of lifts
and their inverses gives convergence of the same subsequence downstairs,
as one sees in evenly covered neighborhoods. The limit upstairs is the
canonical lift of the limit downstairs. Thus the lifting homomorphism
is a closed embedding, and a closed noncompact subgroup remains closed
and noncompact.

\subsection{Standard tractors}\label{ss:tractors}
We recall the tractor calculus of \cite{BEG,CG}. Our formulas follow \cite[(8)--(9)]{GP} and \cite[(3.2)--(3.7)]{GN}, with the conventions above.

A metric $g$ in the conformal class identifies the \emph{standard tractor bundle} $\TT$ with
$\R\oplus T^*M\oplus\R$. We write its elements as triples $(\sigma,\mu,\tau)$ and call this
identification the \emph{splitting} given by $g$. A metric that is used in this way is also called a
\emph{scale}. We say that a formula holds \emph{in the scale} $g$ if tractors are written in the
splitting of $g$. The tractor metric and the tractor connection are
\begin{equation}\label{tractorconn}
 |(\sigma,\mu,\tau)|^2=2\sigma\tau+|\mu|_g^2,\qquad
 \nabla_v\begin{pmatrix}\sigma\\ \mu\\ \tau\end{pmatrix}
  =\begin{pmatrix}
    v\sigma-\mu(v)\\
    \nabla_v\mu+\sigma\,\Sch(v,\cdot)+\tau\,g(v,\cdot)\\
    v\tau-\ip{\Sch(v,\cdot)}{\mu}_g
   \end{pmatrix}.
\end{equation}
The metric has signature $(2,n)$ and is parallel. In the splitting of $\wt g=e^{2\omega}g$ the same
element has the components
\begin{equation}\label{splitchange}
 \big(e^{\omega}\sigma,\ e^{\omega}(\mu+\sigma\Upsilon),\
  e^{-\omega}(\tau-\ip{\Upsilon}{\mu}_g-\tfrac12|\Upsilon|_g^2\sigma)\big),\qquad \Upsilon=\dd\omega .
\end{equation}
Let $v^\flat=g(v,\cdot)$ and put
\begin{equation*}
      X=(0,0,1),\qquad Z(v)=(0,v^\flat,0),\qquad Y=(1,0,0).
\end{equation*}
Then $\ip XY=1$, $\ip{Z(v)}{Z(w)}=g(v,w)$, and all other products vanish. From \eqref{tractorconn},
\begin{equation}\label{frameder}
  \nabla_vX=Z(v),\qquad \nabla_vZ(w)=Z(\nabla_vw)-g(v,w)Y-\Sch(v,w)X,\qquad
  \nabla_vY=Z(\Sch(v,\cdot)^\sharp).
\end{equation}
By \eqref{splitchange} the line $\R X$ and the hyperplane $X^\perp$ do not depend on the splitting,
and $X^\perp/\R X\cong TM$ up to the choice of a scale.

\begin{definition}\label{weight}
A tractor tensor field $T=T^{g}$, defined for each metric in the class, has \emph{weight} $w$ if
$T^{e^{2\omega}g}=e^{w\omega}T^{g}$. Here the bundles are identified by \eqref{splitchange}.
\end{definition}

For example $X$ has weight $1$. We raise and lower tractor indices with the tractor metric.

\subsubsection*{Curvature}
The tractor curvature is a two-form $\RR$ with values in the skew endomorphisms of $\TT$. It does
not depend on the splitting. In terms of $W$ and $C$,
\begin{equation}\label{curvT}
\begin{gathered}
 \RR(u,v)X=0,\qquad \ip{\RR(u,v)Z(c)}{Z(a)}=W(u,v,a,c),\\
 \ip{\RR(u,v)Y}{Z(a)}=C(a;u,v),
\end{gathered}
\end{equation}
where $C(a;u,v)=C_{kij}a^ku^iv^j$. We insert the two form indices into tractor slots. For $A\in\TT$
let $\ul A\in TM$ be the vector dual to its middle component. Then
\begin{equation}\label{Kdef}
 \KK(A,B,A')=\ip XA\,\RR(\ul B,\ul{A'})+\ip XB\,\RR(\ul{A'},\ul A)+\ip X{A'}\,\RR(\ul A,\ul B)
\end{equation}
defines a tractor tensor $\KK$ with five slots. The first three are the arguments $A,B,A'$, the last
two belong to the endomorphism. A change of splitting adds multiples of $\Upsilon^\sharp$ to $\ul
A$. These cancel in \eqref{Kdef} by skew-symmetry. Since $X$ has weight $1$ and $\ul A$ scales by
$e^{-\omega}$, the tensor $\KK$ has weight $1-2=-1$. Moreover
\begin{equation}\label{Kval}
      \KK(Y,Z(u),Z(v))=\RR(u,v).
\end{equation}
In dimension three \eqref{curvT} and \eqref{splitchange} show that $C$ as a
covariant three-tensor is independent of the scale. If $C=0$ on a ball,
then $\RR=0$ there. Near any point take a parallel null tractor with value
$Y$ at that point. Its top slot $\sigma$ is positive after shrinking the
ball. In the scale $\sigma^{-2}g$ the top slot is one, the middle slot
vanishes by parallelism, and the bottom slot vanishes by nullity. The
middle equation of \eqref{tractorconn} gives $\Sch=0$, hence this metric
is flat. Conversely a flat scale gives $\RR=0$. Thus in every dimension
under consideration $\KK$ cannot vanish identically.

\subsubsection*{Conformal maps}
A conformal map $f$ induces an isometry $Q_f\colon\TT_p\to\TT_{f(p)}$. In the splitting of $f^*g$ at
$p$ and of $g$ at $f(p)$ it is $(\sigma,\mu,\tau)\mapsto(\sigma,(Df^{-1})^*\mu,\tau)$. A natural
tensor $T$ of weight $w$ therefore satisfies
\begin{equation}\label{natural}
   T(f(p))=\lambda_f(p)^w\,Q_fT(p),\qquad\text{in particular}\qquad Q_fX(p)=\lambda_f(p)^{-1}X(f(p)).
\end{equation}
For $u\in T_pM$ define the skew endomorphism $\Theta_u$ of $\TT_p$ by
\begin{equation}\label{Theta}
     \Theta_uY=Z(u),\qquad \Theta_uZ(z)=-g(u,z)X,\qquad \Theta_uX=0 .
\end{equation}
The maps $\Theta_u$ commute, and $\exp(\Theta_u)(\sigma,\mu,\tau)=(\sigma,\mu+\sigma
u^\flat,\tau-\mu(u)-\tfrac12|u|^2\sigma)$. Comparing with \eqref{splitchange} we get, in the
splitting of $g$ at both ends,
\begin{equation}\label{Qf}
 \begin{gathered}
  Q_f=\delta_f\circ\exp(\Theta_{u}),\qquad u=\xi_f(p)^\sharp,\qquad \lambda=\lambda_f(p),\\
  \delta_f\colon\quad Y\mapsto\lambda Y,\qquad Z(z)\mapsto\lambda^{-1}Z(Df\,z),\qquad X\mapsto\lambda^{-1}X .
 \end{gathered}
\end{equation}

\subsection{The Thomas operator and the tensors \texorpdfstring{$T_j$}{Tj}}\label{ss:Tj}
Let $T$ be a tractor tensor field of weight $w$. The \emph{Thomas operator} $\Dt$ adds one tractor
slot and lowers the weight by one. In the splitting of $g$,
\begin{equation}\label{thomas}
 \Dt T=\begin{pmatrix}
  (n+2w-2)\,w\,T\\
  (n+2w-2)\,\nabla T\\
  -(\nabla^a\nabla_a+w\Jt)\,T
 \end{pmatrix},
\end{equation}
where $\nabla$ is the Levi-Civita connection coupled to the tractor connection. The result does not depend on the splitting \cite{BEG,GP}. The three rows are the coefficients of $Y$, $Z$ and
$X$ in the new slot.

\begin{definition}\label{Tj}
Fix an odd integer $b>(n-2)/2$. Put
\begin{equation*}
  T_0=\KK^{\otimes b},\qquad T_{j+1}=\Dt T_j,\qquad w_j=b+j,\qquad
  c_j'=n-2-2w_j,\qquad c_j=-w_jc_j' .
\end{equation*}
\end{definition}
For $n=3$ we may take $b=1$, in which case $c'_j=-1-2j$.

Thus $T_j$ has weight $-w_j$ and $5b+j$ slots, and $c_j'<0<c_j$ for every $j\ge0$. Let $\iota_A$
denote contraction of the newest slot with $A\in\TT$. The first two rows of \eqref{thomas} read
\begin{equation}\label{rec}
      \iota_XT_{j+1}=c_jT_j,\qquad \iota_{Z(v)}T_{j+1}=c_j'\,\nabla_vT_j .
\end{equation}
These two identities are used throughout. The first recovers $T_j$ from $T_{j+1}$. The second
recovers all first derivatives of $T_j$.

\begin{lemma}\label{nonzero}
For every $p\in M$ there is $j$ with $T_j(p)\ne0$. If $T_j(p)\ne0$, then $T_{j+r}(p)\ne0$ for all
$r\ge0$.
\end{lemma}
\begin{proof}
The second claim follows from the first identity in \eqref{rec}. Suppose that $T_j(p)=0$ for all
$j$. By \eqref{rec} all covariant derivatives of all $T_j$ vanish at $p$, by induction on the order.
In particular $T_0=\KK^{\otimes b}$ vanishes to infinite order. The first nonzero Taylor term of
$\KK^{\otimes b}$ is the $b$-th tensor power of the first nonzero Taylor term of $\KK$. Therefore
$\KK$ vanishes to infinite order at $p$. Analyticity and connectedness give
$\KK\equiv0$, contrary to \eqref{Kval} and the curvature criterion above.
\end{proof}

\subsection{Degrees}\label{ss:degree}
Let $V$ be a real vector space with a nondegenerate symmetric product and let $\ell=\R k\subset V$
be a null line. Choose a null vector $k^*$ with $\ip k{k^*}=1$. Give $k$ degree $1$, give $k^*$
degree $-1$, and give $\{k,k^*\}^\perp$ degree $0$. This defines a grading on every tensor power of
$V$.

\begin{definition}\label{degreedef}
For a tensor $T\ne0$ on $V$, with all indices raised, $\nu_\ell(T)$ is the least degree of a nonzero
homogeneous component of $T$. We put $\nu_\ell(0)=+\infty$. If $E\subset V$ is a totally isotropic
plane, choose a dual isotropic plane $E^*$, give $E,E^*$ and $(E\oplus E^*)^\perp$ the degrees
$1,-1,0$, and define $\nu_E(T)$ in the same way. We write $\nu_k$ for $\nu_{\R k}$.
\end{definition}

The number $\nu_\ell(T)$ only depends on the filtration $0\subset\ell\subset\ell^\perp\subset V$, so
it does not depend on the choice of $k^*$. The same holds for $\nu_E$. For fixed $d$ the condition
$\nu_\ell(T)\ge d$ is closed in $(\ell,T)$. If $E=\spann(k,z)$ and dual vectors are chosen for $k$
and $z$ simultaneously, then the $E$-degree of a monomial is the sum of its $k$-degree and its
$z$-degree.

For $\ell=\R X$ the vectors $X,Z(v),Y$ have degrees $1,0,-1$.

\begin{lemma}\label{degree}
For all $j,r\ge0$ and all $p\in M$,
\begin{align}
   \nu_X(T_j)&\ge b-j, \label{degX}\\
   \nu_E(T_{j+r}(p))&\le\nu_E(T_j(p))-r\qquad\text{if }T_j(p)\ne0\text{ and }X(p)\in E .\label{degE}
\end{align}
In \eqref{degE} $E\subset\TT_p$ is a null line or a totally isotropic plane.
\end{lemma}
\begin{proof}
By \eqref{Kdef} and \eqref{curvT} every term of $\KK$ contains $X$ in one of the first three slots
and has no factor $Y$. Hence $\nu_X(\KK)\ge1$ and $\nu_X(T_0)\ge b$. By \eqref{frameder} a covariant
derivative lowers a bound for the $X$-degree by at most one. In \eqref{thomas} the new factors
$Y,Z,X$ have degrees $-1,0,1$ and come with $0,1,2$ derivatives. Thus if $\nu_X(T)\ge d$
on an open set, then $\nu_X(\Dt T)\ge d-1$ on the same set. Induction gives \eqref{degX}.

For \eqref{degE}, $T_j$ is a nonzero multiple of the contraction of $T_{j+r}$ with $X$ in $r$ slots.
As $X\in E$, each contraction removes a factor from $E^*$, which has degree $-1$. Thus a component
of $T_j$ of degree $d$ comes from a component of $T_{j+r}$ of degree $d-r$.
\end{proof}

\subsection{An elimination lemma}\label{ss:elimination}
The following elementary fact will be used twice, in Lemma~\ref{fixedjet} and in
Proposition~\ref{vertical}.

Let $\mathcal E=\prod_{j\ge0}E_j$ be a product of finite-dimensional graded vector spaces. Let
$\mathfrak v$ be a finite-dimensional vector space. Suppose that every $u\in\mathfrak v$ acts on
$\mathcal E$ by a linear map $A_u$, linear in $u$, such that
\begin{enumerate}[label=\textup{(\alph*)}]
\item each component of $A_uT$ depends on finitely many components of $T$;
\item $A_u$ raises the degree by one;
\item $A_uA_{u'}=A_{u'}A_u$.
\end{enumerate}
Let $T=(T_j)\in\mathcal E$ have components of degree at least $i_0$ only. Since the degrees in $E_j$
are bounded above, each component of $\exp(A_u)T=\sum_kA_u^kT/k!$ is a finite sum. We call a family
in $\mathcal E$ bounded if each of its components is bounded.

\begin{lemma}\label{elimination}
Let $\mathfrak u\subset\mathfrak v$ be a subset such that $\{\exp(A_u)T:u\in\mathfrak u\}$ is
bounded. Then the elements of $\mathfrak u$ stay at bounded distance from the subspace
$\{u\in\mathfrak v:A_uT=0\}$.
\end{lemma}
\begin{proof}
Let $T^{(i)}$ be the part of $T$ of degree $i$. Put $\mathfrak v_0=\mathfrak v$ and
\begin{equation*}
   \mathfrak v_i=\{u\in\mathfrak v:\ A_uT^{(i_0)}=\dots=A_uT^{(i_0+i-1)}=0\}.
\end{equation*}
These subspaces decrease, and $\mathfrak v_i=\{u:A_uT=0\}$ for large $i$. For $u\in\mathfrak v_i$
the part of $\exp(A_u)T$ of degree $i_0+i+1$ equals
\begin{equation*}
             T^{(i_0+i+1)}+A_uT^{(i_0+i)},
\end{equation*}
since the terms with two or more factors $A_u$ contain some $A_uT^{(i')}$ with $i'<i_0+i$. The
linear map $u\mapsto A_uT^{(i_0+i)}$ on $\mathfrak v_i$ has kernel $\mathfrak v_{i+1}$, and finitely
many components detect this kernel. Hence, if $u\in\mathfrak v_i$ varies with $\exp(A_u)T$ bounded,
then $u=u'+u''$ with $u'$ bounded and $u''\in\mathfrak v_{i+1}$. By (c),
\begin{equation*}
          \exp(A_{u''})T=\exp(-A_{u'})\exp(A_u)T,
\end{equation*}
which is again bounded by (a). Induction on $i$ proves the lemma.
\end{proof}

\subsection{A criterion at a fixed point}\label{ss:fixed}
In dimension three the following statement is due to Frances and Melnick \cite[Theorem~4.12]{FM2}.
Here only the source point is fixed. The image $f(p)$ is allowed to vary.

\begin{lemma}\label{fixedjet}
Let $p\in M$. A family of elements $f\in G$ for which $Df(p)$ and $Df(p)^{-1}$ are bounded is
relatively compact in $G$.
\end{lemma}
\begin{proof}
Choose $j$ with $T_j(p)\ne0$ and let $a=5b+j$ be the number of its slots. Put
$T=(T_0(p),\dots,T_{j+a+1}(p))$.

\emph{Step 1. If $\Theta_uT=0$ then $u=0$.} Suppose $u\ne0$. We choose a Euclidean product on
$\TT_p$, denote transposes by $\T$, and compute $\mathsf H=[\Theta_u^{\T},\Theta_u]$.

If $g(u,u)\ne0$ we normalize $g(u,u)=\eps\in\{\pm1\}$ and let $X,Y,Z(u)$ be orthonormal and
Euclidean orthogonal to $\{X,Y,Z(u)\}^\perp$. The arrows of $\Theta_u$ are $Y\mapsto
Z(u)\mapsto-\eps X$. Hence
\begin{equation*}
     \mathsf HY=Y,\qquad \mathsf HZ(u)=0,\qquad \mathsf HX=-X,\qquad \mathsf H=0\ \text{on }\{X,Y,Z(u)\}^\perp .
\end{equation*}
Thus $\mathsf H$ acts on tensors as $-\deg$, where $\deg$ is the $X$-degree.

If $u$ is null choose $u^*$ null with $g(u,u^*)=1$ and let $X,Y,Z(u),Z(u^*)$ be orthonormal and
Euclidean orthogonal to their complement. The arrows are $Y\mapsto Z(u)$ and $Z(u^*)\mapsto-X$, so
\begin{equation*}
     \mathsf HY=Y,\quad \mathsf HZ(u^*)=Z(u^*),\quad \mathsf HZ(u)=-Z(u),\quad \mathsf HX=-X .
\end{equation*}
Now $\mathsf H=-\deg$ for the degree of the plane $E=\spann(X,Z(u))$.

In both cases $\Theta_u$ shifts the degree by a positive constant. If $\Theta_uT=0$, then
$\Theta_uS=0$ for each homogeneous component $S$ of each $T_i(p)$, $i\le j+a+1$. Therefore
\begin{equation*}
   -\deg(S)\,|S|^2=\ip{\mathsf HS}{S}=|\Theta_uS|^2-|\Theta_u^{\T}S|^2=-|\Theta_u^{\T}S|^2\le0,
\end{equation*}
and $\deg S\ge0$. On the other hand \eqref{degE} gives a component of $T_{j+a+1}(p)$ of degree at
most $\nu(T_j(p))-(a+1)\le a-(a+1)=-1$. This is a contradiction.

\emph{Step 2. Conclusion.} Let $f$ vary in the family and put $u=\xi_f(p)^\sharp$. By
\eqref{natural} and \eqref{Qf},
\begin{equation*}
     \exp(\Theta_u)\,T_i(p)=\lambda_f(p)^{w_i}\,\delta_f^{-1}\,T_i(f(p)),\qquad 0\le i\le j+a+1 .
\end{equation*}
The tensors $T_i$ are bounded on $M$. The numbers $\lambda_f(p)^{\pm1}$ and the maps
$\delta_f^{\pm1}$ are bounded by hypothesis. It follows that $\exp(\Theta_u)T$ is bounded. We apply
Lemma~\ref{elimination} with $\mathfrak v=T_pM$, $A_u=\Theta_u$ and the grading by $X$-degree. By
Step~1 the subspace in that lemma is zero, so $\xi_f(p)$ is bounded. The claim follows from
Lemma~\ref{twojets}.
\end{proof}

\section{Scalar invariants and the null line}\label{sec:zero}

\subsection{Scalar conformal invariants}\label{ss:invariants}
\begin{definition}\label{scalar}
Let $V=\R^{2,n}$ with its standard bilinear form. For an integer $s\ge0$ put
\begin{equation*}
   \mathcal V_s=V\oplus\bigoplus_{j=0}^s V^{\otimes(5b+j)} .
\end{equation*}
A real polynomial $P$ on $\mathcal V_s$ is a polynomial in the components of a vector $x$
and of tensors $A_0,\dots,A_s$. We require that it be invariant under the simultaneous
action of $O(V)$ on all slots, so that for every $R\in O(V)$,
\begin{equation*}
 P\big(Rx,R^{\otimes 5b}A_0,\dots,R^{\otimes(5b+s)}A_s\big)=P(x,A_0,\dots,A_s).
\end{equation*}
We also require $P$ to be homogeneous in each argument, of respective degrees
$d_X,d_0,\dots,d_s$, with $\sum_{j=0}^s d_j\ge1$.

In this paper a \emph{scalar conformal invariant}, or \emph{scalar invariant}, is a quantity
\begin{equation*}
     \phi_g(p)=P\big(X(p),T_0(p),\dots,T_s(p)\big)
\end{equation*}
of this form, with $X,T_j$ taken in the scale $g$. We raise all indices with the tractor
metric and use any isometry $\TT_p\to V$ to evaluate $P$. Invariance makes the value
independent of this choice. We write $\phi$ for $\phi_g$ in a fixed scale and put
\begin{equation*}
      \Sigma=\{p\in M:\ \phi(p)=0\ \text{for every scalar invariant }\phi\}.
\end{equation*}
\end{definition}

For example, the complete contraction $\ip{A_s}{A_s}$ has degree $d_s=2$ in the tensor
$A_s$, regardless of its number $5b+s$ of slots. All other degrees are zero.
The resulting invariant has weight $-2(b+s)$. Such a contraction can vanish on a
nonzero tensor because the tractor metric is indefinite.

In general $\phi_g$ is analytic for analytic $g$. By Definition~\ref{weight} and the
weights of $X,T_j$ we have $\phi_{e^{2\omega}g}=e^{-a\omega}\phi_g$.
For a local conformal map $f$, naturality \eqref{natural} gives
\begin{equation}\label{invpoly}
   \phi=\lambda_f^{\,a}\;\phi\circ f,\qquad a=\sum_{j=0}^s(b+j)d_j-d_X .
\end{equation}
Thus $\Sigma$ is closed, independent of the scale and preserved by local conformal maps.
We claim that $a>0$ if $\phi\not\equiv0$. The isometry $X\mapsto tX$, $Y\mapsto t^{-1}Y$ shows that
every monomial which contributes to $\phi(p)$ has total $X$-degree zero. By \eqref{degX} a component
of $T_j$ has $X$-degree at least $b-j$. If $\phi(p)\ne0$ then
\begin{equation*}
    0\ge d_X+\sum_j(b-j)d_j,\qquad\text{hence}\qquad
    a\ge\sum_j(b+j)d_j+\sum_j(b-j)d_j=2b\sum_jd_j>0 .
\end{equation*}
On the open set $\{\phi\ne0\}$ the metric $|\phi|^{2/a}g$ is
invariant, since
\begin{equation*}
   f^*\big(|\phi|^{2/a}g\big)=|\phi\circ f|^{2/a}\lambda_f^2\,g=|\phi|^{2/a}g .
\end{equation*}
For a pp-wave \eqref{ppwave} the vanishing claimed in the introduction follows by a
local change of coordinates. Center $u,v$ at the point in question. The maps
$(u,v,x)\mapsto(tu,t^{-1}v,x)$ fix the point and pull $h$ back to a metric of the
same form with $F$ replaced by $t^2F(tu,x)$. As $t\to0$ its jets at the point converge
to those of a flat metric. By naturality the value of $\phi$ is unchanged under pullback,
and by finite jet dependence it tends to zero.

\begin{lemma}\label{empty}
If $\Sigma=\varnothing$, there is a positive smooth function $\Omega$ with
$\Omega=\lambda_f\,(\Omega\circ f)$ for all $f\in G$.
\end{lemma}
\begin{proof}
By compactness there are scalar invariants $\phi_1,\dots,\phi_\nu$ of weights $-a_1,\dots,-a_\nu$
without a common zero. Let $a_0$ be a common multiple of the $a_i$ and put
\begin{equation}\label{emptyscale}
      \Omega=\Big(\sum_{i=1}^\nu\phi_i^{\,2a_0/a_i}\Big)^{1/(2a_0)} .
\end{equation}
Each summand is an even power and is multiplied by $\lambda_f^{-2a_0}$ under composition with $f$.
\end{proof}

We may therefore assume that $\Sigma\ne\varnothing$. The rest of this section describes the tensors
$T_j$ at a point of $\Sigma$.

\subsection{One-parameter subgroups}\label{ss:kempf}
We use the rational form of the Hilbert--Mumford criterion. It is due to Kempf \cite[Section~4]{Ke}
over perfect fields. Over $\R$ see also Birkes \cite{Bi} and Richardson--Slodowy \cite{RS}.

\begin{theorem}[Kempf]\label{kempf}
Let a connected reductive real algebraic group $\mathbf G$ act algebraically and
linearly on a finite-dimensional real vector space $V$ and let
$v\in V$. If all homogeneous invariant polynomials of positive degree vanish at $v$, then there is a
real algebraic one-parameter subgroup $\theta\colon\R^*\to\mathbf G(\R)$ with $\lim_{t\to0}\theta(t)v=0$.
\end{theorem}

For $O(2,n)$ apply the theorem to the connected algebraic group
$SO(2,n)$. Indeed, if $P$ is a real homogeneous $SO$-invariant
of positive degree and $r$ is a reflection, then $P^2+(P\circ r)^2$
is $O$-invariant. Its vanishing at the real tuple implies that of
$P$. Complex invariants can be treated by their real and imaginary
parts. For the orthogonal group such a subgroup is diagonal in a suitable basis, with integral weights.
Eigenvectors of nonzero weight are null, and those of positive weight span a totally isotropic
subspace, of dimension at most two. Thus there are linearly independent null vectors $k,z$ with $\ip
kz=0$, and integers $\alpha\ge\beta\ge0$ with $\alpha>0$, such that
\begin{equation}\label{onePS}
   \theta(t)k=t^\alpha k,\qquad \theta(t)z=t^\beta z,\qquad \theta(t)k^*=t^{-\alpha}k^*,\qquad
   \theta(t)z^*=t^{-\beta}z^*
\end{equation}
for dual null vectors $k^*,z^*$, and $\theta(t)$ is the identity on $\{k,z,k^*,z^*\}^\perp$. Give a
monomial the \emph{bidegree} $(d,e)$, where $d$ is its $k$-degree and $e$ its $z$-degree. Then
$\theta(t)$ multiplies it by $t^{\alpha d+\beta e}$.

\subsection{The null line at a common zero}\label{ss:line}
\begin{prop}\label{line}
A point $p$ lies in $\Sigma$ if and only if there is a null line $\ell\subset X(p)^\perp$,
$\ell\ne\R X(p)$, with
\begin{equation}\label{strict}
        \nu_\ell(T_j(p))>0\qquad\text{for all }j\ge0 .
\end{equation}
The line $\ell=\ell_p$ is unique. It depends continuously on $p\in\Sigma$ and is preserved by $G$
and by local conformal maps.
\end{prop}

\begin{proof}
\emph{Sufficiency.} Let $\ell=\R k$ satisfy \eqref{strict}. The image of $k$ in the Lorentzian space
$X^\perp/\R X$ is null and nonzero. Hence there is a null vector $k^*\in X^\perp$ with $\ip
k{k^*}=1$. The boost $B_t\colon k\mapsto tk$, $k^*\mapsto t^{-1}k^*$, fixes $X$. By \eqref{strict}
$B_tT_j(p)\to0$ as $t\to0$. An invariant $P$ as above has positive degree in some $T_j$. Therefore
\begin{equation*}
     \phi(p)=P(X,T_0,\dots,T_s)=P(X,B_tT_0,\dots,B_tT_s)\longrightarrow0 .
\end{equation*}

\emph{Uniqueness.} We give a finite bound that will be useful in Section~\ref{sec:analytic}.
Choose $j_0$ with $T_{j_0}(p)\ne0$ by Lemma~\ref{nonzero}, and put $J=2j_0+5b+1$.
Among null lines in $X^\perp$, at most one satisfies
\begin{equation}\label{finiteline}
       \nu_\ell(T_j(p))\ge1\qquad (0\le j\le J).
\end{equation}
Indeed, if two such lines are nonorthogonal, they are dual to one another. Their degrees
on each monomial are opposite, which is impossible for $T_{j_0}(p)\ne0$.
If the lines are distinct and orthogonal, their span $E$ contains $X$ since the real
Witt index is two. The $E$-degree is the sum of the two line degrees, so
$\nu_E(T_J(p))\ge2$. On the other hand, \eqref{degE} gives
\begin{equation*}
    \nu_E(T_J(p))\le \nu_E(T_{j_0}(p))-(J-j_0)\le 5b+j_0-(J-j_0)=-1 .
\end{equation*}
The same bound on $J$ works throughout a neighborhood on which $T_{j_0}$ is nonzero.

\emph{Necessity.} Suppose $p\in\Sigma$ and fix $s\ge j_0$. Each multihomogeneous
part of an invariant is invariant, since the group acts separately on the summands
of $\mathcal V_s$. A positive-degree part involving only $X$ vanishes at $X(p)$,
since a boost takes $X(p)$ to $tX(p)$ for every $t>0$. The remaining parts of
positive degree vanish by Definition~\ref{scalar}. By the reflection argument above,
Theorem~\ref{kempf} gives $k_s,z_s$ and $\alpha_s\ge\beta_s$ as in \eqref{onePS} such that
\begin{equation}\label{positiveweight}
     \alpha_sd+\beta_se>0
\end{equation}
for the bidegree $(d,e)$ of every nonzero component of $X(p),T_0(p),\dots,T_s(p)$. For the vector
$X$ this means $X\in\spann(k_s,z_s)$. In particular $k_s\perp X$.

Let $j\le s$ and $r=s-j$. By \eqref{rec} $T_j$ is a nonzero multiple of the contraction of $T_s$
with $X$ in $r$ slots. Each contraction removes a factor $k_s^*$ or $z_s^*$. So a component of
$T_j(p)$ of bidegree $(d,e)$ comes from a component of $T_s(p)$ of bidegree $(d-r_1,e-r_2)$ with
$r_1+r_2=r$. By \eqref{positiveweight} for $T_s$,
\begin{equation*}
     \alpha_sd+\beta_se>\alpha_sr_1+\beta_sr_2\ge\beta_sr .
\end{equation*}
If $d\le0$ this gives $\beta_s>0$ and $e>r$. But $e$ is at most the number $5b+j$ of slots of $T_j$.
Hence
\begin{equation}\label{approxstrict}
     \nu_{k_s}(T_j(p))\ge1\qquad\text{whenever } 2j+5b\le s .
\end{equation}

Let $\ell$ be a limit point of the lines $\R k_s$ as $s\to\infty$. The conditions
$\nu_\ell(T_j)\ge1$ and $\ell\perp X$ are closed, so $\ell$ satisfies \eqref{strict} and lies in
$X^\perp$. Finally $\ell\ne\R X$, since \eqref{degE} gives $\nu_X(T_{j_0+r}(p))\to-\infty$ as
$r\to\infty$.

\emph{Continuity and naturality.} Let $p_i\to p$ in $\Sigma$. Any limit of $\ell_{p_i}$ satisfies
\eqref{strict} at $p$ and is orthogonal to $X(p)$. It is not $\R X(p)$, by the last argument. By
uniqueness it is $\ell_p$. Since the fibers of the projectivized null cone bundle are compact,
$\ell$ is continuous. Naturality follows from \eqref{natural} and uniqueness.
\end{proof}

\subsection{Consequences for the curvature}\label{ss:curvcons}
For $p\in\Sigma$ the image of $\ell_p$ in $X^\perp/\R X$ is a null line
\begin{equation*}
        L_p\subset T_pM,\qquad\text{and we put}\qquad H_p=L_p^\perp .
\end{equation*}
At a given point we can always choose the scale such that $\ell_p=\R Z(k)$ with $k\in L_p$. Indeed,
if $\ell_p=\R(0,k^\flat,\tau)$ and $\omega(p)=0$, then \eqref{splitchange} replaces $\tau$ by
$\tau-\dd\omega(k)$. In such a scale choose a null vector $l$ with $g(k,l)=1$. For vectors $v_i$
taken from $\{k,l\}\cup\{k,l\}^\perp$ let $\#_k$ and $\#_l$ be the numbers of entries equal to $k$
and to $l$. Then
\begin{equation}\label{WCdegree}
  W(v_1,v_2,v_3,v_4)=0,\quad C(v_1;v_2,v_3)=0\qquad\text{unless }\#_l>\#_k .
\end{equation}
In fact $b\,\nu_\ell(\KK)=\nu_\ell(T_0)>0$. Pairing a tensor with $Z(l)$ selects a factor $Z(k)$ of
degree $1$, and pairing with $Z(k)$ selects a factor $Z(l)$ of degree $-1$. Pairing with $Y$, or
with $Z(v)$ for $v\perp k,l$, selects a factor of degree $0$. Now \eqref{WCdegree} follows from
\eqref{Kval} and \eqref{curvT}.

In the terminology of general relativity, \eqref{WCdegree} says that $L_p$ is an aligned null
direction and that $W$ is of type $\mathrm{III}$, $\mathrm N$ or $\mathrm O$.
For comparison, Coley et al.~\cite{CMPP} study the vanishing of all scalar polynomial
curvature invariants formed from the Riemann tensor and its covariant derivatives.
For the algebraic relation between vanishing polynomial invariants and alignment
see Hervik \cite{He}.

\begin{cor}\label{flatline}
Let $p\in\Sigma$ and $U,V\in H_p$. Then
\begin{equation}\label{flatlineeq}
   \RR(U,V)\,\ell=0,\qquad \RR(U,V)\,\ell^\perp\subset\ell,\qquad \RR(U,k)=0\quad(k\in L_p).
\end{equation}
\end{cor}
\begin{proof}
The space $\ell^\perp$ is spanned by $X$, $Y$ and $Z(k^\perp)$. No vector in $k^\perp$ has an
$l$-component. For $U,V\in k^\perp$ and $a,c\in k^\perp$ we therefore get
\begin{equation*}
    W(U,V,\cdot,k)=0,\qquad C(k;U,V)=0,\qquad W(U,V,a,c)=0,\qquad C(a;U,V)=0
\end{equation*}
by \eqref{WCdegree}. The first two equations give $\RR(U,V)Z(k)=0$. The last two say that
$\RR(U,V)\ell^\perp$ is orthogonal to $\ell^\perp$. For the third claim in \eqref{flatlineeq}, note
that $W(U,k,a,c)$ is skew in $(a,c)$. Hence at most one of $a,c$ equals $l$, while $\#_k\ge1$. In
$C(a;U,k)$ again $\#_l\le1\le\#_k$. The statements do not depend on the scale, because $\RR$ does
not.
\end{proof}

We stress that \eqref{strict}, and with it \eqref{flatlineeq}, also holds at points of $\Sigma$
where both $W$ and $C$ vanish.

\section{Null hypersurfaces}\label{sec:analytic}

A hypersurface is called \emph{null} if $g$ restricts to a degenerate form on it. We now show that
the hyperplanes $H_p=L_p^\perp$, $p\in\Sigma$, are tangent to analytic null hypersurfaces.

\begin{prop}\label{hypersurfaces}
Assume $\Sigma\ne\varnothing$.
\begin{enumerate}
\item If $\Sigma\ne M$, then $\Sigma$ is a finite disjoint union of closed embedded analytic null
hypersurfaces, and $T_p\Sigma=H_p$.
\item If $\Sigma=M$, then $\ell$ is analytic, and $H$ is tangent to an analytic foliation of
codimension one.
\item In both cases the line $\ell$ is parallel along these hypersurfaces for the tractor
connection. The induced connections on $\ell$ and on $\ell^\perp/\ell$ are flat.
\end{enumerate}
\end{prop}

\begin{proof}
Let $\mathcal N\to M$ be the bundle whose fiber over $p$ consists of the null lines $\ell'\subset
X(p)^\perp$, $\ell'\ne\R X(p)$. It is an analytic bundle, and $p\mapsto\ell_p$ is a continuous
section over $\Sigma$. We call its image the \emph{graph} of $\ell$.

\emph{Step 1. The graph is preserved by horizontal curves.} Let $\ell'=\R K\in\mathcal N_p$ with
$K=(0,k^\flat,\tau)$ and let $U\in T_pM$ with $g(U,k)=0$. The horizontal lift $\wt U$ of $U$ for the
tractor connection is tangent to $\mathcal N$ at $\ell'$, because
\begin{equation*}
     \ip K{\nabla_UX}=\ip K{Z(U)}=g(k,U)=0 .
\end{equation*}
Let $\wt U$ be an analytic vector field on an open subset of $\mathcal N$ which consists of such
lifts. Let $\gamma$ be an integral curve that starts on the graph. In a parallel frame along the
projected curve the line is constant. Write $U$ for the velocity. By \eqref{rec}
\begin{equation*}
        \frac{\dd}{\dd t}T_j=(c_j')^{-1}\,\iota_{Z(U)}T_{j+1}.
\end{equation*}
Since $Z(U)$ is orthogonal to the line, contraction with it does not lower the degree. Hence the
derivatives of the components of $T_j$ of degree $\le0$ are linear combinations of components of
$T_{j+1}$ of degree $\le0$. All these components vanish at the starting point, for all $j$. By
induction all their derivatives vanish there. By analyticity they vanish along $\gamma$. Hence the
line satisfies \eqref{strict} along $\gamma$, and $\gamma$ stays in the graph by
Proposition~\ref{line}.

\emph{Step 2. Coordinates.} Let $p\in\Sigma$ and choose analytic coordinates $(y^1,\dots,y^{n-1},u)$
at $p$ such that $\pa_u\notin H_p$. Near $\ell_p\in\mathcal N$ let $U_i=\pa_{y^i}+a_i\pa_u$, where
the analytic function $a_i$ on $\mathcal N$ is determined by $g(U_i,k)=0$. Let $\wt U_i$ be the
horizontal lift. We claim that
\begin{equation}\label{brackets}
        [\wt U_i,\wt U_j]=0\qquad\text{on the graph of }\ell .
\end{equation}
Along $\wt U_i$ the line $\R(0,k^\flat,\tau)$ is parallel. By \eqref{tractorconn} this gives
\begin{equation}\label{umbilic}
        \nabla_{U_i}k\equiv-\tau U_i\pmod k .
\end{equation}
We differentiate $g(U_j,k)=0$ in the direction $\wt U_i$ and antisymmetrize. The terms $\tau
g(U_i,U_j)$ cancel. Thus the projection of $[\wt U_i,\wt U_j]$ to $M$ is orthogonal to $k$. On the
other hand it is a multiple of $\pa_u$, hence it is zero. The vertical part of the bracket is given
by the curvature $\RR(U_i,U_j)$ acting on the line. On the graph it vanishes by \eqref{flatlineeq}.
This proves \eqref{brackets}.

\emph{Step 3. Plaques.} Let $\Phi^i_t$ be the local flow of $\wt U_i$. By \eqref{brackets} and Step
1
\begin{equation*}
   \frac{\dd}{\dd t}\big(\Phi^i_{-t}\big)_*\wt U_j=\big(\Phi^i_{-t}\big)_*[\wt U_i,\wt U_j]=0
\end{equation*}
at points of the graph. This shows that the flows commute on the graph. For a point $\ell_{(0,u_0)}$
of the graph over $y=0$ the map
\begin{equation*}
     y\longmapsto\Phi^1_{y^1}\cdots\Phi^{n-1}_{y^{n-1}}(\ell_{(0,u_0)})
\end{equation*}
is analytic, and its projection to $M$ is a graph $u=F(y,u_0)$. We call the image a \emph{plaque}.
It is contained in $\Sigma$, and it is an integral manifold of $H$. Flowing back for the times
$-y^i$ we see that every point of $\Sigma$ near $p$ lies on such a plaque. By uniqueness of $\ell$
two plaques are disjoint or agree.

Suppose that infinitely many plaques accumulate at an interior point of the coordinate box. Then
every scalar invariant $\phi(0,u)$ has a cluster of zeros, so it vanishes on an interval of the
$u$-axis. The plaques through this interval sweep out an open set, by invariance of domain. Hence
all $\phi$ vanish on $M$, and $\Sigma=M$.

This proves (1): if $\Sigma\ne M$, then $\Sigma$ is locally a finite union of disjoint plaques, and
compactness gives finiteness globally. Statement (3) follows from Step 1 and
Corollary~\ref{flatline}.

\emph{Step 4. Analyticity if $\Sigma=M$.} On the transversal $y=0$ choose $j_0$ with
$T_{j_0}(0,0)\ne0$ and shrink the interval so that $T_{j_0}$ stays nonzero.
By the uniqueness argument in Proposition~\ref{line}, the finite conditions
\eqref{finiteline} with $J=2j_0+5b+1$ characterize $\ell$ in $\mathcal N$ over this
interval. In a local analytic null frame adapted to the variable line, these conditions
say that finitely many components of nonpositive degree vanish. The graph over $u>0$
is therefore semianalytic and accumulates at $\ell_{(0,0)}$ by continuity.
By curve selection for semianalytic sets \cite[7.2]{Ru}, there is a real analytic
arc starting there and lying in the graph for positive parameter (compare
\cite[Lemma~3.1]{Mi} for polynomial data). Extracting the positive analytic root
of the unit in the $u$-component of the arc, we may write $u=s^\nu$ with $\nu\ge1$.

On the original transversal choose a null pair $k_0,k_0^*$ and an
orthonormal frame of its positive definite complement, analytic in $u$,
with $k_0(0)$ spanning the projected line. Pull this frame back by
$u=s^\nu$. Near $s=0$ the line can be written as
\begin{equation*}
     \R\big(0,k(z(s))^\flat,\tau(s)\big),\qquad k(z)=k_0+z-\tfrac12(z\cdot z)k_0^*,
\end{equation*}
with convergent real power series $z(s),\tau(s)$. We claim that both are power series in $s^\nu=u$.
If not, let $\zeta$ be a primitive $\nu$-th root of unity. The tensors $T_j$ depend on $s^\nu$ only.
The parameters $s$ and $\zeta s$ then give two different lines over $\ComplexNumbers((s))$
satisfying \eqref{finiteline} for the same tensors, with $T_{j_0}\ne0$. If $z(s)\ne z(\zeta s)$,
then the leading coefficient of $z(s)-z(\zeta s)$ is a nonzero complex multiple of a real vector.
Therefore
\begin{equation*}
  \ip{k(z(s))}{k(z(\zeta s))}=-\tfrac12\big(z(s)-z(\zeta s)\big)\cdot\big(z(s)-z(\zeta s)\big)\ne0 .
\end{equation*}
Nonorthogonality contradicts \eqref{finiteline} at $j_0$. If $z(s)=z(\zeta s)$
and $\tau(s)\ne\tau(\zeta s)$, the two lines span an isotropic plane that contains $X$. This
contradicts the bound at $J$ from \eqref{degE}, which holds over $\ComplexNumbers((s))$ too, because \eqref{rec} holds along the arc.

We obtain a convergent power series in $u$ that solves the equations for small $u>0$. By analyticity
it solves them for small $u<0$ as well, and by uniqueness it is $\ell$. Now the map
$(y,u_0)\mapsto(y,F(y,u_0))$ of Step 3 is analytic with invertible differential at the origin, and
the flows carry $\ell_{(0,u_0)}$ to $\ell_{(y,F(y,u_0))}$. By the analytic inverse function theorem
$\ell$ is analytic near $p$. This proves (2).
\end{proof}

Integral curves of $L$ in these hypersurfaces are null geodesics up to parametrization. We call them
the \emph{generators}.

The proof of Theorem~\ref{main} now splits. If $\varnothing\ne\Sigma\ne M$, we construct an
invariant metric in Sections \ref{sec:normal}--\ref{sec:remove}. The case $\Sigma=M$ occupies
Sections \ref{sec:walker}--\ref{sec:periods}.

\section{The first normal derivative along a null hypersurface}\label{sec:normal}

Let $\varnothing\ne\Sigma\ne M$ and let $N$ be a connected component of $\Sigma$. The group $G$
permutes the finitely many components. By Section~\ref{ss:finite} we may replace $G$ by a finite
index subgroup that preserves each of them. We may pass to the time-orientation cover of $M$, with each conformal map
acting on the choice of future cone by its differential. Taking the
stabilizer of a component above $N$ costs at most another finite index.
Thus $L|_N$ has a preserved orientation. Below, $k$ always denotes a positive section of $L$.

We distinguish two kinds of directions. \emph{Transverse} means transverse to the generators inside
$N$ and refers to $TN/L$. \emph{Normal} refers to $TM/TN$. The transverse space $TN/L=L^\perp/L$ has
dimension $m$ and is positive definite. It is often called the \emph{screen}.

\subsection{Adapted charts}\label{ss:adapted}
By Proposition~\ref{hypersurfaces}(3) the bundle
\begin{equation}\label{Qbundle}
        \QQ=\ell^\perp/\ell\longrightarrow N
\end{equation}
is flat. Its fibers have signature $(1,m+1)$. By a \emph{box} in $N$ we mean the domain of a
coordinate cube in which the generators are coordinate lines. We work over a small box, with a
parallel generator $K$ of $\ell$ and a parallel trivialization $\QQ\cong\R^{1,m+1}$. Since
$\ell\subset X^\perp$ and $\ell\ne\R X$, the tractor $X$ defines a null section $\bar X\ne0$ of
$\QQ$. For $V\in TN$
\begin{equation}\label{dXbar}
       \nabla_V\bar X=\text{class of }Z(V)\in\QQ .
\end{equation}
This class lies in $\R\bar X$ if and only if $V\in L$. Thus the map $[\bar X]$ from the box to the
projective null cone, a sphere of dimension $m$, has rank $m$, and its fibers are the generators.

Choose null vectors $e_0,e_\infty$ in $\R^{1,m+1}$ with $\ip{e_0}{e_\infty}=1$ and $\ip{\bar
X}{e_\infty}>0$ on the box. Let $\R^m=\{e_0,e_\infty\}^\perp$. Since $X$ has weight one, the metric
$h=\ip{\bar X}{e_\infty}^{-2}g$ is normalized by $\ip{\bar X}{e_\infty}=1$. Here the factor is
extended analytically off $N$ in an arbitrary way. Hence in the scale $h$
\begin{equation}\label{flatX}
      \bar X=e_0+x-\tfrac12|x|^2e_\infty,\qquad h|_{TN}=|\dd x|^2,
\end{equation}
with an analytic map $x$ from the box to $\R^m$. The second formula follows from \eqref{dXbar},
because $\dd\bar X=\dd x-(x\cdot\dd x)e_\infty$ and $\ip{Z(V)}{Z(V)}=h(V,V)$.

In the scale $h$ write $K=(0,k^\flat,\tau)$. Then $\nabla_kX=Z(k)=K-\tau X$, so the derivative of
$\bar X$ along $k$ is $-\tau\bar X$. It is also zero, since $x$ is constant on the generators. Hence
$\tau=0$ and $K=Z(k)$. Choose a function $v$ on the box with $k=\pa_v$ in the coordinates $(x,v)$.
From $\nabla K=0$ and \eqref{tractorconn},
\begin{equation}\label{adapted}
   \nabla^h_Vk=0,\qquad \Sch_h(V,k)=0\qquad(V\in TN).
\end{equation}
In particular the conormal $\theta=h(k,\cdot)$ is parallel along $N$. We call $(x,v)$, together with
$h$ and $K$, an \emph{adapted chart}. A different extension of $h$ off $N$ does not affect
\eqref{flatX} and \eqref{adapted}, by \eqref{splitchange}.

\subsection{Changes of charts and conformal maps}\label{ss:changes}
Let $f$ be a conformal map preserving the generator orientation between two boxes with adapted charts, or a change of adapted charts.
Tildes refer to the target. Write $f^*\wt h=B^2h$ along $N$. The tractor map satisfies $Q_fK=c\wt K$
with a constant $c>0$, and it induces a constant isometry $\bar Q$ of $\R^{1,m+1}$. By
\eqref{natural} and \eqref{Qf},
\begin{equation*}
      \wt{\bar X}\circ f=B\,\bar Q\bar X,\qquad Df\,k=cB\,\wt k .
\end{equation*}
Therefore
\begin{equation}\label{mob}
     \wt x=\Mo(x),\qquad \wt v=cB(x)\,v+q(x),\qquad f^*\wt\theta=\frac Bc\,\theta .
\end{equation}
Here $\Mo$ is the M\"obius transformation given by $\bar Q$ and $B=|D\Mo|$ is its conformal factor.
In particular $B$ depends only on $x$. This holds also for $m=1,2$ because
$\Mo$ is induced by the linear isometry $\bar Q$ on the projective null cone.
Suppose the source is centered at $x=0$. Put
\begin{equation*}
       b_0=B(0),\qquad \zeta=\dd\log B(0),\qquad e(x)=1-\zeta\cdot x+\tfrac14|\zeta|^2|x|^2 .
\end{equation*}
Then, with $O\in O(m)$,
\begin{equation}\label{mobformula}
     B(x)=\frac{b_0}{e(x)},\qquad
     \Mo(x)=\Mo(0)+b_0\,O\,\frac{x-\frac12|x|^2\zeta}{e(x)} .
\end{equation}
Indeed $1/B=\ip{\bar X}{\bar Q^{-1}\wt e_\infty}$ is the restriction of a null linear functional to
\eqref{flatX}. Its quadratic part is determined by its linear part, which gives the formula for $B$.
The map $x\mapsto b_0(x-\frac12|x|^2\zeta)/e(x)$ is a translation conjugated by the inversion, up to
the factor $b_0$. It is therefore a M\"obius map, and its conformal factor is again $B$. Two
M\"obius maps with the same factor differ by a Euclidean isometry.
For $m=1$ the cone projects to a conic and \eqref{mobformula} reduces to
\begin{equation*}
       B(x)=\frac{b_0}{(1-\zeta x/2)^2},\qquad
       \Mo(x)=\Mo(0)\pm\frac{b_0x}{1-\zeta x/2}.
\end{equation*}

\subsection{The first nonzero normal derivative}\label{ss:firstderivative}
Fix a scalar invariant $\phi\not\equiv0$ and denote its weight by $-a$, $a>0$. It vanishes on $N$.
Since $\phi$ is analytic there is a least integer $r\ge1$ such that the $r$-jet of $\phi$ does not
vanish identically along $N$. Let $\phi_h$ be the value of $\phi$ in the scale $h$. The derivatives
of order less than $r$ vanish on $N$. So
\begin{equation}\label{leading}
     (\nabla^h)^r\phi_h\big|_N=r!\;s(x,v)\,\theta^{\otimes r}
\end{equation}
with an analytic function $s$, which is nonzero on a dense open subset of $N$. From
$\phi_h=B^a\,\wt\phi_{\wt h}\circ f$ and \eqref{mob} we get
\begin{equation}\label{slaw}
     s(x,v)=B^{a+r}c^{-r}\;\wt s\big(\Mo(x),\,cBv+q(x)\big).
\end{equation}

\subsection{A family of curves}\label{ss:curves}
We need curves along which tractors can be differentiated easily. Fix a metric $h$ in the class.
Given $p\in M$, $w\in T_pM$ and $\eta_0\in T_p^*M$, let $\gamma(t)$ with velocity $V$, a one-form
$\eta(t)$ and a positive function $R(t)$ solve
\begin{equation}\label{rays}
 \begin{split}
   \nabla_VV&=-2\eta(V)V+h(V,V)\eta^\sharp,\qquad (\log R)'=\eta(V),\\
   \nabla_V\eta&=\Sch(V,\cdot)+\eta(V)\eta-\tfrac12|\eta|^2V^\flat,
 \end{split}
\end{equation}
with $\gamma(0)=p$, $V(0)=w$, $\eta(0)=\eta_0$ and $R(0)=1$. All quantities are taken in the scale
$h$. Along $\gamma$ put
\begin{equation*}
 X_t=RX,\quad Z_t=R\big(Z(V)+\eta(V)X\big),\quad Y_t=R^{-1}\big(Y-Z(\eta^\sharp)-\tfrac12|\eta|^2X\big),\quad T_{j,t}=R^{-w_j}T_j .
\end{equation*}

\begin{lemma}\label{curves}
With respect to a parallel tractor frame along $\gamma$,
\begin{equation}\label{parallelray}
   \dot X_t=Z_t,\qquad \dot Z_t=-h_p(w,w)\,Y_t,\qquad \dot Y_t=0,\qquad \dot T_{j,t}=(c_j')^{-1}\,\iota_{Z_t}T_{j+1,t} .
\end{equation}
In particular $Z_t=Z_0-t\,h_p(w,w)Y_0$ and $X_t=X+tZ_0-\frac12t^2h_p(w,w)Y_0$.
\end{lemma}
\begin{proof}
By \eqref{rays} $h(V,V)'=-2\eta(V)h(V,V)$. So $R^2h(V,V)=h_p(w,w)$ is constant. We use
\eqref{frameder}. First $\dot X_t=R(\eta(V)X+Z(V))=Z_t$. Next
\begin{equation*}
  \big(\eta(V)\big)'=(\nabla_V\eta)(V)+\eta(\nabla_VV)=\Sch(V,V)-\eta(V)^2+\tfrac12|\eta|^2h(V,V).
\end{equation*}
Hence
\begin{equation*}
\begin{split}
 R^{-1}\dot Z_t&=\eta(V)\big(Z(V)+\eta(V)X\big)+Z(\nabla_VV)-h(V,V)Y-\Sch(V,V)X\\
  &\qquad+\big(\eta(V)\big)'X+\eta(V)Z(V)
   =-h(V,V)\big(Y-Z(\eta^\sharp)-\tfrac12|\eta|^2X\big),
\end{split}
\end{equation*}
which is the second identity. The computation for $Y_t$ is the same, with
$(|\eta|^2)'=2\Sch(V,\eta^\sharp)+\eta(V)|\eta|^2$. For the tensors, \eqref{rec} gives
\begin{equation*}
 \iota_{Z_t}T_{j+1,t}=R^{1-w_{j+1}}\big(c_j'\nabla_VT_j+\eta(V)c_jT_j\big)
   =c_j'R^{-w_j}\big(\nabla_VT_j-w_j\eta(V)T_j\big)=c_j'\,\dot T_{j,t},
\end{equation*}
because $c_j=-w_jc_j'$ and $w_{j+1}=w_j+1$.
\end{proof}

For $\eta_0=0$ and small $w$ let $E_p(w)$ be the endpoint of the curve at time one, and $R_p(w)$ the
value $R(1)$. Rescaling $w$ rescales time, so $E_p(tw)$ and $R_p(tw)$ are the values at time $t$.

\subsection{Polynomial dependence on the affine parameter}\label{ss:poly}
\begin{lemma}\label{longpoly}
For fixed $x$ the function $v\mapsto s(x,v)$ in \eqref{leading} is a polynomial of degree at most
$r-1$.
\end{lemma}
\begin{proof}
Let $p=(x,v_0)$ be a point of an adapted chart and let $l$ be a null vector at $p$ with $h(k,l)=1$.
Consider
\begin{equation*}
      \Phi(t,z)=R_p(tk+zl)^{-a}\,\phi_h\big(E_p(tk+zl)\big).
\end{equation*}
We denote by $[t^iz^j]\,\Phi$ the coefficient of $t^iz^j$ in the Taylor series of $\Phi$ at the
origin.

\emph{Step 1. Vanishing coefficients.} We claim that
\begin{equation}\label{degreephi}
       [t^iz^j]\,\Phi=0\qquad\text{for }j\le i .
\end{equation}
Let $P$ be the polynomial that defines $\phi$. By homogeneity $\Phi=P(X_1,T_{0,1},\dots,T_{s,1})$,
the values at time one for the initial velocity $w=tk+zl$. By Lemma~\ref{curves}
and polarization of $P$, the Taylor coefficients of $\Phi$ are sums of
invariant multilinear forms evaluated on the following factors. These are $X$, some tensors
$T_{j'}(p)$, factors $Z(w)=tZ(k)+zZ(l)$, and factors $h(w,w)Y=2tz\,Y$. We count degrees with respect
to $K=Z(k)$ and its dual $Z(l)$. The factors $X,Y$ have degree $0$. Each $Z(k)$ comes with $t$ and
has degree $1$. Each $Z(l)$ comes with $z$ and has degree $-1$. By \eqref{strict} each $T_{j'}(p)$
has degree at least $1$, and at least one such factor occurs. Thus a term with $t^iz^j$ has degree
at least $i-j+1$. A scalar has degree zero, hence $j\ge i+1$.

\emph{Step 2. The curves with $z=0$.} For $w=tk$ the solution of \eqref{rays} is the generator
through $p$. In the time $\sigma\in[0,1]$ it is
\begin{equation*}
    x=\text{const},\qquad v=v_0+t\sigma,\qquad R=1,\qquad \eta\in C^\infty([0,1])\,\theta .
\end{equation*}
This follows from \eqref{adapted}, since $\eta(V)=0$, $|\eta|^2=0$, $h(V,V)=0$ and $\Sch(V,\cdot)$
is a multiple of $\theta$. Let $J=\pa_z$ be the variation field along this curve. We vary the first
equation of \eqref{rays} and pair with $k$. On the right side nothing remains, because $V$ and
$\eta^\sharp$ are multiples of $k$ and $\eta(V)=h(V,V)=0$. The curvature term is $h(R(J,V)V,k)=0$.
As $\nabla_Vk=0$, we get
\begin{equation*}
     \big(\theta(J)\big)''=0,\qquad \theta(J)(0)=0,\qquad \big(\theta(J)\big)'(0)=\theta(l)=1 .
\end{equation*}
Hence $\theta(J)=1$ at the endpoint.

\emph{Step 3. Conclusion.} The function $\phi_h$ vanishes to order $r$ along $N$ and $E_p(tk)\in N$.
By \eqref{leading}
\begin{equation*}
     \frac1{r!}\,\pa_z^r\Phi(t,0)=s(x,v_0+t)\,\theta(J)^r=s(x,v_0+t).
\end{equation*}
By \eqref{degreephi} the coefficients of $t^i$ vanish for $i\ge r$. This is true for each $v_0$.
\end{proof}

Let $j\le r-1$ be the largest power of $v$ that occurs in $s$, and let $\psi(x)$ be its coefficient.
By \eqref{slaw} $j$ does not depend on the chart, and
\begin{equation}\label{psi}
   \psi(x)=c^{-d}\,B(x)^\mu\;\wt\psi(\Mo(x)),\qquad d=r-j\ge1,\quad \mu=a+r+j>d .
\end{equation}
The function $\psi$ is analytic and does not vanish identically on any open set. We cover $N$ by
finitely many adapted charts, such that slightly smaller boxes still cover $N$. By analyticity and
compactness there are $D<\infty$ and $\delta>0$ with
\begin{equation}\label{finitetype}
     \max_{|\alpha|\le D}|\pa^\alpha\psi|\ge\delta\qquad\text{on the smaller boxes.}
\end{equation}

\subsection{Distortion}\label{ss:distortion}
Consider a path along a generator and a chain of adapted charts along it. The composition of the
changes of charts has again the form \eqref{mob}. We regard it as a germ at its center in the
$x$-variable. In the second coordinate it is affine in $v$, and we treat $v$ as a formal variable.
In particular, the starting point need not lie in the later charts. We call such compositions,
possibly also composed with local conformal maps preserving the generator orientation, \emph{continued transformations}. The laws
\eqref{mob} and \eqref{psi} hold for them, and the parameter $v$ obtained by continuation is
strictly increasing along the covering line of the generator.

\begin{lemma}\label{distort}
There is a constant $C$ such that for all continued transformations with centers in the smaller
boxes
\begin{equation*}
     |\zeta|\le C(1+b_0),\qquad\text{and}\qquad c\le C\,b_0^{\mu/d}\ \text{ if }b_0\le1 .
\end{equation*}
If $b_0\asymp1$, then $c\asymp1$. If the transformation fixes its transverse center and the charts at both ends
coincide, then
\begin{equation}\label{fixedcenter}
      c^d=b_0^{\mu+k_0},
\end{equation}
where $k_0$ is the vanishing order of $\psi$ at the center.
\end{lemma}
\begin{proof}
\emph{The bound for $\zeta$.} Suppose there are transformations with $R_i=|\zeta_i|$ and
$R_i/(1+b_i)\to\infty$, where $b_i=B_i(0)$. We center both charts at the corresponding points. Then
we rescale the source by $1/R_i$ and the target by $b_i/R_i$. Both lengths tend to zero. After
passing to a subsequence $\zeta_i/R_i\to u$ with $|u|=1$ and $O_i\to O$. By \eqref{mobformula} the
denominators and the rescaled maps converge to
\begin{equation*}
     e_*(x)=1-u\cdot x+\tfrac14|x|^2,\qquad P(x)=O\,\frac{x-\frac12|x|^2u}{e_*(x)} .
\end{equation*}
At either end let $\eps_i\to0$ be the scaling length and divide $\psi_i(\eps_ix)$ by
\begin{equation*}
     \max_{|\alpha|\le D}\eps_i^{|\alpha|}|\pa^\alpha\psi_i(0)|\ \ge\ \delta\,\eps_i^D .
\end{equation*}
The normalized Taylor coefficients of order $|\alpha|>D$ are $O_\alpha(\eps_i^{|\alpha|-D})\to0$.
Those of order $\le D$ are bounded, and one of them has a derivative of absolute value one. After
passing to a subsequence, the normalized Taylor series converge coefficientwise to nonzero
polynomials, say $\mathsf U$ at the source and $\mathsf V$ at the target. In \eqref{psi} there
remains a constant factor $C_i$. Since $e_*^{-\mu}\,\mathsf V\circ P$ has a nonzero coefficient,
$C_i$ is bounded. We may assume $C_i\to C_*$ and obtain
\begin{equation*}
       \mathsf U=C_*\,e_*^{-\mu}\,\mathsf V\circ P,
\end{equation*}
first as power series and then as rational functions. Now let $|x|\to\infty$. Then $P(x)$ stays
bounded and $e_*(x)^{-\mu}\to0$. Hence the polynomial $\mathsf U$ tends to zero at infinity. This
forces $\mathsf U=0$, a contradiction.

\emph{The bound for $c$.} Let $b_0\le1$. By the first bound and \eqref{mobformula} the derivatives
of $B/b_0$ at the center up to order $D$ are bounded, and the derivatives of $\Mo$ of positive order
are $O(b_0)$. We differentiate \eqref{psi} at the center and use \eqref{finitetype}:
\begin{equation*}
        \delta\le C\,c^{-d}\,b_0^\mu .
\end{equation*}
The same argument works for any fixed upper bound on $b_0$. If $b_0\asymp1$, we apply it to the
inverse transformation as well and get $c\asymp1$.

\emph{Fixed centers.} Let $\psi_{k_0}\ne0$ be the homogeneous part of lowest order of $\psi$ at the
center. Then \eqref{psi} gives $\psi_{k_0}(x)=c^{-d}b_0^{\mu+k_0}\psi_{k_0}(Ox)$. Compare the maxima
of the absolute values on the unit sphere.
\end{proof}

\section{Holonomy along the generators}\label{sec:holonomy}

Let $N$ be a closed null hypersurface with oriented generators, and let $\varphi_t$ be the flow of
the positive unit vector field in $L$, with respect to the auxiliary metric. In all cases below, the
flow acts on the screen bundle $TN/L$ by conformal maps with respect to $g$. The \emph{transverse
multiplier} $\Lambda(p,t)>0$ is the conformal factor of
\begin{equation*}
      D\varphi_t\colon(TN/L)_p\longrightarrow(TN/L)_{\varphi_t(p)} .
\end{equation*}
It satisfies
\begin{equation}\label{coc}
      \Lambda(p,s+t)=\Lambda(p,s)\,\Lambda(\varphi_s(p),t).
\end{equation}
For continuation by chart changes alone along the segment from $p$ to $\varphi_t(p)$ we have
$b_0\asymp\Lambda(p,t)$ with uniform constants. We will use the same argument once more for
foliations, with similarities in place of M\"obius maps. Therefore we state two versions.

\begin{lemma}\label{holonomy}
Let $G_1\subset G$ be a closed noncompact subgroup that preserves $N$ and the orientation of its
generators. Then
\begin{equation}\label{holbound}
        \Lambda(p,t)\asymp1\qquad\text{uniformly in }p\in N,\ t\in\R
\end{equation}
in each of the following situations.
\begin{enumerate}
\item $N$ is a component of $\Sigma\ne M$, as in Section~\ref{sec:normal}.
\item $N$ is covered by charts $(x,v)$, $x\in\R^m$, for which $k=\pa_v$ is positive and the metric
on $TN/L$ is conformal to $|\dd x|^2$. In these charts all changes of charts and all elements of
$G_1$ have the form
\begin{equation}\label{simlaw}
     \wt x=BOx+x_0,\qquad \wt v=B^pv+q(x),
\end{equation}
with constants $B>0$, $O\in O(m)$, $x_0\in\R^m$, and with one fixed exponent $p>1$.
\end{enumerate}
\end{lemma}

In situation (2) we put $c=B^{p-1}$. Then \eqref{simlaw} is a special case of \eqref{mob} with
$\zeta=0$, and $c\le1$ if $B\le1$.

\begin{proof}
\emph{Step 1. Uniform domains.} Let $C_0\ge1$. There are $r_0>0$ and $C_1$ such that the following
holds. If $\Lambda(p,t)\le C_0$ for $0\le t\le T$, then the holonomy along $\varphi_{[0,T]}(p)$ is
defined on the transverse ball of radius $r_0$ about $p$, and its differential on this ball is at
most $C_1\Lambda(p,T)$.

To see this, divide the segment into steps of time between $\eps$ and $2\eps$, except perhaps the
last one. Use transversals through the successive points in a finite family of boxes.
By compactness and smooth dependence, the one-step holonomies are defined on balls of a
common radius, and each full step takes time at least $\eps/2$ throughout its ball.
The partial compositions, as germs, have multipliers at most $C\,C_0$ at their centers.
By Lemma~\ref{distort} and
\eqref{mobformula} the formulas for these germs make sense on a common ball, and the differential
there is at most a constant times the multiplier at the center. For similarities this is trivial. We
shrink the ball once, so that each partial formula takes values in the domain of the next step. By
induction these formulas are equal to the actual holonomy on this ball.

\emph{Step 2. An attracting closed generator.} Suppose that \eqref{holbound} fails. By \eqref{coc}
$\Lambda(\varphi_T(p),-T)=\Lambda(p,T)^{-1}$. After reversing the orientation of the generators if
necessary, we therefore find $p\in N$ and $T>0$ with $-\log\Lambda(p,T)$ arbitrarily large. Let
$J<-\log\Lambda(p,T)$ and let $t_j$, $1\le j\le J$, be the last time in $[0,T]$ with
$-\log\Lambda(p,t_j)=j$. Then $t_1<\dots<t_J$, and by \eqref{coc}
\begin{equation*}
   \Lambda(\varphi_{t_j}(p),t)\le1\quad(0\le t\le T-t_j),\qquad
   \Lambda(\varphi_{t_j}(p),t_i-t_j)=e^{-(i-j)}\quad(i>j).
\end{equation*}
Take $r_0$ from Step 1 with $C_0=1$. Divide the central transversals of the finitely many boxes into
finitely many pieces of diameter less than $r_0/8$. If $J$ is large, there are $j<i$ with $i-j$ as
large as we like, such that $\varphi_{t_j}(p)$ and $\varphi_{t_i}(p)$ project to the same piece. The
holonomy between them then has differential at most $1/4$, and it maps the closed ball of radius
$r_0/2$ about the first point into itself. Hence it has a fixed point. As $\pa_t\log\Lambda$
is bounded, the number of full steps tends to infinity with $i-j$. Each takes time at
least $\eps/2$ also on the returning trajectory, whereas the endpoint projections and
any short last step cost a bounded time. Thus the return time is positive for large
$i-j$. We obtain a closed generator whose multiplier over one period is less than one.
We call such generators
\emph{attracting}.

\emph{Step 3. There are finitely many attracting generators.} On an attracting generator choose the
point $p$ where $-\log\Lambda(p_1,t)$ is minimal over one period, for some fixed $p_1$ on it. By
\eqref{coc} $\Lambda(p,t)\le1$ for all $t\ge0$. By Step 1 the transverse ball of radius $r_0$ at $p$
lies in the basin of attraction. Moving it along the flow for a short time we obtain a set in the
basin whose volume is bounded below by a constant that does not depend on the generator. Different
basins are disjoint. Hence the number of attracting generators is finite.

The group $G_1$ permutes them. A closed subgroup $G_2\subset G_1$ of finite index preserves one of
them, say $\gamma$, with period $\tau_0$.

\emph{Step 4. The return map.} Fix $p_0\in\gamma$ and a chart $\Phi_0$ at $p_0$ with
$\Phi_0(p_0)=(0,0)$. Let $\Phi_t$ be the continuation of $\Phi_0$ along $\gamma$ to
$\varphi_t(p_0)$, $t\in\R$. Then $\Phi_t=\Delta\circ\Phi_{t+\tau_0}$ for all $t$, with a
transformation
\begin{equation*}
   \Delta(x,v)=\big(A(x),\,C(x)v+Q(x)\big),\qquad A(0)=0,\quad DA(0)=\beta O_0,\quad 0<\beta<1,\ O_0\in O(m).
\end{equation*}
We have
\begin{equation}\label{gapC}
        0<C(0)<\beta .
\end{equation}
In case (1) this follows from \eqref{fixedcenter}, since $C(0)=c\beta$ and $c^d=\beta^{\mu+k_0}<1$.
In case (2) $C(0)=\beta^p$. Let $(0,v_1)=\Phi_{\tau_0}(p_0)$. Since $v$ increases along $\gamma$,
$v_1>0$. From $\Delta(0,v_1)=(0,0)$ we get
\begin{equation}\label{vstar}
    Q(0)=-C(0)v_1<0,\qquad\text{and}\qquad v_*=\frac{Q(0)}{1-C(0)}<0
\end{equation}
is the fixed point of the affine map $v\mapsto C(0)v+Q(0)$.

Let $f\in G_2$. There is a unique $t\in[0,\tau_0)$ with $f(p_0)=\varphi_t(p_0)$. We write $f$ in the
charts $\Phi_0$ and $\Phi_t$:
\begin{equation*}
   \Phi_t\circ f\circ\Phi_0^{-1}=F_f,\qquad F_f(x,v)=\big(\Mo(x),\,\kappa(x)v+q(x)\big),\qquad \Mo(0)=0,\quad 0\le q(0)<v_1 .
\end{equation*}
The transformations $F_f$ and $\Delta$ commute. In fact, let $\wh f$ be the lift of $f|_\gamma$ to
the line that covers $\gamma$, in the flow parameter. Then $\wh f(t+\tau_0)=\wh f(t)+\tau_0$. By
continuation $\Phi_{\wh f(t)}\circ f=F_f\circ\Phi_t$ for all $t$. Hence
\begin{equation*}
   F_f\Phi_0=\Phi_{\wh f(0)}f=\Delta\,\Phi_{\wh f(0)+\tau_0}f=\Delta F_f\Phi_{\tau_0}=\Delta F_f\Delta^{-1}\Phi_0 .
\end{equation*}

\emph{Step 5. Bounds for $F_f$.} At $x=0$ the affine map $v\mapsto\kappa(0)v+q(0)$ commutes with
$v\mapsto C(0)v+Q(0)$. Therefore it fixes $v_*$, and
\begin{equation*}
     \kappa(0)=\frac{v_*-q(0)}{v_*}=1+\frac{q(0)}{|v_*|}\in\Big[1,\,1+\frac{v_1}{|v_*|}\Big).
\end{equation*}
In case (1), $F_f$ is the local expression of $f$ followed by the inverse chart change
continued from $\Phi_0$ to the endpoint chart. As a germ in $x$ with $v$ formal it is
therefore a continued transformation from the initial transverse chart to itself.
In particular the two germs of $\psi$ agree, since $\psi$ is independent of $v$.
Thus $\kappa=c_fB_f$ and $c_f^d=B_f(0)^{\mu+k_0}$ by \eqref{fixedcenter}. Hence
$B_f(0)\asymp1$ and $c_f\asymp1$, and $\dd\kappa(0)=\kappa(0)\zeta_f$ is bounded by
Lemma~\ref{distort}. In case (2) $\kappa=B_f^p$ is constant and $B_f\asymp1$.

We compare the terms without $v$ in $F_f\Delta=\Delta F_f$:
\begin{equation*}
     \kappa(A(x))\,Q(x)+q(A(x))=C(\Mo(x))\,q(x)+Q(\Mo(x)).
\end{equation*}
Differentiation at $x=0$ gives
\begin{equation}\label{shearbound}
  \dd q\,(DA-C\,I)=q\,\dd C\,D\Mo+\dd Q\,D\Mo-Q\,\dd\kappa\,DA-\kappa\,\dd Q\qquad\text{at }x=0 .
\end{equation}
The right side is bounded independently of $f$. By \eqref{gapC} the matrix $DA(0)-C(0)I=\beta
O_0-C(0)I$ is invertible. It follows that $\dd q(0)$ is bounded.

Thus $DF_f(0,0)$ and its inverse are bounded. The charts $\Phi_t$, $0\le t<\tau_0$, contribute
bounded changes of frames. Hence $Df(p_0)|_{TN}$ and its inverse are bounded, together with the
conformal factor. Let $l$ be a null vector at $p_0$ with $g(k,l)=1$. The products of $Df(l)$ with
$Df(k)$, with $Df(TN)$ and with itself are determined by $\lambda_f(p_0)$, so $Df(l)$ is bounded
too. By Lemma~\ref{fixedjet} the group $G_2$ is compact. Then $G_1$ is compact, a contradiction.
\end{proof}

We return to the situation of Section~\ref{sec:normal}. For compositions of chart changes
alone along generators, with endpoints in the smaller boxes, Lemmas~\ref{holonomy}
and~\ref{distort} give
\begin{equation}\label{genbounds}
     B\asymp1,\qquad c\asymp1,\qquad \Mo\text{ stays in a compact set of M\"obius transformations.}
\end{equation}
This has two consequences. First, the parameter $v$, continued along a generator, has speed
comparable to arclength. In particular it takes all values in $\R$. Second, parallel transport in
$\ell$ and in $\QQ$ along generators is bounded, with bounded inverse. For $\QQ$ note that $\bar Q$
is determined up to sign by $\Mo$, because $O(1,m+1)/\{\pm I\}$ acts faithfully on the projective
null cone.

\section{Local conformal vector fields}\label{sec:symmetries}

\subsection{Realizing tractor isometries}\label{ss:realize}
Two analytic affine connections are locally isomorphic if a linear isomorphism
of tangent spaces identifies their torsion, curvature and all covariant derivatives
at the two points \cite[Theorem~VI.7.2]{KN}. For related results on Cartan geometries
see Melnick \cite{Mel} in the analytic case and Pecastaing \cite{Pe1} for the
integrability of Killing generators on an open dense set in the smooth case.
We need the following conformal version for the tensors $T_j$.

\begin{lemma}\label{realize}
Let $h$ and $\wt h$ be analytic metrics in the conformal class near $p$ and near $q$. Let
$Q\colon\TT_p\to\TT_q$ be an isometry with
\begin{equation*}
       QX(p)=X(q),\qquad QT_j(p)=T_j(q)\quad\text{for all }j\ge0,
\end{equation*}
where $X,T_j$ are taken in the scales $h$ and $\wt h$. Then there is a unique germ of a conformal
map $f$ with $f(p)=q$, factor $\lambda_f(p)=1$ with respect to $h,\wt h$, and $Q_f=Q$ at $p$.
If $q$ and $Q$ vary analytically with parameters in a fixed target chart, then, for
parameters near a given value, the maps $f$ are defined on a common neighborhood
of $p$ and depend analytically on the parameters.
\end{lemma}
\begin{proof}
Uniqueness holds because $Q_f$ determines the two-jet of $f$ at $p$. For existence we use the curves
of Section~\ref{ss:curves}, with $\eta_0=0$ at $p$.

\emph{Initial data at $q$.} The tractor $QY$ is null and $\ip{QY}{X(q)}=1$. Hence
$QY=Y-Z(\wt\eta_0^\sharp)-\frac12|\wt\eta_0|^2X$ for a unique one-form $\wt\eta_0$ at $q$, that is
$QY=\wt Y_0$. For $w\in T_pM$ the tractor $QZ(w)$ is orthogonal to $X(q)$ and $\wt Y_0$. Thus there
is a unique $\wt w\in T_qM$ with $QZ(w)=Z(\wt w)+\wt\eta_0(\wt w)X=\wt Z_0$, and $w\mapsto\wt w$ is
a linear isometry. Let $f$ map the endpoint $E_p(w)$ to the endpoint of the curve with data $(\wt
w,\wt\eta_0)$. Both endpoint maps have the identity as derivative at $w=0$. Therefore $f$ is a local
analytic diffeomorphism, and it maps the whole curves onto each other.

\emph{Equality along the curves.} We identify the parallel frames along corresponding curves by $Q$.
By \eqref{parallelray} the tractors $X_t,Y_t,Z_t$ agree, and so do all Taylor coefficients at $t=0$
of the $T_{j,t}$. By analyticity the $T_{j,t}$ agree. In particular $R^{-b}\KK^{\otimes b}$ agrees
on both curves. Since $b$ is odd, also $\KK_t=R^{-1}\KK$ agrees.

\emph{The differential of $f$.} Let the initial velocity depend on a parameter $s$ and let $J$ be
the variation field. In the parallel frame write $\nabla_{\pa_s}=\pa_s+A(t)$. Then $A(0)=0$ and
\begin{equation}\label{Aode}
    \dot A=\RR(V,J)=\KK_t\big(Y_t,Z_t,\pa_sX_t+AX_t\big).
\end{equation}
For the second equality we use $\nabla_{\pa_s}X_t\equiv RZ(J)\pmod X$ and \eqref{Kdef}. The powers
of $R$ cancel. Equation \eqref{Aode} is the same linear inhomogeneous equation on both sides, so $A$
agrees. Hence the derivatives $\nabla_{\pa_s}X_t$ agree. Their products are
$\ip{\nabla_{\pa_s}X_t}{\nabla_{\pa_{s'}}X_t}=R^2h(J,J')$. At $t=1$ this says $f^*(\wt R^2\wt
h)=R^2h$. Hence $f$ is conformal with $\lambda_f=R/(\wt R\circ f)$. By \eqref{rays} $\lambda_f(p)=1$
and $\xi_f(p)=-\wt\eta_0\circ Df(p)$. By \eqref{Qf} this means $Q_f=Q$. The last statement follows
from the analytic dependence of solutions on parameters.
\end{proof}

\subsection{The infinitesimal tractor action}\label{ss:infinitesimal}
Let $E$ be a local conformal vector field, with local flow $f_s$, and write $\Lie_Eh=2\sigma_Eh$.
Let $\Pi_s$ be tractor parallel transport from $p$ to $f_s(p)$ along the flow line. The skew
endomorphism
\begin{equation*}
        A_E(p)=\frac{\dd}{\dd s}\Big|_{s=0}\Pi_s^{-1}Q_{f_s}
\end{equation*}
is called the \emph{infinitesimal tractor action} of $E$. If $T$ is a natural tensor of weight $w$,
then \eqref{natural} gives
\begin{equation}\label{Anatural}
      A_ET=\nabla_ET-w\,\sigma_ET .
\end{equation}
For $T=X$ this is the first of the following two equations. For the second see also
\cite[Section~3.2, Proposition, part~(1), p.~422]{Cap} and \cite{Go}.
\begin{equation}\label{kill}
      A_EX=Z(E)-\sigma_EX,\qquad \nabla_UA_E=\RR(U,E).
\end{equation}
Indeed, if $W(t)$ is parallel along a curve $p(t)$ with initial velocity $U$, then
$Q_{f_s}W(t)$ is parallel in $t$ for each $s$. Commuting $\nabla_t$ and $\nabla_s$
at $s=t=0$ gives $(\nabla_UA_E)W(0)=\RR(U,E)W(0)$.
Thus $E$ is recovered from the middle component of $A_EX$, and \eqref{kill} is a linear first order
system for $A_E$ along each curve. In particular the germ of $E$ is determined by the value $A_E(p)$
at one point.

Every germ of a conformal vector field on a small analytic coordinate ball extends
to the whole ball. This follows from the extension theorem of Amores
\cite[Theorem~3.3]{Am}, since the ball is simply connected and the conformal
structure is of finite type for $n\ge3$. For Killing fields see Nomizu \cite{No}.
Here is a direct argument. In a convex coordinate ball solve \eqref{kill} for the
endomorphism along straight segments from the point of the germ,
using the middle slot of $A_EX$ for $E$. The linear equation has
analytic coefficients on the entire segment and the solution depends
analytically on its endpoint. Near the center it agrees with the
original germ by uniqueness. The conformal Killing equation for the
reconstructed field then holds throughout the ball by analyticity. Consequently, the local conformal fields on such a ball form a fixed finite-dimensional
Lie algebra, and $E\mapsto A_E(p)$ is injective for each $p$ in the ball.

\subsection{Vertical fields}\label{ss:vertical}
We return to a component $N$ of $\Sigma\ne M$. All balls below are so small that they meet $N$ in a
single plaque.

\begin{definition}\label{verticaldef}
A local conformal vector field $E$ near a point of $N$ is called \emph{vertical} if $E|_N$ is a
section of $L$. The vertical fields on a ball form a vector space $\fa$.
\end{definition}

Every local conformal map preserves $\Sigma$ and $L$. Hence local conformal fields are tangent to
$N$ along $N$, and $\fa$ is an ideal in the algebra of all local conformal fields.

For $y\in\QQ$ define a skew endomorphism $S_y$ of $\TT$ by
\begin{equation}\label{S}
      S_yA=\ip yA\,K-\ip KA\,y .
\end{equation}
On the right side $y$ denotes a representative in $\ell^\perp$. The result does not depend on its
choice. We have $S_yK=0$ and $S_y(\ell^\perp)\subset\ell$, and the endomorphisms $S_y$ commute.
Every skew endomorphism that annihilates $K$ and maps $\ell^\perp$ to $\ell$ has the form $S_y$ for
a unique $y\in\QQ$.

\begin{prop}\label{vertical}
There is a parallel subbundle $\cA\subset\QQ$ over $N$ with the following properties.
\begin{enumerate}
\item On a small ball the parallel sections $y$ of $\cA$ correspond bijectively to the vertical
fields $E_y$, by
\begin{equation}\label{Ey}
       A_{E_y}|_N=S_y,\qquad E_y|_N=\ip y{\bar X}\,k .
\end{equation}
\item At each $p\in N$ some vertical field does not vanish.
\item The vertical fields commute.
\item $\bar X(p)\notin\cA_p$ for all $p\in N$.
\item If $f$ is a conformal map as in Section~\ref{ss:changes}, then $f_*E_y=\wt E_{c\bar Qy}$.
\end{enumerate}
\end{prop}
\begin{proof}
\emph{Step 1. The data along a generator.} Fix $p\in N$. We continue the adapted scale $h$ and $K$
along the generator $\gamma(v)$ through $p=\gamma(0)$. By \eqref{genbounds} they differ from fixed
local choices by bounded factors with bounded inverses, and $v$ runs through $\R$. Consider the
infinite tuple
\begin{equation*}
      \mathcal U=(1,X,T_0,T_1,T_2,\dots)
\end{equation*}
at the points of $\gamma$, in the scale $h$. On such tuples define the linear operator
\begin{equation}\label{Doperator}
   \mathcal D(t,A,U_0,U_1,\dots)=\big(0,\ tK,\ (c_0')^{-1}\iota_KU_1,\ (c_1')^{-1}\iota_KU_2,\dots\big).
\end{equation}
Since $\pa_v=k$ and $K=Z(k)$, the identities $\nabla_kX=K$ and \eqref{rec} say that
$\nabla_k\mathcal U=\mathcal D\,\mathcal U$. We grade by the $K$-degree. All components of $\mathcal
U$ have degree $\ge0$, by \eqref{strict} and $X\perp K$. The operator $\mathcal D$ raises the degree
by one. Let $\Pi_v$ be parallel transport from $p$ to $\gamma(v)$. Since $K$ is parallel,
in the parallel frame the $r$th derivative of $\Pi_v^{-1}\mathcal U(\gamma(v))$ is
$\mathcal D^r$ applied to this tuple. In each fixed tensor component this derivative
vanishes once $r$ exceeds its largest possible degree. Taylor expansion in that
component gives
\begin{equation}\label{expD}
    \mathcal U(\gamma(v))=\Pi_v\exp(v\mathcal D)\,\mathcal U(p),
\end{equation}
where each component of $\exp(v\mathcal D)\,\mathcal U(p)$ is a polynomial in $v$.

By \eqref{genbounds} $\Pi_v$ is bounded on $\ell$ and on $\QQ$, with bounded inverse. We can
therefore choose bounded isometries $\mathsf B_v\colon\TT_p\to\TT_{\gamma(v)}$ with bounded inverse
that induce the same maps on $\ell$ and $\QQ$. The composition $\mathsf B_v^{-1}\Pi_v$ fixes $K$ and
acts trivially on $\ell^\perp/\ell$. Therefore
\begin{equation}\label{yv}
       \Pi_v=\mathsf B_v\exp(S_{y(v)}),\qquad y(v)\in\QQ_p .
\end{equation}
The operators $S_y$, acting on tuples as derivations, raise the $K$-degree by one. They commute with
each other and with $\mathcal D$. The left side of \eqref{expD} is bounded in each component,
because the $T_j$ are bounded on $M$. Hence
\begin{equation}\label{boundedtower}
     \exp\big(v\mathcal D+S_{y(v)}\big)\,\mathcal U(p)\quad\text{is bounded in each component for }v\in\R .
\end{equation}

\emph{Step 2. Elimination.} We apply Lemma~\ref{elimination} with $\mathfrak v=\R\oplus\QQ_p$ and
$A_{(t,y)}=t\mathcal D+S_y$. The pairs $(v,y(v))$ stay at bounded distance from the subspace
\begin{equation*}
     \mathfrak v_0=\{(t,y):\ (t\mathcal D+S_y)\,\mathcal U(p)=0\}.
\end{equation*}
The component of this equation in $\TT$ is $tK+\ip y{\bar X}K=0$, so $t=-\ip y{\bar X}$. We define
\begin{equation}\label{Adef}
     \cA_p=\{y\in\QQ_p:\ S_y\,\mathcal U(p)=\ip y{\bar X(p)}\,\mathcal D\,\mathcal U(p)\}.
\end{equation}
Then $\mathfrak v_0=\{(-\ip y{\bar X},y):y\in\cA_p\}$, and in particular
\begin{equation}\label{ybounded}
      y(v)\ \text{stays at bounded distance from }\cA_p\ \text{for }v\in\R .
\end{equation}
Since $v$ is unbounded, $\mathfrak v_0$ is not contained in $\{0\}\oplus\QQ_p$. Hence there is
$y\in\cA_p$ with $\ip y{\bar X(p)}=1$.

\emph{Step 3. Existence.} Let $y\in\cA_p$ and $t=-\ip y{\bar X(p)}$. By commutativity
$\exp(sS_y)\,\mathcal U(p)=\exp(-st\mathcal D)\,\mathcal U(p)$. By \eqref{expD} the isometry
\begin{equation*}
     Q_s=\Pi_{-st}\exp(sS_y)\colon\TT_p\to\TT_{\gamma(-st)}
\end{equation*}
maps $\mathcal U(p)$ to $\mathcal U(\gamma(-st))$. For small $s$ Lemma~\ref{realize} gives local
conformal maps $f_s$ with $f_0=\id$ and $Q_{f_s}=Q_s$ at $p$. Their derivative at $s=0$ is a local
conformal field $E$ with
\begin{equation*}
         E(p)=\ip y{\bar X(p)}\,k,\qquad A_E(p)=S_y .
\end{equation*}
Extend $y$ as a parallel section over the box. By \eqref{flatlineeq} $\RR(U,k)=0$ for $U\in TN$.
Hence the pair $(\ip y{\bar X}k,\,S_y)$ solves \eqref{kill} along every curve in $N$, with the same
initial value as $(E,A_E)$. Thus \eqref{Ey} holds, and $E$ is vertical. If $p'$ is another point of
the box, then \eqref{Anatural} and $\sigma_E|_N=0$ give
\begin{equation*}
      S_yT_j=A_ET_j=\nabla_ET_j=\ip y{\bar X}(c_j')^{-1}\iota_KT_{j+1}\qquad\text{at }p' .
\end{equation*}
This means that $y(p')\in\cA_{p'}$, and we see that $\cA$ is parallel. Statement (2) follows from
the last sentence of Step 2.

\emph{Step 4. All vertical fields arise in this way.} Let $E$ be vertical, $E|_N=\chi k$. The local
flow of $E$ fixes the coordinate $x$. In \eqref{mob} we therefore have $\Mo=\id$ and $B=1$, and
\eqref{psi} gives $c=1$. Thus the flow has the form $v\mapsto v+q_s(x)$ on $N$, and $\chi=\chi(x)$.
Moreover $\sigma_E|_N=0$ and $A_EK=0$. By \eqref{kill} and \eqref{flatlineeq} $A_E$ is parallel
along $N$. We differentiate $A_EX=\chi K$ in the direction $U\in TN$ and get
\begin{equation*}
        A_EZ(U)=(U\chi)K .
\end{equation*}
Thus the skew endomorphism of $\QQ$ induced by $A_E$ annihilates $\bar X$ and the classes of $Z(U)$,
$U\in TN$. By \eqref{dXbar} they span the hyperplane $\bar X^\perp$. A skew endomorphism has even
rank, so it is zero. Hence $A_E|_N=S_y$ with a parallel section $y$, and $\chi=\ip y{\bar X}$. As in
Step 3 this implies $y\in\cA$. This proves (1), since $E$ is determined by $A_E(p)$.

\emph{Step 5. Brackets and naturality.} Let $E,E'$ be vertical with functions $\chi(x),\chi'(x)$.
Then $[E,E']$ is vertical and vanishes on $N$. By (1) it belongs to a section $y$ with $\ip y{\bar
X}=0$ on the box. Since $\bar X$ and its first derivatives span $\bar X^\perp$, $y$ is a multiple of
$\bar X(p)$ at each $p$. As $y$ is parallel and the line $\R\bar X$ is not constant, $y=0$. This
proves (3). Statement (5) follows from
\begin{equation*}
   Q_fS_yQ_f^{-1}A=\ip{Q_fy}A\,Q_fK-\ip{Q_fK}A\,Q_fy=c\,\wt S_{\bar Qy}A .
\end{equation*}

\emph{Step 6. Proof of (4).} Suppose $\bar X(p)\in\cA_p$. Let $E$ be the vertical field with
$A_E(p)=S_{X}$. Since $K=Z(k)$, \eqref{S} and \eqref{Theta} give
\begin{equation*}
    S_XY=Z(k),\quad S_XZ(z)=-h(k,z)X,\quad S_XX=0,\qquad\text{that is}\qquad S_X=\Theta_k .
\end{equation*}
Moreover $E(p)=\ip{\bar X}{\bar X}k=0$ and $\sigma_E(p)=0$. By \eqref{Anatural} $\Theta_kT_j(p)=0$
for all $j$. Step 1 in the proof of Lemma~\ref{fixedjet} gives $k=0$, a contradiction.
\end{proof}

\begin{cor}\label{sreduced}
The function $s$ in \eqref{leading} does not depend on $v$. Hence $j=0$ and $\psi=s$ in \eqref{psi},
and
\begin{equation}\label{psireduced}
        s(x)=c^{-r}B(x)^{a+r}\;\wt s(\Mo(x)).
\end{equation}
\end{cor}
\begin{proof}
Near $p\in N$ choose a vertical field $E_y$ with $\chi(p)\ne0$, $\chi=\ip y{\bar X}$. Its flow is
$(x,v)\mapsto(x,v+t\chi(x))$ with $B=c=1$. By \eqref{slaw} $s(x,v)=s(x,v+t\chi(x))$, hence
$\pa_vs=0$ at $p$.
\end{proof}

\section{The bilinear form on the vertical fields}\label{sec:form}

\subsection{Recurrence and isotropy}\label{ss:recurrence}
For the recurrence argument for conformal flows, compare
\cite[Proposition~3.4]{FM2}. Here we require a common infinitesimal
stabilizer of invariant tensors at every point. For background on rigid geometric
structures see \cite{Gr2,DG}. We give the argument for arbitrary closed subgroups.
A tensor may be an element of a finite direct sum of tensor powers.

\begin{lemma}\label{isotropy}
Let $G_1\subset G$ be a closed noncompact subgroup and $O\subset M$ an open $G_1$-invariant set.
Suppose $G_1$ preserves a smooth metric $\bar h$ on $O$ in the conformal class, with finite volume.
Then for every $q\in O$ there is $0\ne J\in\mathfrak{so}(T_qM,\bar h_q)$, either nilpotent or
diagonalizable over $\R$, that annihilates the values at $q$ of all smooth $G_1$-invariant tensor
fields on $O$.
\end{lemma}
\begin{proof}
\emph{Recurrence.} For almost every $q\in O$ there is a sequence $f_i\in G_1$ that leaves every
compact subset of $G_1$ and satisfies $f_i(q)\to q$. To see this let $U\subset O$ be open and
$C\subset G_1$ compact with $C=C^{-1}$. Let $U'$ be the set of $q\in U$ with $f(q)\notin U$ for all
$f\in G_1\setminus C$. Choose $f_i\in G_1$ with $f_i^{-1}f_j\notin C$ for $i\ne j$. The sets
$f_i(U')$ are disjoint and have the same volume. Therefore $U'$ is a null set. Now use a countable
basis of open sets and a compact exhaustion of $G_1$.

\emph{Noncompact stabilizers.} Let $q$ and $f_i$ be as above and write $L_i=Df_i(q)$ in local
orthonormal frames of $\bar h$. If $\bar h=\rho^2g$, then $\lambda_f=\rho/(\rho\circ f)$ for $f\in
G_1$. Hence $\xi_{f_i}(q)$ is bounded if $L_i$ is. By Lemma~\ref{twojets} the $L_i$ leave every
compact subset of $O(1,n-1)$. Let $\tau$ be an invariant tensor field. Then
$L_i\tau(q)=\tau(f_i(q))\to\tau(q)$. The orbit is locally closed \cite{Zi}. Indeed it is semialgebraic,
so it has a relatively open smooth piece of full dimension. By
transitivity every point has such a neighborhood. The orbit map is a
submersion onto this manifold by the constant rank theorem and
transitivity. Thus there are $B_i\to I$ with
$L_i\tau(q)=B_i\tau(q)$. Hence the elements $B_i^{-1}L_i$ of the stabilizer of $\tau(q)$ leave every
compact set. The stabilizer is real algebraic and hence has finitely many connected
components by Whitney's theorem \cite[Theorem~3.6]{PR}. Thus its identity component
is noncompact. For completeness, if every
element of its Lie algebra were semisimple with purely imaginary
spectrum, $-\tr(AB)$ would be a positive definite invariant product
on that algebra. Its derived algebra, being compact semisimple, would
integrate to a compact subgroup. The center would exponentiate into
a relatively compact group by simultaneous complex diagonalization.
Their product would contain the identity component, contrary to its
closedness and noncompactness. Thus some element has nonzero
hyperbolic or nilpotent part in its real Jordan decomposition. These
parts are skew for the Lorentz form and annihilate the tensor.
Indeed on a tensor power the sums of the corresponding slot actions
are the commuting hyperbolic, elliptic and nilpotent parts. Each
annihilates any vector killed by the sum, as is seen on the joint
generalized eigenspaces. The same argument applies to the metric
itself.

\emph{All points.} Let $q\in O$ be arbitrary. The common annihilator in $\mathfrak{so}(T_qM,\bar
h_q)$ of all invariant tensors at $q$ is given by linear equations, so finitely many tensors
suffice. Put them into one tensor $\tau$. Choose recurrent points $q_i\to q$ and generators $J_i$ as
above for $\tau(q_i)$, of norm one in an auxiliary metric. A limit $J\ne0$ annihilates $\tau(q)$ and
has real spectrum. Its diagonalizable part and its nilpotent part also annihilate $\tau(q)$, and one
of them is not zero.
\end{proof}

\subsection{Isotropy fields outside of \texorpdfstring{$\Sigma$}{Sigma}}\label{ss:isofields}
Let $q\notin\Sigma$ and let $\phi$ be a scalar invariant of weight $-a$ with $\phi(q)\ne0$. The
metric $\bar h=|\phi|^{2/a}g$ on $O=\{\phi\ne0\}$ is invariant, and its volume
$\int_O|\phi|^{n/a}\,\dV_g$ is finite. In the splitting of $\bar h$ the tractor tensors $T_j$ become
collections of ordinary invariant tensors. Let $J_q$ be the endomorphism of Lemma~\ref{isotropy} for
these tensors, extended by zero to $X$ and $Y$. The isometries $\exp(sJ_q)$ of $\TT_q$ preserve $X$
and all $T_j(q)$. By Lemma~\ref{realize} there is a local conformal field $F_q$ with
\begin{equation}\label{off}
      F_q(q)=0,\qquad \nabla F_q(q)=J_q,\qquad A_{F_q}(q)=\diag(0,J_q,0).
\end{equation}

\begin{lemma}\label{realspectrum}
The operator $\ad F_q=[F_q,\cdot\,]$ on the local conformal fields has real spectrum. If $J_q$ is
nilpotent, $\ad F_q$ is nilpotent. Otherwise its nonzero eigenvalues are contained in
$\{\omega,-\omega\}$ for one number $\omega>0$.
\end{lemma}
\begin{proof}
The map $E\mapsto A_E(q)$ is injective, and it intertwines push-forward by the flow of $F_q$ with
conjugation by $\exp(sA_{F_q}(q))$. Hence $\ad F_q$ is equivalent, up to sign, to the restriction of
$\ad\big(\diag(0,J_q,0)\big)$ to an invariant subspace of $\mathfrak{so}(2,n)\cong\Lambda^2\TT_q$.
If $J_q\in\mathfrak{so}(1,n-1)$ is diagonalizable and nonzero, then its eigenvalues are
$\omega,-\omega$, each with a null eigenline, and $0$. The eigenvalues on $\Lambda^2\TT_q$ are sums
of two of these with different eigenvectors, hence $0,\pm\omega$.
\end{proof}

\subsection{The Gram matrix}\label{ss:gram}
Let $N$ be a component of $\Sigma\ne M$ and let $\cA\subset\QQ$ be the bundle of
Proposition~\ref{vertical}. We denote by $q_\cA$ the restriction of the metric of $\QQ$ to $\cA$,
and put $s_0=\dim\cA$. In an adapted chart with scale $h$ let $u$ be an analytic function that
defines $N$ and satisfies $\dd u=\theta$ on $N$.

\begin{prop}\label{gram}
The vertical fields near a point of $N$ have the following properties.
\begin{enumerate}
\item $2\le s_0\le m+1$.
\item For parallel sections $y,y'$ of $\cA$
\begin{equation}\label{grammatrix}
      h(E_y,E_{y'})=u^2\ip y{y'}+O(u^3).
\end{equation}
\item Let $y_1,\dots,y_{s_0}$ be a parallel basis of $\cA$. Near $N$ and outside of $N$ the fields
$E_{y_i}$ are linearly independent. The distribution they span extends to an analytic integrable
distribution $\mathcal E$ of rank $s_0$ near $N$, with $L\subset\mathcal E|_N\subset TN$.
\item $q_\cA$ is either Lorentzian, or positive semidefinite with a one-dimensional radical.
\end{enumerate}
\end{prop}
\begin{proof}
We work near a point $p\in N$ in an adapted chart with $x(p)=0$. Let $l$ be the null vector at $p$
with $h(k,l)=1$ that is orthogonal to the vectors $\pa_i=\pa_{x_i}$. Let $\gamma$ be the
$h$-geodesic with $\gamma(0)=p$ and $\dot\gamma(0)=l$.

\emph{Step 1. A vertical field that vanishes at $p$.} Choose $t_i\to0$, $t_i\ne0$, and put
$q_i=\gamma(t_i)$. Since the components of $\Sigma$ are isolated, $q_i\notin\Sigma$. We extend the
fields $F_{q_i}$ to a common ball, normalize them in the finite-dimensional algebra of local
conformal fields and pass to a limit. This gives multiples $F_i$ of $F_{q_i}$ with $F_i\to F_*\ne0$.
By \eqref{off}
\begin{equation*}
   F_*(p)=0,\qquad \sigma_{F_*}(p)=0,\qquad \nabla F_*(p)\ \text{has real spectrum.}
\end{equation*}
The skew endomorphism $\nabla F_*(p)$ preserves $T_pN$ and $L_p$. On the positive definite quotient
$T_pN/L_p$ it is skew with real spectrum, hence zero. Therefore the flow $f_s$ of $F_*$ acts on the
$x$-variable by M\"obius germs $\Mo_s$ with $\Mo_s(0)=0$, $D\Mo_s(0)=I$. Let $\zeta_s=\dd\log
B_s(0)$. For the iterates of $f_s$ we have $\zeta_{js}=j\,\zeta_s$, whereas Lemma~\ref{distort} with
$b_0=1$ bounds $|\zeta_{js}|$ for all $j$. It follows that $\zeta_s=0$, and $\Mo_s=\id$ by
\eqref{mobformula}. Thus $F_*$ is vertical.

\emph{Step 2. The derivative.} Let $y\ne0$ be a parallel section of $\cA$ with $\ip y{\bar X(p)}=0$,
and put $\chi=\ip y{\bar X}$ and $z=\grad_x\chi(0)$. Then $z\ne0$. Otherwise $y$ is orthogonal to
$\bar X$ and to its first derivatives at $p$, so $y\in\R\bar X(p)$, which contradicts
Proposition~\ref{vertical}(4). Moreover
\begin{equation}\label{shear}
     \nabla E_y(p):\qquad k\mapsto0,\qquad \pa_i\mapsto z_ik,\qquad l\mapsto-z .
\end{equation}
The first two values follow from $E_y|_N=\chi(x)k$, the third one from skewness.

Now (1) is clear. By Step 1 there is a nonzero $y\in\cA_p$ with $\ip y{\bar X(p)}=0$, and by
Proposition~\ref{vertical}(2) there is one with $\ip y{\bar X(p)}\ne0$. Hence $s_0\ge2$. As $\bar
X\notin\cA$, $s_0\le\dim\QQ-1=m+1$.
In particular $s_0=2$ if $m=1$.

\emph{Step 3. Proof of (2).} By polarization we may take $y=y'$. Put $E=E_y$, $A=A_E$ and $\chi=\ip
y{\bar X}$. By \eqref{kill} $h(E,E)=\ip{AX}{AX}$. Along $\gamma$ we have
$\nabla_{\dot\gamma}(AX)=AZ(\dot\gamma)$, since $\nabla_{\dot\gamma}A=\RR(\dot\gamma,E)$ annihilates
$X$. At $p$
\begin{equation*}
     AX=\chi K,\qquad AZ(l)=S_yZ(l)=\ip y{Z(l)}K-y .
\end{equation*}
As $y\perp K$, the coefficients of $t^0$ and $t^1$ in $\ip{AX}{AX}$ vanish. The coefficient of $t^2$
is
\begin{equation*}
   \ip{AZ(l)}{AZ(l)}+\chi\,\ip K{\nabla_l(AZ(\dot\gamma))}
   =\ip yy+\chi^2\,\ip K{\RR(l,k)Z(l)}+\chi\,\ip K{A\nabla_lZ(\dot\gamma)} .
\end{equation*}
The second term is $\chi^2W(l,k,k,l)=0$ by \eqref{WCdegree}. The third term vanishes because $AK=0$.
Finally $u=t+O(t^2)$ along $\gamma$. This proves \eqref{grammatrix}, since $p$ and $l$ are
arbitrary.

\emph{Step 4. Proof of (3).} We may choose the basis such that $\ip{y_1}{\bar X(p)}=1$ and
$\ip{y_i}{\bar X(p)}=0$ for $i\ge2$. Let $\chi_i=\ip{y_i}{\bar X}$, and let $a_i$ be analytic
functions near $p$ with $a_i|_N=\chi_i/\chi_1$. The fields $E_{y_i}-a_iE_{y_1}$ vanish on $N$. So
\begin{equation*}
     E_{y_1},\qquad E_i'=u^{-1}(E_{y_i}-a_iE_{y_1})\quad(2\le i\le s_0)
\end{equation*}
are analytic. By \eqref{shear} $E_i'(p)\equiv-\grad_x\chi_i(0)\pmod k$. These gradients are linearly
independent, by Step 2 applied to linear combinations. Therefore the $s_0$ fields are linearly
independent near $p$ and span a distribution $\mathcal E$. The same computation at the other points
of $N$ shows $\mathcal E|_N\subset TN$. Outside of $N$ the distribution is spanned by commuting
fields. It is therefore integrable there, and on $N$ by continuity.

\emph{Step 5. Proof of (4).} Since $\cA$ is a subspace of dimension at least two of a Lorentzian
space, it remains to show that $q_\cA$ is not positive definite. Suppose it is. The flow of the
field $F_i$ of Step 1 acts on $\cA$ by similarities, by Proposition~\ref{vertical}(5). By
Lemma~\ref{realspectrum} its generator has real spectrum. A similarity generator is the sum of a
scalar and a skew endomorphism. Hence it is a scalar, and $[F_i,E]=-\omega_iE$ for all $E\in\fa$
with some $\omega_i\in\R$. At the zero $q_i$ of $F_i$ this reads
\begin{equation*}
       \nabla F_i(q_i)\,E(q_i)=\omega_i\,E(q_i),\qquad E\in\fa .
\end{equation*}
The endomorphism $\nabla F_i(q_i)$ is skew. If $\omega_i\ne0$, the values $E(q_i)$ form a totally
isotropic space. By (3) its dimension is $s_0\ge2$, which is impossible in a Lorentzian space. Thus
$\omega_i=0$. We take $E=F_*$ and use $F_*(q_i)=t_i\nabla_lF_*(p)+O(t_i^2)$. After division by $t_i$
we obtain in the limit
\begin{equation*}
      \nabla F_*(p)\big(\nabla F_*(p)\,l\big)=0 .
\end{equation*}
But by \eqref{shear} the left side is $-|z|^2k\ne0$. This contradiction proves (4).
\end{proof}

\begin{remark}[The flat model]\label{flatmodel}
Formulas \eqref{Ey} and \eqref{grammatrix} are explicit for $h=2\,\dd u\,\dd v+|\dd x|^2$ and
$N=\{u=0\}$. Let $e_1,\dots,e_m$ be the standard basis of $\R^m$. The conformal fields with
$E_y|_N=\ip y{\bar X}\,\pa_v$ are
\begin{equation*}
   E_{e_\infty}=\pa_v,\qquad E_{e_i}=x_i\pa_v-u\,\pa_i,\qquad
   E_{e_0}=u^2\pa_u+u\,x\cdot\pa_x-\tfrac12|x|^2\pa_v .
\end{equation*}
They commute, and $h(E_y,E_{y'})=u^2\ip y{y'}$ without an error term. In this example all tensors $T_j$
vanish. It only serves as an illustration.
\end{remark}

We call the component $N$ \emph{of Lorentzian type} or \emph{of degenerate type} according to the
two cases in Proposition~\ref{gram}(4).

\section{From germs to an invariant metric. Components of Lorentzian type}\label{sec:tube}

\subsection{Gluing}\label{ss:gluing}
Let $\varnothing\ne\Sigma\ne M$ and let $G_1\subset G$ be the finite index subgroup that preserves
each component of $\Sigma$.

\begin{lemma}\label{tubes}
Suppose that along each component $N$ of $\Sigma$ there are germs of real analytic functions
$\Omega_N>0$ and $I_N\ge0$ with $I_N^{-1}(0)=N$, such that
\begin{equation}\label{germ}
      \Omega_N=\lambda_f\,(\Omega_N\circ f),\qquad I_N=I_N\circ f\qquad(f\in G_1)
\end{equation}
as germs along $N$. Then there is a positive smooth function $\Omega$ on $M$ with
$\Omega=\lambda_f\,(\Omega\circ f)$ for all $f\in G$.
\end{lemma}
\begin{proof}
If the germs are defined on an orientation cover of a neighborhood of $N$, we replace them by their
sums over the sheets. The canonical lifts permute the sheets, so \eqref{germ} descends. Positivity
and the zero set of $I_N$ are preserved.

Since $N$ is compact, the germs are given by functions on a neighborhood of $N$. Choose disjoint
closed tubes around the components, contained in these neighborhoods, and choose $\eps>0$ smaller
than the minimum of the functions $I_N$ on their boundaries. Let $\mathcal U_N$ be the component of
$\{I_N<\eps\}$ in the tube around $N$ that contains $N$. Every $f\in G_1$ maps $\mathcal U_N$ to
itself. To see this, join a point of $\mathcal U_N$ to $N$ by a path $\gamma$ in $\mathcal U_N$. As
long as $f\circ\gamma$ stays in the tube, analytic continuation gives
$I_N(f(\gamma(t)))=I_N(\gamma(t))<\eps$. Hence $f\circ\gamma$ does not reach the boundary of the
tube. The same argument for $f^{-1}$ gives equality. In particular \eqref{germ} holds on $\mathcal
U_N$.

Let $\chi\ge0$ be a smooth function on $\R$ that is one near $0$ and supported in
$(-\eps/2,\eps/2)$. The sum $S$ of the functions $\chi(I_N)\,\Omega_N$ on the sets $\mathcal U_N$,
extended by zero, is smooth on $M$ and satisfies $S=\lambda_f(S\circ f)$ for $f\in G_1$. The set
where $S$ is not positive is a compact subset of $M\setminus\Sigma$. Hence there are scalar
invariants $\phi_1,\dots,\phi_\nu$ of weights $-a_1,\dots,-a_\nu$ without common zeros on this set.
Let $a_0$ be a common multiple of the numbers $2a_i$ and put
\begin{equation}\label{gluedscale}
      \Omega=\Big(S^{a_0}+\sum_{i=1}^\nu\phi_i^{\,a_0/a_i}\Big)^{1/a_0} .
\end{equation}
All summands are nonnegative and are multiplied by $\lambda_f^{-a_0}$ under composition with $f$.
The sum is positive. Therefore $\Omega$ has the required property for $G_1$. The average
\eqref{cosetaverage} gives it for $G$.
\end{proof}

\subsection{A normalizing factor}\label{ss:factor}
Let $\phi$ be the invariant of Section~\ref{ss:firstderivative}. We replace it by $\phi^2$, so that
$a$ and $r$ are even from now on. Let $g$ be any analytic metric in the class and $u$ an analytic function
that defines $N$. In each adapted chart we look for a function $U_g>0$ outside of $N$ with
\begin{equation}\label{Uorder}
       U_g=|u|\cdot(\text{positive analytic function near }N),
\end{equation}
which transforms under conformal maps between adapted charts by
\begin{equation}\label{Ulaw}
      U_{\wt g}\circ f=\frac\lambda c\,U_g\qquad\text{if}\quad f^*\wt g=\lambda^2g .
\end{equation}
Here $c$ is the constant of $f$ in \eqref{mob}. Changes of charts and of the metric are included.
Given such a factor, we put
\begin{equation}\label{hatted}
     \wh g=U_g^{-2}g,\qquad \wh\phi=U_g^a\,\phi_g .
\end{equation}
By \eqref{Ulaw} and \eqref{invpoly} both are independent of the metric $g$, and
\begin{equation}\label{hatlaw}
       f^*\wh g=c^2\,\wh g,\qquad \wh\phi\circ f=c^{-a}\,\wh\phi .
\end{equation}
Here and in similar formulas below, the objects on the left are those of the target chart. Thus the
conformal maps act on the pair $(\wh g,\wh\phi)$ through the constants $c$ only. The price is that
$\wh g$ is singular along $N$.

\subsection{Components of Lorentzian type}\label{ss:lorentz}
\begin{prop}\label{lorcase}
If $N$ is of Lorentzian type, germs $\Omega_N,I_N$ as in Lemma~\ref{tubes} exist along $N$.
\end{prop}
\begin{proof}
\emph{Step 1. The factor.} Let $y_1,\dots,y_{s_0}$ be a parallel basis of $\cA$ and put
\begin{equation}\label{Ulor}
     U_g=\left|\frac{\det\big(g(E_{y_i},E_{y_j})\big)}{\det\big(\ip{y_i}{y_j}\big)}\right|^{1/(2s_0)} .
\end{equation}
This does not depend on the basis. By \eqref{grammatrix} the determinant in the numerator is
$u^{2s_0}$ times a function that is nonzero near $N$, so \eqref{Uorder} holds. A conformal map $f$
sends $E_{y_i}$ to $\wt E_{c\bar Qy_i}$. The Gram determinant of $c\bar Qy_i$ is
$c^{2s_0}\det(\ip{y_i}{y_j})$. This gives \eqref{Ulaw}. The flows of vertical fields have $B=c=1$,
and they preserve each $E_y$, since the vertical fields commute. By \eqref{hatlaw} they also
preserve $\wh g$ and $\wh\phi$.

\emph{Step 2. The quotient.} Let $\pi$ be a local quotient map for the integrable distribution
$\mathcal E$ of Proposition~\ref{gram}(3), with analytic coordinates $(t,y)$ on the quotient such
that $N=\{t=0\}$. Outside of $N$, but near $N$, the spaces $\mathcal E$ are Lorentzian by
\eqref{grammatrix}. Therefore
\begin{equation*}
     \gamma^{-1}(\alpha,\beta)=\wh g^{-1}(\pi^*\alpha,\pi^*\beta)=U_g^2\,g^{-1}(\pi^*\alpha,\pi^*\beta)
\end{equation*}
is positive definite on covectors of the quotient. It descends to the quotient, because the flows of
the vertical fields are transitive on the leaves of $\mathcal E$ outside of $N$. In this way we
obtain a Riemannian metric $\gamma$ and a function $\wh\phi$ on $\{t\ne0\}$. By \eqref{hatlaw} maps
and changes of charts act by
\begin{equation}\label{gammalaw}
       \bar f^*\gamma=c^2\gamma,\qquad \wh\phi\circ\bar f=c^{-a}\wh\phi .
\end{equation}

\emph{Step 3. Behavior near $t=0$.} We claim that
\begin{equation}\label{quotmetric}
   \gamma=t^{-2}\,\mathsf C(t,y)\Big[\Big(\frac{\dd t}t,\dd y\Big),\Big(\frac{\dd t}t,\dd y\Big)\Big],\qquad \wh\phi=t^{a+r}P(t,y),
\end{equation}
where the symmetric matrix $\mathsf C$ is analytic and positive definite up to $t=0$, and $P$ is
analytic with $P(0,\cdot)\not\equiv0$ on every open set.
When $s_0=n-1$, in particular when $n=3$, the quotient has only the
coordinate $t$. In this case the matrices below have just their $tt$ entry.

Let $\mathsf G$ be the matrix of $g^{-1}$ on the covectors $\pi^*\dd t,\pi^*\dd y_i$. At $t=0$ the
covector $\pi^*\dd t$ is a multiple of $\theta$, hence null, and it is orthogonal to the $\pi^*\dd
y_i$, since $\dd y_i(k)=0$. The $\dd y$-block is positive definite. By the formula for complementary
minors, $\det\mathsf G$ equals, up to a nonvanishing factor, the determinant of $g$ on $\mathcal E$
in the frame $E_{y_1},E'_i$ of Proposition~\ref{gram}. The Gram determinant of the $E_{y_i}$ has
order $2s_0$ in $u$. The passage to the frame $E_{y_1},E_i'$ divides it by $u^{2(s_0-1)}$. Hence
$\det\mathsf G$ vanishes to order exactly two. The mixed entries of $\mathsf G$ are $O(t)$, and it
follows that the entry $g^{-1}(\pi^*\dd t,\pi^*\dd t)$ is $O(t^2)$. Thus
\begin{equation*}
      \mathsf G=\diag(t,1)\,\mathsf G'\,\diag(t,1),\qquad \det\mathsf G'(0,y)\ne0 .
\end{equation*}
Since $\mathsf G'$ is positive definite for $t\ne0$, it is positive definite at $t=0$. As
$U_g^2/t^2$ is analytic and positive, inversion gives the first formula in \eqref{quotmetric}. The
second one follows from \eqref{leading} and \eqref{Uorder}, because $\phi_h=u^r(s+O(u))$.

\emph{Step 4. Norms of derivatives.} Let $\mathsf H_j=|(\nabla^\gamma)^j\wh\phi|_\gamma^2$. We
substitute $t=\eps z$ with $z$ near $1$. By \eqref{quotmetric} the metric $\eps^2\gamma$ and the
function $\eps^{-a-r}\wh\phi$ extend analytically to $\eps=0$, with values
\begin{equation}\label{cone}
     \gamma_0=z^{-2}\,\mathsf C(0,y)\Big[\Big(\frac{\dd z}z,\dd y\Big),\Big(\frac{\dd z}z,\dd y\Big)\Big],\qquad \phi_0=z^{a+r}P(0,y).
\end{equation}
Since $|(\nabla)^j\eps^{-a-r}\wh\phi|^2_{\eps^2\gamma}=\eps^{-2(a+r+j)}\mathsf H_j$, we get
\begin{equation}\label{Hexp}
      \mathsf H_j=t^{2(a+r+j)}\,h_j(t,y),\qquad h_j(0,y)=\big|(\nabla^{\gamma_0})^j\phi_0\big|^2_{\gamma_0}(1,y),
\end{equation}
with analytic functions $h_j$. The dilation $z\mapsto\varrho z$ maps $\gamma_0$ to
$\varrho^{-2}\gamma_0$ and $\phi_0$ to $\varrho^{a+r}\phi_0$. Therefore the squared norm in
\eqref{Hexp} is homogeneous in $z$ of degree $2(a+r+j)>0$. If it is positive at a point, its
$z$-derivative is not zero there, and hence $h_{j+1}(0,y)>0$. At each $y$ some derivative of
$\phi_0$ is nonzero, by analyticity. By compactness there is one $J$ such that $h_J(0,\cdot)>0$ and
$h_{J+1}(0,\cdot)>0$ on the smaller boxes of a finite cover of $N$.

\emph{Step 5. The germs.} Near $N$ and outside of $N$ put
\begin{equation}\label{lorgerms}
     S=\Big(\frac{\mathsf H_{J+1}}{\mathsf H_J}\Big)^{1/2},\qquad \Omega_N=\frac S{U_g},\qquad I_N=\frac{\mathsf H_J}{S^{2(a+J)}} .
\end{equation}
By \eqref{Hexp} $S$ is $|t|$ times a positive analytic function. Hence $\Omega_N$ extends to a
positive analytic function, and $I_N$ is $t^{2r}$ times a positive analytic function. From
\eqref{gammalaw} we get $\mathsf H_j\circ\bar f=c^{-2(a+j)}\mathsf H_j$, and therefore $S\circ
f=S/c$ and $I_N\circ f=I_N$. With \eqref{Ulaw}
\begin{equation*}
      \Omega_N\circ f=\frac{S/c}{(\lambda/c)\,U_g}=\lambda^{-1}\Omega_N .
\end{equation*}
This is \eqref{germ}. For changes of charts it shows that $\Omega_N$ and $I_N$ are well defined
along $N$.
\end{proof}

\section{Components of degenerate type: the radical field is null}\label{sec:radical}

In this section $N$ is a component of degenerate type. By definition the radical of $q_\cA$ is a
parallel null line in $\cA$.

\subsection{Similarity charts}\label{ss:simcharts}
By Proposition~\ref{vertical}(4) the null vector $\bar X$ is not proportional to the radical, hence
not orthogonal to it. We can therefore choose the adapted charts such that $e_\infty$ spans the
radical. Since $\cA\subset e_\infty^\perp=\R e_\infty\oplus\R^m$,
\begin{equation}\label{Dsplit}
      \cA=\R e_\infty\oplus D,\qquad D\subset\R^m,\qquad d=\dim D=s_0-1\ge1 .
\end{equation}
Let $x_1,\dots,x_d$ be orthonormal coordinates on $D$ and let $e_1,\dots,e_d$ be the corresponding
basis. Write $E_0=E_{e_\infty}$ and $E_i=E_{e_i}$. By \eqref{Ey} and \eqref{flatX}
\begin{equation}\label{basisV}
     E_0|_N=k,\qquad E_i|_N=x_i\,k\quad(1\le i\le d).
\end{equation}
The conformal maps preserve the radical. Hence the M\"obius maps in \eqref{mob} are similarities,
and $B$, $F=cB$ are constants:
\begin{equation}\label{sim}
    \wt x=BOx+x_0,\qquad\wt v=Fv+q(x),
\end{equation}
where $O\in O(m)$ maps $D$ to $\wt D$. We write $\psi$ for the function $s$ in \eqref{psireduced}.
In terms of $B$ and $F$
\begin{equation}\label{simpsi}
      \psi(x)=B^{a+2r}F^{-r}\,\wt\psi(BOx+x_0).
\end{equation}

\begin{lemma}\label{boundedparts}
Let $p\in N$. We continue an adapted chart along the generator through $p$. Let $\Pi_v$ be as in
Proposition~\ref{vertical}.
\begin{enumerate}
\item If $A\in\ell_p^\perp$ has a class in $\QQ_p$ that is orthogonal to $\cA_p$, then $\Pi_vA$ is
bounded for $v\in\R$.
\item This applies to the tractor $A=Y$ of the adapted scale at $p$. Its class in $\QQ$ is
$e_\infty$.
\item Let $V\in\R^m$ with $V\perp D$. In the continued transformations \eqref{sim} along this
generator $|\dd q(V)|\le C$, with a constant that depends on $p$ and $V$.
\end{enumerate}
\end{lemma}
\begin{proof}
For $A\in\ell_p^\perp$ \eqref{yv} gives $\Pi_vA=\mathsf B_v\big(A+\ip{y(v)}A\,K\big)$. By
\eqref{ybounded} the number $\ip{y(v)}A$ is bounded if $A\perp\cA_p$. This proves (1).

Since $K=Z(k)$, $Y\in\ell^\perp$. The class $\bar Y$ is null, $\ip{\bar Y}{\bar X}=1$, and $\bar Y$
is orthogonal to the classes $\pa_i\bar X$ of $Z(\pa_i)$. By \eqref{flatX} $e_\infty$ has the same
products with $\bar X$ and $\pa_i\bar X=e_i-x_ie_\infty$. These vectors span $\bar X^\perp$. Hence
$\bar Y-e_\infty\in\R\bar X$. As both vectors are null, $\bar Y=e_\infty$. It is orthogonal to
$\cA$.

For (3) note that $\nabla_k\pa_i=\nabla_{\pa_i}k=0$ and $\Sch_h(k,\pa_i)=0$ on $N$ by
\eqref{adapted}. By \eqref{frameder} $Z(\pa_i)$ is parallel along the generators. At a change of
charts no component along $X$ appears, since $B$ is constant on $N$. For $V\perp D$ the class
$V-(x\cdot V)e_\infty$ of $Z(V)$ is orthogonal to $\cA_p$. By (1) $Z(V)$ is bounded along the
generator. In an endpoint chart the vector $V$ is equal to $BOV+\dd q(V)\,\pa_{\wt v}$, and
$B\asymp1$. Therefore $\dd q(V)$ is bounded.
\end{proof}

\subsection{The radical field}\label{ss:radicalfield}
By \eqref{grammatrix} $h(E_0,E_i)=O(u^3)$ for $0\le i\le d$. In fact these products vanish.

\begin{prop}\label{actualnull}
In a neighborhood of $N$ we have $h(E_0,E_i)=0$ for $0\le i\le d$.
\end{prop}
\begin{proof}
\emph{Step 1. Brackets.} Let $E$ be a local conformal field near a point of $N$. By \eqref{sim} its
restriction to $N$ has the form
\begin{equation}\label{Eform}
    E|_N=\big(a_E+(\beta_EI+R_E)x\big)\cdot\pa_x+\big(\alpha_Ev+q_E(x)\big)\pa_v,
\end{equation}
with constants $a_E\in\R^m$, $\alpha_E,\beta_E\in\R$ and a skew matrix $R_E$ that preserves $D$. Put
$\xi_E=\alpha_E-\beta_E$. The numbers $\beta_E,\alpha_E,\xi_E$ are the infinitesimal changes of
$\log B,\log F,\log c$. Therefore they vanish on brackets and on $\fa$. Computing on $N$ we obtain
\begin{equation}\label{adV}
     [E,E_0]=-\alpha_EE_0,\qquad [E,E_i]=(a_E)_iE_0+\sum_{j=1}^d(R_E)_{ij}E_j-\xi_EE_i .
\end{equation}
These identities hold everywhere, since vertical fields are determined by their restrictions to $N$.

\emph{Step 2. Relations at zeros of isotropy fields.} Suppose that some product $h(E_0,E_i)$ does
not vanish identically. The normal null geodesics in the proof of Proposition~\ref{gram} cover a
neighborhood of $N$. Hence there is such a geodesic $\gamma$, starting at a point $p\in N$, along
which the first row of the Gram matrix of $E_0,\dots,E_d$ is not identically zero. We choose the
chart with $x(p)=0$. This changes the $E_i$ by multiples of $E_0$, which does not affect the
assumption. By analyticity the first row is nonzero at $\gamma(t)$ for all small $t\ne0$. Let
$q_j=\gamma(t_j)$, $F_j$ and $F_*$ be as in Step 1 of the proof of Proposition~\ref{gram}. We index
the constants of $F_j$ in \eqref{Eform} by $j$.

We have $F_*=E_y$ with $y\in\cA$, and $\chi_*=\ip y{\bar X}$ vanishes at $p$. By \eqref{Dsplit}
$\chi_*(x)=z_*\cdot x$ with $0\ne z_*\in D$. From $F_j(q_j)=0$ and \eqref{shear} we get
$F_j(p)=-t_j\nabla_lF_j(p)+O(t_j^2)$, and therefore
\begin{equation}\label{az}
         a_j/t_j\longrightarrow z_*\in D\setminus\{0\}.
\end{equation}
By Lemma~\ref{realspectrum} $\ad F_j$ has real spectrum on $\fa$. By \eqref{adV} this forces
$R_j|_D=0$.

At $q_j$ write the Gram matrix as $\left(\begin{smallmatrix}g_0&\mathbf g^\T\\\mathbf g&\mathsf
G\end{smallmatrix}\right)$, with $\mathbf g=(h(E_0,E_i))_{i\ge1}$, and put $A_j=\pr_Da_j$. By
\eqref{grammatrix}
\begin{equation}\label{gramasym}
       g_0=O(|t_j|^3),\qquad \mathbf g=O(|t_j|^3),\qquad \mathsf G=t_j^2(I+O(t_j)).
\end{equation}
Since $F_j(q_j)=0$ and $\sigma_{F_j}(q_j)=0$, we have $h([F_j,E],E')+h(E,[F_j,E'])=0$ at $q_j$ for
all vertical fields $E,E'$. We insert \eqref{adV} and obtain, omitting the index $j$ of the
constants,
\begin{equation}\label{gramrelations}
    \alpha g_0=0,\qquad g_0A=(\alpha+\xi)\,\mathbf g,\qquad A\mathbf g^\T+\mathbf gA^\T=2\xi\,\mathsf G .
\end{equation}
Here $A\ne0$ for large $j$.

\emph{Step 3. The case $d\ge2$.} We evaluate the last equation in \eqref{gramrelations} on a vector
$w\ne0$ with $w\perp A$. It gives $0=2\xi\,w^\T\mathsf Gw$, so $\xi=0$. Then $A\mathbf g^\T+\mathbf
gA^\T=0$ and hence $\mathbf g=0$. Now the first two equations give $g_0=0$. The first row vanishes
at $q_j$, a contradiction.

\emph{Step 4. The case $d=1$.} Now $A$, $\mathbf g$ and $\mathsf G$ are numbers and $\xi=A\mathbf
g/\mathsf G$. If $\mathbf g=0$, then $\xi=0$ and $g_0A=0$, so the first row vanishes, a
contradiction. Hence $\xi_j\ne0$, and $\xi_j=O(t_j^2)$ by \eqref{az} and \eqref{gramasym}. If
$\alpha=0$, then $\beta=-\xi$. If $\alpha\ne0$, then $g_0=0$, so $\alpha=-\xi$ and $\beta=-2\xi$. We
claim that
\begin{equation}\label{alphazero}
          \alpha_j=0,\qquad \beta_j=-\xi_j .
\end{equation}
The map $E\mapsto(a_E)_1+\beta_Ex_1$ is a homomorphism from the local conformal fields to the affine
fields on the line $D$. Its image is a finite-dimensional space. It contains the limit of the images
of $t_j^{-1}F_j$, which by \eqref{az} and $\beta_j/t_j\to0$ is a nonzero translation. It follows
that $-\beta_j$ is an eigenvalue of $\ad F_j$. By \eqref{adV} $-\xi_j$ is an eigenvalue on $\fa/\R
E_0$. Both are nonzero, so $|\beta_j|=|\xi_j|$ by Lemma~\ref{realspectrum}. This proves
\eqref{alphazero}.

\emph{Step 5. Translations.} Let $\mathfrak t\subset\R^m$ be the space of all $a_E$ with
$\beta_E=0$, $R_E=0$. It is invariant under the matrices $\beta_EI+R_E$, and so is $\mathfrak
t^\perp$. The action of $\ad F_j$ on the space of linear parts $\{\beta_EI+R_E\}$ is given by the
commutator with $R_j$. It is skew for the product $\tr(A^\T B)$ and has real spectrum, so it is
zero. Hence the brackets $[F_j,E]$ project to translations in $\mathfrak t$. Consider the induced
affine fields on $\mathfrak t^\perp$. The one induced by $F_j$ commutes with all others. Its linear
part $\beta_jI+R_j$ is invertible, because $\beta_j\ne0$ and $R_j$ is skew. Therefore it has exactly
one zero $x_*\in\mathfrak t^\perp$, and $x_*$ is a zero of all induced fields. In particular $x_*$
does not depend on $j$, and
\begin{equation*}
       \pr_{\mathfrak t^\perp}a_j=-(\beta_jI+R_j)x_* .
\end{equation*}
Let $e$ be a unit vector in the line $D$. Since $R_je=0$, the product with $e$ is
$-\beta_j\ip{x_*}e$. We divide by $t_j$ and let $j\to\infty$. By \eqref{az} and $\beta_j/t_j\to0$
\begin{equation*}
      \ip{z_*}e\,|\pr_{\mathfrak t^\perp}e|^2=0,\qquad\text{so}\qquad D\subset\mathfrak t .
\end{equation*}

\emph{Step 6. A transverse field.} The bracket of $F_j$ with a field projecting
to the translation $\tau\in\mathfrak t$ projects to $-(\beta_jI+R_j)\tau$.
The latter operator is invertible on $\mathfrak t$. Each translation in
$\mathfrak t$ thus has a lift which is a bracket and whose two scaling
characters vanish. By \eqref{simpsi} the function $\psi$ is invariant under
these translations. If $\mathfrak t=\R^m$, it is constant. A field with
$\beta_E=1$ and $\alpha_E=0$ exists by \eqref{alphazero}. Differentiating
\eqref{simpsi} along it gives $(a+2r)\psi=0$, a contradiction. This finishes
the case $m=1$, since $D\subset\mathfrak t$.

Suppose now that $\mathfrak t^\perp\ne0$. Local conformal fields extend
along $N$. Therefore $\mathfrak t$, $x_*$ and these properties are compatible
with changes of charts. Put
\begin{equation*}
      w=\pr_{\mathfrak t^\perp}x-x_*,\qquad\text{so that}\qquad\wt w=BOw .
\end{equation*}
By \eqref{alphazero} there are local conformal fields $E$ with $\beta_E=1$, $\alpha_E=0$. Among the
matrices $R_E|_{\mathfrak t^\perp}$ of all these fields, which form an affine space, let $R$ be the
one of least norm. This choice is compatible with orthogonal changes of coordinates. Thus
\begin{equation*}
       \mathsf V=(I+R)w\in\mathfrak t^\perp
\end{equation*}
is a well defined section of $TN/L$ on $N$. Differentiating \eqref{simpsi} we get
\begin{equation}\label{Vpsi}
       \mathsf V\psi=-(a+2r)\psi .
\end{equation}
It follows that $w\ne0$ everywhere on $N$. Indeed, at a point with $w=0$ let $\psi_j\ne0$ be the
lowest homogeneous part of $\psi$ as a function of $w$, of degree $j$. By \eqref{Vpsi}
$e^{jt}\psi_j(e^{tR}w)=e^{-(a+2r)t}\psi_j(w)$. For $t>0$ this contradicts the equality of the maxima
of $|\psi_j|$ and $|\psi_j\circ e^{tR}|$ on the unit sphere.

\emph{Step 7. An invariant density.} Put $l_0=|w|>0$. Then $\wt l_0=Bl_0$ and $\mathsf V\log l_0=1$.
For a sufficiently large $J$ the function
\begin{equation*}
     S=\Big(\sum_{i=0}^Jl_0^{\,2(a+2r+i)}|\pa_x^i\psi|^2\Big)^{1/(2r)}
\end{equation*}
is positive on $N$, by analyticity and compactness. By \eqref{simpsi} $\wt S=FS$. The flow of a
field with $\beta=1$, $\alpha=0$ has $F=1$, so $\mathsf VS=0$. Hence
\begin{equation*}
       \dd\mu=l_0^{-m}S^{-1}|\dd x\,\dd v|\qquad\text{and}\qquad Sk
\end{equation*}
are a smooth density and a smooth vector field on $N$. The flow of $Sk$ preserves $\mu$, since $l_0$
and $S$ do not depend on $v$.

Fix a smooth complement of $L$ in $TN$ and let $\mathsf V+P_0k$ be the lift of $\mathsf V$ to it, a
global vector field on $N$. As $\diver_x\mathsf V=\dim\mathfrak t^\perp$,
\begin{equation}\label{divV}
     \diver_\mu(\mathsf V+P_0k)=\dim\mathfrak t^\perp-m+kP_0=-\dim\mathfrak t+kP_0 .
\end{equation}
This formula shows that $kP_0$ is a globally defined bounded function. At a change of charts $\wt
P_0=FP_0+\dd q(\mathsf V)$, and $\mathsf V\perp D$, because $D\subset\mathfrak t$. By
Lemma~\ref{boundedparts}(3) and \eqref{genbounds} the function $P_0$, in continued coordinates, is
bounded along each generator. The time average of $kP_0$ along the flow of $Sk$ is
\begin{equation*}
      \frac{P_0(v_0+\tau S)-P_0(v_0)}{\tau S}\longrightarrow0\qquad(\tau\to\infty).
\end{equation*}
By invariance of $\mu$ and dominated convergence $\int_NkP_0\,\dd\mu=0$. We integrate \eqref{divV}
over $N$ and get $\dim\mathfrak t=0$. This contradicts $D\subset\mathfrak t$ and completes the
proof.
\end{proof}

\section{Completeness of the space of generators}\label{sec:radius}

This section contains a completeness result for closed null hypersurfaces with a transverse
similarity structure. It is used in Sections~\ref{sec:remove}, \ref{sec:lead} and~\ref{sec:circle}.
Our argument is motivated by Fried's classification of closed similarity manifolds
\cite[Theorem~2]{Fri}. In dimension $d\ge3$ such a connected manifold is either
Euclidean or a quotient of $\R^d\setminus\{0\}$ by similarities. Here the additional
affine parameter allows us to prove completeness directly for every $m\ge1$.

\subsection{Setting}\label{ss:setting}
Let $N$ be a connected closed null hypersurface with oriented generators. Let $p>1$ be a fixed real
number. Suppose that $N$ is covered by charts $(x,v)$ with changes of charts
\begin{equation}\label{power}
     \wt x=BOx+x_0,\qquad \wt v=B^pv+q(x),
\end{equation}
where $B>0$, $O\in O(m)$ and $x_0$ are constant. Suppose that $k=\pa_v$ is a positive section of
$L$, and that there are functions $\rho>0$ on the charts such that $h=\rho^2g$ satisfies
$h|_{TN}=|\dd x|^2$. We also assume the bound \eqref{holbound} for the transverse multipliers.

Let $\wt N$ be the universal cover of $N$ and $\Gamma$ its deck group. On $\wt N$ we can continue
$x,k,\rho$ as single valued objects. For $\gamma\in\Gamma$ there are constants with
\begin{equation}\label{decklaw}
   x\circ\gamma=B_\gamma O_\gamma x+x_\gamma,\qquad \rho\circ\gamma=B_\gamma\,\rho,\qquad \gamma_*k=B_\gamma^p\,k .
\end{equation}
Since $x$ is constant along generators, $\Lambda(z,t)=\rho(z)/\rho(\varphi_t(z))$ for $z\in\wt N$.
Hence the ratios of the values of $\rho$ on each generator are uniformly bounded. The auxiliary
length of $k$ is $\asymp\rho^{-p}$ by \eqref{power}. Therefore $k$ is complete on $\wt N$. We denote
by
\begin{equation*}
         \mathsf Q=\wt N/\{\text{generators}\}
\end{equation*}
the \emph{space of generators}. The map $x$ descends to $\mathsf Q$.

\begin{lemma}\label{orbitspace}
$\mathsf Q$ is a Hausdorff manifold and $x\colon\mathsf Q\to\R^m$ is a local diffeomorphism.
\end{lemma}
\begin{proof}
Small transverse disks inject into $\mathsf Q$, because $x$ is constant on generators. They give
charts. Suppose that two different generators cannot be separated in $\mathsf Q$. Then $x$ has the
same value on them. Choose transverse disks $D_1,D_2$ through points $p_1,p_2$ of the two
generators. There are points $a_i\to p_1$ in $D_1$ and $b_i\to p_2$ in $D_2$ such that $a_i$ and
$b_i$ lie on the same generator. By Step 1 in the proof of Lemma~\ref{holonomy} the holonomies from
$a_i$ to $b_i$ are defined on transverse balls of a common radius, with bounded differentials.
Indeed, lift the entire chain of holonomies starting on a connected small disk in $D_1$.
After shrinking the common radius, the image stays in the lifted disk $D_2$ containing $b_i$,
by the bound on the differentials and uniqueness of lifting.
For large $i$ the holonomy thus maps $p_1$ to a point of $D_2$. This point has the same value of
$x$ as $p_2$, and $x$ is injective on $D_2$. Thus $p_1$ and $p_2$ lie on the same generator, a
contradiction.
\end{proof}

\subsection{The radius function}\label{ss:radius}
Let $\mathsf Q$ be any connected Hausdorff manifold with a local diffeomorphism $x\colon\mathsf
Q\to\R^m$. For $q\in\mathsf Q$ let $\delta(q)\in(0,\infty]$ be the supremum of all $R>0$ for which
there is a continuous section $\sigma$ of $x$ on the ball $B(x(q),R)$ with $\sigma(x(q))=q$. Such
sections are unique. If $\delta(q)=\infty$ for one $q$, then the section $\sigma\colon\R^m\to\mathsf
Q$ has open and closed image, so $x$ is a diffeomorphism. We use $x$ as a local coordinate on
$\mathsf Q$.

\begin{lemma}\label{laplace}
Suppose $\delta<\infty$. Then $\delta$ is locally $1$-Lipschitz in the coordinate $x$, and for every
$a>0$
\begin{equation}\label{weaklap}
      \Delta_x\delta^{-a}\ge a(a+2-m)\,\delta^{-a-2},\qquad |\pa_x\delta^{-a}|\le a\,\delta^{-a-1} .
\end{equation}
The first inequality holds in the sense of distributions, the second one almost everywhere.
\end{lemma}
\begin{proof}
Balls contained in a given ball show that $\delta$ is locally $1$-Lipschitz. This gives the second
inequality. Let $q\in\mathsf Q$. There is a boundary point $w$ of the ball
$D=B(x(q),\delta(q))$ at which the section $\sigma$ has no radial limit.
Otherwise each radial limit gives an inverse branch on a small ball about the
corresponding boundary point. This branch agrees with $\sigma$ on the convex
intersection with $D$. Two overlapping boundary balls meet inside $D$, as one sees
on the chord joining their centers. Hence the two branches agree on their intersection.
By compactness they would extend $\sigma$ to a larger concentric ball.
For $y$ near $x(q)$ we have
\begin{equation*}
      \delta(\sigma(y))\le|y-w| .
\end{equation*}
Otherwise the section at $\sigma(y)$ is defined at $w$. It agrees with $\sigma$ on the convex
intersection of the two balls, a contradiction. It follows that $\delta^{-a}\ge|y-w|^{-a}$ near
$x(q)$, with equality at $x(q)$. The function on the right is smooth there and
\begin{equation*}
      \Delta_y|y-w|^{-a}=a(a+2-m)|y-w|^{-a-2} .
\end{equation*}
This gives the first inequality in the barrier sense of Calabi \cite{Ca}. We include
the passage to distributions here, cf.~\cite{Is}. Write $M_s$ for the spherical
mean of radius $s$, the mean of the two endpoint values when $m=1$. Taylor expansion
of the lower barriers gives, locally uniformly,
\begin{equation*}
    M_s(\delta^{-a})-\delta^{-a}
        \ge \frac{s^2}{2m}a(a+2-m)\delta^{-a-2}-O(s^3),
\end{equation*}
since the distances to the barrier poles are locally bounded below. Integrate against a
nonnegative smooth test function of compact support, transfer $M_s$ to it by symmetry,
divide by $s^2/(2m)$ and let $s\to0$.
\end{proof}

\subsection{The completeness theorem}\label{ss:completeness}
We extend the local functions $\rho$ to a neighborhood of $N$ by a fixed tubular retraction onto
$N$. Two such extensions differ by a constant factor. Hence the Levi-Civita connection $\nabla^h$ of
$h=\rho^2g$ is well defined near $N$. We assume that on $N$
\begin{equation}\label{leafconn}
   \nabla^h_Vk=0\quad(V\in TN),\qquad R^h(k,\pa_i)\pa_j=\mathsf a\,\delta_{ij}\,k,\qquad \pa_i=\pa_{x_i},
\end{equation}
with a function $\mathsf a$, and that in continued charts
\begin{equation}\label{primitive}
     \sup_{v\in\R}\Big|\int_0^v\mathsf a(x,t)\,\dd t\Big|<\infty\qquad\text{for every generator.}
\end{equation}
The bound may depend on the generator.

\begin{prop}\label{compactleaf}
Under these assumptions $x\colon\mathsf Q\to\R^m$ is a diffeomorphism, and $B_\gamma=1$ for all
$\gamma\in\Gamma$. In particular $\rho$, $k$ and $|\dd x|^2$ are globally defined on $N$ for a
suitable choice of the charts. In these charts every diffeomorphism of $N$ with local expressions
\eqref{power} has $B=1$.
\end{prop}
\begin{proof}
Suppose that $\delta$ is finite. We consider $\delta$ as a function on $\wt N$. Then $k\delta=0$ and
$\delta\circ\gamma=B_\gamma\delta$. Thus $\delta/\rho$ is a positive continuous function on the
closed manifold $N$, and
\begin{equation}\label{deltarho}
       \delta\asymp\rho\qquad\text{on }\wt N .
\end{equation}

\emph{Step 1. An integral inequality.} Fix a smooth complement of $L$ in $TN$. Let
$H_i=\pa_i-\omega_ik$ be the lifts of $\pa_i$ to it, and put $\omega=(\omega_1,\dots,\omega_m)$. Let
\begin{equation*}
     a=m+p-2,\qquad f=\delta^{-a},\qquad \dd\nu=|\dd x\,\dd v|,\qquad \dd\mu=\delta^{-m-p}\,\dd\nu .
\end{equation*}
In particular $a>0$ also for $m=1$, since $p>1$.
By \eqref{decklaw} $\gamma^*\dd\nu=B_\gamma^{m+p}\dd\nu$. Hence $\mu$ is a finite measure on $N$.
Similarly $\gamma_*\sum_i(\pa_if)H_i=B_\gamma^{a+2}\sum_i(\pa_if)H_i$. Since $a+2=m+p$, the vector
density $\sum_i(\pa_if)H_i\,\dd\nu$ is defined on $N$. As $kf=0$, its divergence is
$(\Delta_xf-\pa_xf\cdot k\omega)\,\dd\nu$. We integrate over $N$ and use \eqref{weaklap}, where
$a+2-m=p$:
\begin{equation}\label{divpower}
       ap\,\mu(N)=ap\int_N\delta^{-a-2}\,\dd\nu\le\int_N\pa_xf\cdot k\omega\;\dd\nu .
\end{equation}

\emph{Step 2. Cylinders.} Let $q_0\in\wt N$ with $x(q_0)=0$ and let $0<R<\delta(q_0)$. We lift the
radial segments of the ball $\{|x|\le R\}$ from $q_0$ horizontally, that is, with velocities in the
span of the $H_i$. On the corresponding part of $\mathsf Q$ we have
$0<\delta(q_0)-R\le\delta\le\delta(q_0)+R$. By \eqref{deltarho} $\rho$ is bounded above and below
there. Hence the lifts have bounded speed and exist up to the end. This gives a smooth section over
the ball. The flow of $k$ then defines coordinates
\begin{equation*}
       (x,v),\qquad |x|\le R,\ v\in\R,
\end{equation*}
on a cylinder that is mapped to $\wt N$ by a local diffeomorphism. By \eqref{deltarho} $\rho$ is
bounded above and below on the whole cylinder. Therefore $k$ and $H_i$ differ from the corresponding
fields of finitely many fixed charts of $N$ by constant matrices, which are bounded with bounded
inverse.

By \eqref{leafconn} $\nabla^h_k\pa_i=\nabla^h_{\pa_i}k=0$ on $N$. Since $TN=k^\perp$ and
$h|_{TN}=|\dd x|^2$, we have $\nabla^h_{\pa_i}\pa_j=\Gamma_{ij}k$. The curvature condition in
\eqref{leafconn} says $k\Gamma_{ij}=\mathsf a\delta_{ij}$. Hence
\begin{equation*}
       \Gamma_{ij}=C_{ij}(x)+\mathsf W(x,v)\,\delta_{ij},\qquad \mathsf W(x,v)=\int_0^v\mathsf a(x,t)\,\dd t,
\end{equation*}
and
\begin{equation*}
  \nabla^h_kH_j=-(k\omega_j)k,\qquad \nabla^h_{H_i}H_j=(\Gamma_{ij}-H_i\omega_j)k .
\end{equation*}
The two derivatives are bounded on the cylinder. The curvature bound
in \eqref{leafconn} bounds $k\mathsf W$, and the functions $C_{ij}$ are
bounded on the closed ball. Thus, with $e_i$ the standard basis vectors,
\begin{equation}\label{cylbounds}
    |k\omega|+|k\mathsf W|+\sum_i|H_i\omega-\mathsf W e_i|\le C_R .
\end{equation}
Here $C_R$ is independent of $v$.

\emph{Step 3. The growth of $\omega$.} We claim that
\begin{equation}\label{slope}
     \limsup_{T\to\infty}\frac{|\omega(0,T)|}T\le\frac1{\delta(q_0)} .
\end{equation}
For a unit vector $e$ lift the radius $te$, $0\le t\le R$, horizontally
from height $T$ by solving
\begin{equation*}
   V_T'=-e\cdot\omega(te,V_T),\qquad V_T(0)=T .
\end{equation*}
The right side is globally Lipschitz in height by \eqref{cylbounds}.
The section used in Step~2 was obtained by horizontal lifts of these
same radii, so $V_0=0$. Uniqueness and comparison give
\begin{equation*}
    e^{-C_R R}T\le V_T(t)\le e^{C_R R}T\qquad(T>0).
\end{equation*}
Along this lift differentiation is $\sum_i e_iH_i$, whence
\begin{equation*}
       V_T''(t)=-\mathsf W(te,V_T(t))+O_R(1).
\end{equation*}
For each fixed $t$, \eqref{primitive} gives $V_T''(t)/T\to0$.
The bound $|\mathsf W(x,v)|\le C_R|v|$ gives a uniform majorant on
$[0,R]$ for $T\ge1$. No uniformity in the generator is needed in
\eqref{primitive}.

By \eqref{cylbounds} the vectors $\omega(0,T)/T$ are bounded for $T\ge1$.
Take any subsequence tending to $z$ as $T\to\infty$. Integrating twice
and using dominated convergence gives along this subsequence
\begin{equation*}
  1-R\,e\cdot z=\lim\frac{V_T(R)}{T}\ge e^{-C_R R}>0 .
\end{equation*}
The radial sections for different $R$ agree on their common domains.
If $z\ne0$, take $e=z/|z|$ and let $R$ increase to $\delta(q_0)$.
Thus every limit point satisfies $|z|\le1/\delta(q_0)$, proving \eqref{slope}.

\emph{Step 4. Contradiction.} The vector field $\delta^pk$ is defined on $N$, and its flow preserves
$\mu$. Indeed, in a chart it is $v\mapsto v+\tau\,\delta(x)^p$. The function
\begin{equation*}
       \mathsf b=\delta^{a+2}\,\pa_xf\cdot k\omega
\end{equation*}
is defined almost everywhere on $N$, and it is bounded. The points where $f$ is not differentiable
form a null set that is a union of generators. At all other points, with $q_0$ as base point, the
time average of $\mathsf b$ along the flow is
\begin{equation*}
     \frac1\tau\int_0^\tau\mathsf b=\delta^{a+2}\,\pa_xf\cdot\frac{\omega(0,\tau\delta^p)-\omega(0,0)}{\tau\delta^p} .
\end{equation*}
By \eqref{weaklap} and \eqref{slope} its upper limit is at most $\delta^{a+2}\cdot
a\delta^{-a-1}\cdot\delta^{-1}=a$. We use the invariance of $\mu$, Fatou's lemma for the bounded
averages, and \eqref{divpower}:
\begin{equation*}
      ap\,\mu(N)\le\int_N\mathsf b\,\dd\mu\le a\,\mu(N).
\end{equation*}
This contradicts $p>1$. Hence $\delta=\infty$ and $x\colon\mathsf Q\to\R^m$ is a diffeomorphism.

\emph{Step 5. Multipliers.} Suppose $B_\gamma\ne1$ for some $\gamma\in\Gamma$. The similarity
$x\mapsto B_\gamma O_\gamma x+x_\gamma$ has a fixed point. The generator over it is preserved by
$\gamma$. If the generator is periodic for $k$, then $\gamma$ takes its least positive
period $P$ to $B_\gamma^pP$, again the least positive period by applying $\gamma^{-1}$.
This contradicts $B_\gamma\ne1$. Otherwise the generator is parametrized injectively by
$v\in\R$, and $\gamma$ acts by $v\mapsto B_\gamma^pv+\mathrm{const}$. This map has a
fixed point, whereas a nonidentity deck transformation acts freely. Thus
$B_\gamma=1$ for all $\gamma$. Continue the normalization of $x,k,\rho$ from one chart.
The unit loop multipliers make their scales independent of the path,
so we may take every overlap multiplier equal to one. Now $\dd\nu$
is a finite measure on $N$. If a diffeomorphism of $N$
has local expressions \eqref{power}, then its constant $B$ does not depend on the chart, and
$B^{m+p}\nu(N)=\nu(N)$. Hence $B=1$.
\end{proof}

\section{Components of degenerate type: conclusion}\label{sec:remove}

We continue with a component $N$ of degenerate type and use the similarity charts of
Section~\ref{ss:simcharts}. As in Section~\ref{ss:factor} the numbers $a$ and $r$ are even.

\subsection{The normalizing factor}
By Proposition~\ref{actualnull} the field $E_0$ is null and orthogonal to all vertical fields near
$N$. Put
\begin{equation}\label{Udeg}
      U_g^2=\frac1d\sum_{i=1}^dg(E_i,E_i).
\end{equation}
A conformal map sends $E_1,\dots,E_d$ to $c$ times an orthogonal transform of $\wt E_1,\dots,\wt
E_d$, plus constant multiples of $\wt E_0$. Hence \eqref{Ulaw} holds, and \eqref{grammatrix} gives
$U_h^2=u^2(1+O(u))$. As before let $\wh g=U_g^{-2}g$ and $\wh\phi=U_g^a\phi_g$. We use the full
contractions with the Lorentzian metric $\wh g$,
\begin{equation}\label{norms}
      \mathsf H_j=\ip{(\nabla^{\wh g})^j\wh\phi}{(\nabla^{\wh g})^j\wh\phi}_{\wh g},\qquad \mathsf H_j\circ f=c^{-2(a+j)}\mathsf H_j .
\end{equation}
In general such a contraction can be negative. The next lemma shows that its leading term is a
square.

\begin{lemma}\label{flatlimit}
In each similarity chart, for a suitable analytic extension of $(x,v)$ off $N$ and a suitable
defining function $u$,
\begin{equation}\label{flatnorms}
      \mathsf H_j=u^{2(a+r+j)}\,h_j,\qquad h_j|_N=|\pa_x^j\psi|^2,
\end{equation}
where $h_j$ is analytic, $\psi$ is the function in \eqref{simpsi} and $|\cdot|$ is the Euclidean
norm.
\end{lemma}
\begin{proof}
\emph{Coordinates.} We first change $h$ such that $E_0$ becomes a Killing field. Solve
$E_0\omega=-\sigma_{E_0}$ with $\omega=0$ on a hypersurface transverse to $E_0$ and replace $h$ by
$e^{2\omega}h$. Since $\sigma_{E_0}=0$ on $N$, we have $\omega|_N=0$, and \eqref{adapted} still
holds. We extend $x,v$ and $u$ with the help of the flow of $E_0=\pa_v$, such that $\dd u=\theta$ on
$N$. The vertical fields commute with $E_0$. Therefore the coefficients of $h$, and also $U_h$ and
$\phi_h$, do not depend on $v$. We claim
\begin{equation}\label{hcoeff}
      h_{vv}=0,\qquad h_{vu}=1+O(u),\qquad h_{vi}=O(u^2)\quad(1\le i\le m).
\end{equation}
The first equation is Proposition~\ref{actualnull}. On $N$ the endomorphism $\nabla E_0$ is skew and
vanishes on $TN$ by \eqref{adapted}. Hence it vanishes on $N$. Then $\dd(h(E_0,\cdot))=0$ on $N$.
Since $h_{vu}=1$ and $h_{vi}=0$ on $N$, this gives $\pa_uh_{vi}=\pa_ih_{vu}=0$ on $N$.

\emph{Rescaling.} Let $\Psi_\eps(t,x,V)=(\eps t,x,V/\eps)$ in the coordinates $(u,x,v)$, with $t$
near $1$. The coefficients do not depend on $v$, so this substitution makes sense for the local
coefficients. By \eqref{hcoeff} the following expressions are analytic in $\eps$ near $\eps=0$, and
for $\eps\to0$
\begin{equation*}
 \begin{split}
   \Psi_\eps^*h&\longrightarrow2\,\dd t\,\dd V+|\dd x|^2,\\
   \eps^2\,\Psi_\eps^*\wh g&\longrightarrow g_0=t^{-2}\big(2\,\dd t\,\dd V+|\dd x|^2\big),\\
   \eps^{-a-r}\,\Psi_\eps^*\wh\phi&\longrightarrow\phi_0=t^{a+r}\psi(x).
 \end{split}
\end{equation*}
The metric $g_0$ is flat. In fact, for $s=-1/t$, $x'=x/t$ and $V'=V+|x|^2/(2t)$,
\begin{equation}\label{flatcoord}
       g_0=2\,\dd s\,\dd V'+|\dd x'|^2,\qquad \phi_0=t^{a+r}\,\psi(tx').
\end{equation}
The function $\phi_0$ does not depend on $V'$. In the contraction
$\ip{\nabla^j\phi_0}{\nabla^j\phi_0}_{g_0}$ each index $s$ is paired with an index $V'$. Thus only
derivatives in $x'$ contribute, and at $t=1$ the contraction is $|\pa_x^j\psi|^2$. On the other hand
the contraction for the rescaled objects is $\eps^{-2(a+r+j)}\Psi_\eps^*\mathsf H_j$. This proves
\eqref{flatnorms}.
\end{proof}

\subsection{Construction of the germs}
\begin{prop}\label{degcase}
If $N$ is of degenerate type, germs $\Omega_N,I_N$ as in Lemma~\ref{tubes} exist along $N$.
\end{prop}
\begin{proof}
If $\psi$ is a polynomial on one open set, then by \eqref{simpsi} and analytic continuation it is a
polynomial of the same degree in every chart.

\emph{Case 1: $\psi$ is not a polynomial.} Then at every point there are nonzero derivatives of
$\psi$ of arbitrarily high order. By compactness there are $J<J'$ such that at each point of $N$
both ranges $0\le j\le J$ and $J<j\le J'$ contain some $j$ with $\pa_x^j\psi\ne0$. By
\eqref{flatnorms} the sums of $h_j^2$ over both ranges are positive near $N$. Outside of $N$ let
$S>0$ be the solution of
\begin{equation}\label{twosums}
     \sum_{j=0}^J\mathsf H_j^2\,S^{4(J-j)}=\sum_{j=J+1}^{J'}\mathsf H_j^2\,S^{4(J-j)} .
\end{equation}
The left side is nondecreasing in $S$ and tends to a positive number or to infinity as $S\to\infty$.
The right side is strictly decreasing from infinity to zero. Hence there is a unique solution, and
it is a simple zero of the difference. Put $S=|u|\,S_0$. By \eqref{flatnorms} all terms in
\eqref{twosums} contain the factor $u^{4(a+r+J)}$. After division by it we obtain the same equation
for $S_0$ and the $h_j$. By the implicit function theorem $S_0$ is positive and analytic across $N$.
From \eqref{norms} we get $S\circ f=S/c$. Put
\begin{equation}\label{deggerms}
      \Omega_N=\frac S{U_g},\qquad I_N=S^{-4(a+J)}\sum_{j=0}^J\mathsf H_j^2\,S^{4(J-j)} .
\end{equation}
Then $\Omega_N$ is positive and analytic, and $I_N$ is $u^{4r}$ times a positive analytic function.
The laws \eqref{germ} follow from \eqref{Ulaw} and \eqref{norms}.

\emph{Case 2: $\psi$ is a polynomial of degree $J\ge0$.} Now $\pa_x^J\psi$ is a nonzero constant
tensor in each chart. We replace $k$ by a constant multiple in each chart, and $v$ accordingly. This
multiplies $\psi$ by a constant factor, and we can arrange $|\pa_x^J\psi|=1$. Then \eqref{simpsi}
gives $1=B^{a+2r+J}F^{-r}$ for all changes of charts and for the group, that is
\begin{equation}\label{Fpower}
      F=B^p,\qquad p=\frac{a+2r+J}r>2 .
\end{equation}
We check the hypotheses of Section~\ref{sec:radius}. The changes of charts are of the form
\eqref{power}, and \eqref{holbound} holds by Lemma~\ref{holonomy}. We extend the scales by a tubular
retraction. Then \eqref{adapted} holds, so $\nabla^h_Vk=0$ for $V\in TN$. By
Lemma~\ref{boundedparts}(2) the class of $Y$ in $\QQ$ is the constant vector $e_\infty$. Its
derivative is zero, so \eqref{frameder} gives $Z(\Sch_h(V,\cdot)^\sharp)\in\ell$ for $V\in TN$. In
other words
\begin{equation*}
      \Sch_h(TN,TN)=0,\qquad \Sch_h(k,\cdot)=\mathsf a\,\theta
\end{equation*}
with a function $\mathsf a$. By \eqref{flatlineeq} the Weyl tensor satisfies
$W(k,\pa_i,\cdot,\cdot)=0$. Now \eqref{decomp} gives $R^h(k,\pa_i)\pa_j=\mathsf a\delta_{ij}k$,
which is \eqref{leafconn}. Along a generator $\nabla_kY=\mathsf aK$. Therefore
\begin{equation*}
     \Pi_vY(x,0)=Y(x,v)-\Big(\int_0^v\mathsf a(x,t)\,\dd t\Big)K(x,v).
\end{equation*}
The left side is bounded by Lemma~\ref{boundedparts}. On the right side $Y(x,v)$ is bounded and
$K(x,v)$ is bounded away from zero, by \eqref{genbounds}. This proves \eqref{primitive}.

By Proposition~\ref{compactleaf} the loop multipliers are one. Choose positive constants
$d_i$ with $d_jB_{ij}=d_i$ for each transition from chart $i$ to chart $j$, by continuation
from one chart. In chart $i$ replace
\begin{equation*}
  (x,v,h,K)\quad\text{by}\quad (d_i x,d_i^p v,d_i^2 h,d_i^{1-p}K).
\end{equation*}
These are adapted charts by \eqref{flatX}, with $e_0,e_\infty$ replaced by
$d_i e_0,d_i^{-1}e_\infty$. The factor on $|\pa_x^J\psi|$ is $d_i^{pr-a-2r-J}=1$
by \eqref{Fpower}. Now $B=F=c=1$ on overlaps and for the group, by
Proposition~\ref{compactleaf}. The tubular extension was used only to verify the
hypotheses of that proposition. Returning to analytic extensions as in
Lemma~\ref{flatlimit}, we put
\begin{equation}\label{polygerms}
     S=\mathsf H_J^{1/(2(a+r+J))},\qquad\Omega_N=\frac S{U_g},\qquad I_N=\mathsf H_J .
\end{equation}
Since $h_J|_N=1$, \eqref{flatnorms} shows that $\Omega_N$ is positive and analytic and that $I_N$
vanishes exactly on $N$. By \eqref{norms} and \eqref{Ulaw} with $c=1$ the laws \eqref{germ} hold.
\end{proof}

Propositions \ref{gram}(4), \ref{lorcase} and \ref{degcase} and Lemma~\ref{tubes} prove
Theorem~\ref{main} in the case $\varnothing\ne\Sigma\ne M$.

\section{The null foliation on the whole manifold}\label{sec:walker}

From here to the end of Section~\ref{sec:periods} we assume $\Sigma=M$. By
Proposition~\ref{hypersurfaces} there is a $G$-invariant analytic foliation $\cF$ of codimension
one, tangent to $H=L^\perp$. We pass to the orientation cover of $L$ and to a component of it if
necessary, and we use the lifts that preserve the orientation, see Section~\ref{ss:finite}. The
acting group is still called $G$. It is closed and not compact. The orientation of $L$ also orients
the normal bundle $TM/H$. A local first integral $u$ of $\cF$ will always be chosen such that its
gradient, which is a section of $L$, is positive.

\subsection{Normal form of the metric}\label{ss:walker}
Walker \cite{Wa} studied metrics with a parallel null line. The special case
of a parallel null vector field goes back to Brinkmann \cite{Br}. Walker coordinates \cite{GL,Le} may
include mixed terms $2A_i\,\dd u\,\dd x^i$. Eliminating them as in Step~2 below
gives the form $2\,\dd u\,\dd v+a_{ij}(u,x)\dd x^i\dd x^j+2H(u,x,v)\dd u^2$.
We show that our conformal class contains such metrics locally and that the
degree conditions \eqref{WCdegree} simplify them further.

\begin{prop}\label{walker}
Near every point of $M$ there are analytic coordinates $(u,x^1,\dots,x^m,v)$ and a positive analytic
function $\rho$ such that
\begin{equation}\label{walkform}
   h=\rho^2g=2\,\dd u\Big(\dd v+\sum_iA_i(u,x)\,\dd x^i+\big(b(u,x)v+F(u,x)\big)\dd u\Big)+|\dd x|^2 .
\end{equation}
The leaves of $\cF$ are given by $u=\mathrm{const}$, and $L$ is spanned by $k=\pa_v$. For this
metric
\begin{equation}\label{recurrent}
      \nabla^hk=b\,\dd u\otimes k .
\end{equation}
\end{prop}
\begin{proof}
\emph{Step 1. Making the leaves totally geodesic.} For $U\in H$ equation \eqref{umbilic} says
$\nabla_Uk\equiv-\tau U$ modulo $k$. If we replace $g$ by $e^{2\omega}g$, then \eqref{confchange}
changes $\tau$ to $\tau-k\omega$. We solve $k\omega=\tau$ along $L$. Then $\nabla_Uk\in\R k$ for
$U\in H$. We take a first integral $u$, put $k=\grad u=\pa_v$ and choose the other coordinates
constant along $k$. The metric is now
\begin{equation*}
    2\,\dd u\,(\dd v+A_i\dd x^i+H\dd u)+a_{ij}\,\dd x^i\dd x^j,\qquad \pa_va_{ij}=0,
\end{equation*}
and $\nabla_kk=0$, $\nabla_{\pa_i}k=\frac12(\pa_vA_i)k$. We use the indices $u,v,i$ for
$\pa_u,\pa_v,\pa_i$.

\emph{Step 2. The coefficients $A_i$.} Write the generator of $\ell$ with
middle slot $k^\flat$ as $Z(k)+\tau X$. Since $\ell$ is parallel along the
leaves and $\nabla_Uk\in\R k$ for $U\in H$, the middle slot of its derivative
in \eqref{frameder} gives $\tau U\in\R k$ for every $U\in H$. Thus $\tau=0$,
since $m\ge1$. The bottom slot now gives $\Sch(U,k)=0$ for $U\in H$.
In particular $\Sch_{vv}=\Sch_{vi}=0$. The vector $\pa_u$ is the sum
of a null vector $l\perp\pa_i$ with $\ip kl=1$ and a combination of $k$
and the $\pa_i$. Therefore \eqref{WCdegree} gives $W_{uvvi}=W_{uvij}=0$. We
use \eqref{decomp} again and get $R_{uvvi}=R_{uvij}=0$, that is
\begin{equation*}
       \pa_v^2A_i=0,\qquad \pa_i\pa_vA_j=\pa_j\pa_vA_i .
\end{equation*}
Hence there is a function $\sigma(u,x)$ with $\pa_vA_i=2\pa_i\sigma$. We multiply the metric by
$e^{2\sigma}$ and put $v'=e^{2\sigma}v$. The new coefficient $e^{2\sigma}(A_i-2v\pa_i\sigma)$ does
not depend on $v'$. Finally we transport the coordinates $x$ along $\pa_u-a^{ij}A_j\pa_i$. This
removes $A$. We arrive at
\begin{equation}\label{walkerone}
      h_1=2\,\dd u\,\dd v+a_{ij}(u,x)\,\dd x^i\dd x^j+2H(u,x,v)\,\dd u^2,\qquad \nabla k=(\pa_vH)\,\dd u\otimes k .
\end{equation}

\emph{Step 3. The curvature of the leaves.} Put $\Xi=\dd(\pa_vH)\wedge\dd u$. This is the curvature
form of the connection on $L$, so $R(\cdot,\cdot)k=\Xi\,k$. In particular $R_{uvvu}=\pa_v^2H$ and
$R_{ivju}=0$. By \eqref{WCdegree} $W_{uvvu}=W_{ivju}=W_{ijrs}=0$, and \eqref{decomp} gives
\begin{equation*}
     \Sch_{uv}=\tfrac12\pa_v^2H,\qquad \Sch_{ij}=-\tfrac12(\pa_v^2H)\,a_{ij},\qquad
     R_{ijrs}=-(\pa_v^2H)(a_{ir}a_{js}-a_{is}a_{jr}).
\end{equation*}
The last expression is the curvature tensor of $a(u,\cdot)$. For $m=1$
it vanishes identically. The curvature of $L$ detects $\pa_v^2H$ even in this case.

\emph{Step 4. $\pa_v^2H=0$.} Suppose that $L$ is parallel for $h_1$ and for $B^2h_1$. By
\eqref{confchange}
\begin{equation*}
    \dd\log B(V)k+\dd\log B(k)V-h_1(V,k)\grad\log B\in L\qquad\text{for all }V .
\end{equation*}
Taking $V$ in the screen and then $V=\pa_u$ we get $kB=0$ and $\grad\log B\in L$. This means
\begin{equation}\label{Bofu}
          B=B(u),
\end{equation}
and the two metrics induce the same connection on $L$. In particular $\Xi$
is independent of the choice of parallel scale for the line. Since $\dd u$
is null with dual $k$, we have
\begin{equation*}
   \tfrac12\Xi_{ab}\Xi^{ab}
   =-\big(\dd(\pa_vH)(k)\big)^2=-(\pa_v^2H)^2 ,
\end{equation*}
where indices are raised with $h_1$. Thus $|\pa_v^2H|$ scales by $B^{-2}$.
Writing $h_1=\rho_1^2g$, we obtain a continuous function
$\rho_1|\pa_v^2H|^{1/2}$ on $M$ satisfying \eqref{scale}. On its positive
set $\mathcal O$ the metric $\bar h=|\pa_v^2H|h_1$ is smooth, invariant and
of finite volume by compactness of $M$.

Let $T$ be the Weyl tensor of $\bar h$ if $n\ge4$, and the Cotton tensor
if $n=3$. If $\mathcal O$ is nonempty, it contains a point $q$ with
$T(q)\ne0$, by analyticity and the curvature criterion following
\eqref{curvT}. Both $\Xi$ and $T$ are invariant.
Lemma~\ref{isotropy} gives a nonzero skew endomorphism $J$ at $q$
annihilating both tensors, nilpotent or diagonalizable over $\R$.
The kernel of $\Xi_q$ is given by $\dd(\pa_vH)=\dd u=0$. It is
positive definite of dimension $m$, since $\pa_v^2H\ne0$. On this
kernel $J$ is skew with real spectrum, hence zero. Its orthogonal
complement is a Lorentzian plane containing $k$. There $J$ acts by
$k\mapsto\varpi k$, $l\mapsto-\varpi l$ with $\varpi\ne0$.
In this frame every nonzero component of $T$ has $\#_l>\#_k$ by
\eqref{WCdegree}. Such a component has nonzero weight under $J$.
This contradicts $J\cdot T=0$. Thus $\pa_v^2H=0$ and $H=b(u,x)v+F(u,x)$.

\emph{Step 5. Flat leaves.} Now the metrics $a(u,\cdot)$ are flat. We choose Euclidean coordinates
$x$ for them, depending analytically on $u$. This introduces mixed terms $2A_i(u,x)\,\dd u\,\dd x^i$
that do not depend on $v$. We obtain \eqref{walkform}. If $m=1$, we
further replace $v$ by $v+\int_{x_0}^x A_1(u,y)\,\dd y$, so that
$A=0$. We keep this convention for all one-dimensional screens.
Equation \eqref{recurrent} follows by direct computation.
\end{proof}

We call the coordinates of Proposition~\ref{walker} together with $h$ and $\rho$ a \emph{Walker
chart}. The letters $A,b,F$ and $\rho$ keep this meaning up to Section~\ref{sec:periods}.

\subsection{Changes of charts and conformal maps}\label{ss:wchange}
Consider two Walker charts. Let $f$ be a change of charts, or a conformal map that preserves the
orientation of $L$. Tildes refer to the target. Write $f^*\wt h=B^2h$. By \eqref{Bofu} $B=B(u)$. The
map $f$ preserves $\cF$, and on each leaf it multiplies $|\dd x|^2$ by $B^2$. Comparing the
coefficients of $\dd u\,\dd v$ we obtain
\begin{equation}\label{wchange}
 \begin{gathered}
  \wt u=U(u),\qquad \wt x=P(u)x+c(u),\qquad \wt v=K(u)v+Q(u,x),\\
  P=BO,\quad O(u)\in O(m),\qquad t=U'>0,\qquad K=B^2/t .
 \end{gathered}
\end{equation}
Here a prime denotes $\dd/\dd u$. The conformal factor of $f$ with respect to $g$ is
\begin{equation}\label{lambdaB}
        \lambda_f=\frac{B\,\rho}{\wt\rho\circ f}.
\end{equation}
Let $\pa=(\pa_1,\dots,\pa_m)$ denote the derivative with respect to $x$. If $\cC$ is an array of
functions, then $\pa^j\cC$ is the array of all its partial derivatives of order $j$ in $x$, and
$|\cdot|$ is the Euclidean norm. We regard $A=(A_i)$ as a column and put
\begin{equation*}
       \cB_{ij}=\pa_iA_j-\pa_jA_i .
\end{equation*}
Comparison of the remaining coefficients in $f^*\wt h=B^2h$ gives
\begin{equation}\label{wtrans}
 \begin{split}
    b&=(\log K)'+t\,(\wt b\circ f),\\
    B^2A&=t\,\pa Q+t\,P^\T(\wt A\circ f)+P^\T(P'x+c').
 \end{split}
\end{equation}
We apply $\pa$ to the first equation, and first the exterior derivative in $x$ and then $\pa$ to the
second one. The terms with $K$, $Q$, $P'$ and $c'$ disappear, and we get
\begin{equation}\label{firstarray}
     (\pa b,\pa\cB)=Bt\cdot\pi(O)\big((\pa\wt b,\pa\wt\cB)\circ f\big),
\end{equation}
where $\pi(O)$ is the orthogonal action of $O$ on the indices.

\subsection{Two curvature arrays}\label{ss:arrays}
For $m=1$ write $H=bv+F$. In the coordinates with $A=0$ the possibly nonzero
Christoffel symbols, up to symmetry, are
\begin{equation*}
 \Gamma^u_{uu}=-b,\quad \Gamma^v_{uv}=b,\quad \Gamma^v_{ux}=H_x,\quad
 \Gamma^x_{uu}=-H_x,\quad \Gamma^v_{uu}=H_u+2Hb .
\end{equation*}
Hence the only possibly nonzero Schouten entries up to symmetry are
$\Sch_{ux}=b_x$ and $\Sch_{uu}=-H_{xx}$. Taking their covariant derivatives
gives, up to skew symmetry in the last two slots,
\begin{equation}\label{cottonthree}
 \begin{gathered}
 C_{xxu}=b_{xx},\qquad C_{uvu}=-b_{xx},\\
 C_{uxu}=-H_{xxx}-b_{xu}-b b_x .
 \end{gathered}
\end{equation}
Suppose that $\pa b$ and $\pa\cB$ vanish identically. Then we can choose Walker charts with $b=0$
and $A=0$,
\begin{equation}\label{ppwave}
      h=2\,\dd u\,\dd v+2F(u,x)\,\dd u^2+|\dd x|^2 .
\end{equation}
In fact $b=b(u)$ is removed by \eqref{wchange} with $B=1$, $(\log K)'=b$ and $U'=1/K$. Now
$\cB=\cB(u)$. We solve a linear differential equation for $O(u)$ such that $\cB$ is the exterior
derivative of the one-form $\ip{O^\T O'x}{\dd x}$. After this change $A$ is closed in $x$, and a
function $Q(u,x)$ removes it. The metrics \eqref{ppwave} are called \emph{pp-waves}. Between two
charts \eqref{ppwave} the equations \eqref{wtrans} show that $K$ and $O$
are constant. For $m\ge2$ the only possibly nonzero Weyl components up to
symmetry are
\begin{equation}\label{ppWeyl}
      W_{uiuj}=-(\pa^2F)^\circ_{ij},
\end{equation}
where the circle denotes the trace-free part. Since $f^*W_{\wt h}=B^2W_h$,
the array $(\pa^2F)^\circ$ transforms by the factor $t^2$ and by $O$.
For $m=1$ we have $-C_{uxu}=F_{xxx}$. The Cotton tensor is a multiple
of $\dd u\otimes(\dd x\wedge\dd u)$, so this coefficient transforms by
$t^2BO$, with $O=\pm1$. Both component formulas remain valid after a
change of the first integral keeping $h,x$ fixed and adjusting $v$,
which allows $b=b(u)$.

We use type I when $(\pa b,\pa\cB)\not\equiv0$, and type II otherwise.
For type II we start with pp-wave charts. Define
\begin{equation}\label{arrays}
 \begin{array}{l|c|cc}
   &\cC&\kappa&\varsigma\\ \hline
   \text{type I}&(\pa b,\pa\cB)&1&1\\
   \text{type II},\ m\ge2&(\pa^2F)^\circ&0&2\\
   \text{type II},\ m=1&F_{xxx}&1&2
 \end{array}
\end{equation}
In type I with $m=1$ we identify the array with $b_x$. In every case
$\cC\not\equiv0$, by definition in type I and by the curvature criterion
in type II. Put $\cC_j=\pa^j\cC$ and
$s_j=|\cC_j|$. From $\wt x=BOx+c$ we get
\begin{equation}\label{arraylaw}
     \cC_j=B^{\,j+\kappa}\,t^{\,\varsigma}\;\pi_j(O)(\wt\cC_j\circ f),\qquad s_j=B^{\,j+\kappa}\,t^{\,\varsigma}\;\wt s_j\circ f,
\end{equation}
with the orthogonal action $\pi_j$ of $O(m)$ on the indices. The rest of the proof is based on
\eqref{arraylaw} and on the relation $K=B^2/t$.

\section{The first normal coefficient on a leaf}\label{sec:lead}

\subsection{Definition}\label{ss:leadcoef}
Fix $j$ with $\cC_j\not\equiv0$ and let $Z_j\subset M$ be the union of the leaves on which $\cC_j$
vanishes. By \eqref{arraylaw} and analyticity it is enough that $\cC_j$ vanishes on an open subset
of the leaf. Work in a smaller box whose closure lies in a Walker chart. If infinitely many
plaques belonged to $Z_j$, then for each fixed $x$ the analytic function
$u\mapsto\cC_j(u,x)$ would have zeros accumulating in the larger chart. Thus $\cC_j$
would vanish on an open set and hence on $M$. A finite cover by smaller boxes now
expresses $Z_j$ locally as a finite union of closed plaques. Each leaf in it is closed
and embedded, and there are only finitely many such leaves. Their stabilizers have
finite index in $G$.

Let $N$ be any leaf. In a Walker chart through a chosen point of $N$ we center $u$ so that its plaque is given by $u=0$, and we write
\begin{equation}\label{firstnormal}
     \cC_j(u,x)=u^{r_j}\big(\psi_j(x)+O(u)\big),\qquad\psi_j\not\equiv0 .
\end{equation}
An analytic coefficient nonzero on a plaque cannot vanish identically on any open
subplaque. Thus comparison of orders on overlaps in \eqref{arraylaw} and continuation
along the connected leaf make $r_j$ independent of the chart. Since $U(u)=tu+O(u^2)$,
the leading terms satisfy
\begin{equation}\label{psijlaw}
    \psi_j(x)=B^{\,j+\kappa}\,t^{\,\varsigma+r_j}\;\pi_j(O)\,\wt\psi_j(BOx+c),
\end{equation}
where $B,t,O,c$ are evaluated at $u=0$. We call $\psi_j$ the \emph{first normal coefficient} of
order $j$ on $N$. Polynomiality and degree are intrinsic to the leaf, since the argument in \eqref{psijlaw} changes by an affine similarity and the factor is constant on the plaque. If $\cC_j\equiv0$ we put $r_j=\infty$ and $\psi_j$ is not defined.

Differentiation in $x$ gives $r_{j+1}\ge r_j$. If $r_j<\infty$, then
\begin{equation}\label{psijnext}
      r_{j+1}=r_j\iff\pa\psi_j\not\equiv0,\qquad\text{and then }\ \psi_{j+1}=\pa\psi_j .
\end{equation}
In particular, if $\psi_j$ is not a polynomial, then $r_{j'}=r_j$ for all $j'\ge j$ and no
$\psi_{j'}$ with $j'\ge j$ is a polynomial.

\subsection{Leaves with a polynomial coefficient}\label{ss:polyleaf}
\begin{prop}\label{leafconstant}
Let $N$ be a compact leaf that is preserved by a closed noncompact subgroup $G_1\subset G$. Suppose
that some $\psi_j$ on $N$ is a polynomial.
\begin{enumerate}
\item After constant rescalings of the Walker metrics and coordinates along $N$, we have
\begin{equation*}
        B=t=K=1\qquad\text{at }u=0
\end{equation*}
for all changes of charts along $N$ and for all elements of $G_1$.
\item The space of generators of the universal cover of $N$ is $\R^m$, with the continued coordinate
$x$.
\item Every polynomial $\psi_i$ on $N$ is constant.
\end{enumerate}
\end{prop}
\begin{proof}
Let $d$ be the degree of $\psi_j$. Then $\pa^d\psi_j$ is a nonzero constant tensor in each chart.
Since $\varsigma+r_j>0$, we can rescale $u$ by a constant, and $v$ by its inverse, such that
$|\pa^d\psi_j|=1$. This does not change $h$ and $x$. We differentiate \eqref{psijlaw} $d$ times and
obtain $1=B^{j+\kappa+d}t^{\varsigma+r_j}$. At $u=0$ this means
\begin{equation}\label{qp}
       t=B^{-q},\qquad K=\frac{B^2}t=B^p,\qquad q=\frac{j+\kappa+d}{\varsigma+r_j}\ge0,\qquad p=2+q .
\end{equation}
We do not differentiate these identities in $u$, because they hold on $N$ only.

By \eqref{wchange} and \eqref{qp} the charts $(x,v)$ of $N$ satisfy \eqref{simlaw}. Hence
Lemma~\ref{holonomy}(2) gives the bound \eqref{holbound}, and we are in the setting of
Section~\ref{ss:setting}. We verify \eqref{leafconn} and \eqref{primitive}.

\emph{Step 1. The Walker metric.} For the metric \eqref{walkform}, on the leaves,
\begin{equation}\label{walkerleaf}
     \nabla^h_kk=\nabla^h_k\pa_i=0,\qquad\nabla^h_{\pa_i}\pa_j=\tfrac12(\pa_iA_j+\pa_jA_i)\,k .
\end{equation}
The coefficients do not depend on $v$, so $R^h(k,\pa_i)\pa_j=0$. By \eqref{wchange} we can continue
$u,x$ and $h$ along a generator as germs in $u$.

\emph{Step 2. Bounds for the first derivatives.} Consider a change of charts that is composed along
a segment of a generator. At $u=0$ let
\begin{equation*}
       a_0=\frac{B'}B,\qquad d_0=\frac{t'}t .
\end{equation*}
The numbers $B,t,K$ at $u=0$ are bounded with bounded inverses, by \eqref{holbound} and \eqref{qp}.
As $(\log K)'=2a_0-d_0$, the first equation in \eqref{wtrans} gives
\begin{equation}\label{firsteq}
          2a_0-d_0=O(1).
\end{equation}
Let $i=j+d$. Then $\cC_i=u^{r_j}(\pa^d\psi_j+O(u))$, so $s_i^2=u^{2r_j}(1+u\,e(u,x))$ with $e(0,x)$
bounded in finitely many charts. By \eqref{arraylaw}
\begin{equation*}
      1+u\,e(u,x)=B^{2(i+\kappa)}\,t^{2\varsigma}\,\Big(\frac{U(u)}u\Big)^{2r_j}\big(1+U\,\wt e(U,\wt x)\big).
\end{equation*}
We take logarithmic derivatives at $u=0$. Since $(\log(U/u))'=\frac12d_0$ there,
\begin{equation}\label{onehigher}
       (i+\kappa)a_0+\big(\varsigma+\tfrac12r_j\big)d_0=O(1).
\end{equation}
The derivative of $\wt x$ in $u$ does not enter, because the leading term is constant. The linear
system \eqref{firsteq}, \eqref{onehigher} has the determinant $2\varsigma+r_j+i+\kappa>0$. It
follows that $a_0$ and $d_0$ are bounded, for segments of arbitrary length.

\emph{Step 3. Comparison of the two extensions.} Let $h_1=e^{2\omega}h$ be the metric obtained by
extending $\rho|_N$ with a fixed tubular retraction, as in Section~\ref{ss:completeness}. Then
$\omega=0$ on $N$ and $\dd\omega=\tau\,\dd u$ there. In a continued
chart the retracted factor differs from the endpoint factor by the constant
$B(0)$, whereas the Walker scales differ by $B(u)$. Thus
$\tau=t(0)\wt\tau+B'(0)/B(0)$, with $\wt\tau$ computed in the endpoint
chart. This is bounded along a generator by Step~2. From
\eqref{confchange} and \eqref{walkerleaf}
\begin{equation*}
     \nabla^{h_1}_Vk=0\quad(V\in TN),\qquad\nabla^{h_1}_{\pa_i}\pa_j=\nabla^h_{\pa_i}\pa_j-\tau\,\delta_{ij}\,k .
\end{equation*}
Hence \eqref{leafconn} holds for $h_1$ with $\mathsf a=-k\tau$, and $\int_0^v\mathsf
a=\tau(0)-\tau(v)$ is bounded. This is \eqref{primitive}.

Proposition~\ref{compactleaf} proves (2) and gives $B_\gamma=1$ around
every loop. Choose positive constants $c_i$ on the plaque charts by
continuation from a fixed chart, so $c_jB_{ij}=c_i$ on each overlap
from $i$ to $j$. Triviality of the loop multipliers makes this choice
independent of the path. In chart $i$ replace
\begin{equation*}
  (h,\rho,x,u,v)\quad\text{by}\quad
  (c_i^2h,c_i\rho,c_i x,c_i^{-q}u,c_i^pv).
\end{equation*}
These changes preserve the normalization by \eqref{psijlaw} and
\eqref{qp}. Now $B=t=K=1$ on overlaps at $u=0$. For each element
of $G_1$, $B$ is constant along $N$ and the density $|\dd x\,\dd v|$
is multiplied by $B^{m+p}$. Integration over $N$ forces $B=1$,
so $t=K=1$ as well. This proves (1). Let $\psi_i$ be a polynomial. By \eqref{psijlaw} and (1) $|\psi_i|$ is a well defined
continuous function on $N$, hence bounded. By (2) $\psi_i$ is a bounded polynomial on $\R^m$, hence
constant.
\end{proof}

\begin{remark}\label{tisone}
If $t=1$ identically in $u$ for all changes of charts along the generators, then \eqref{firsteq}
with $d_0=0$ bounds $a_0$, provided $B\asymp1$. We do not need \eqref{onehigher} in this case. This
will be used in Section~\ref{sec:circle}.
\end{remark}

\subsection{Leaves without polynomial coefficients}\label{ss:nonpoly}
\begin{prop}\label{nonpoly}
Suppose that on every leaf of $\cF$ at least one coefficient $\psi_j$ is not a polynomial. Then
there is a positive smooth function $\Omega$ with $\Omega=\lambda_f\,(\Omega\circ f)$ for all $f\in
G$.
\end{prop}
\begin{proof}
No $\cC_j$ vanishes identically. Otherwise all $\psi_i$ would be polynomials.

\emph{Step 1. One order for all leaves.} Suppose that the restriction of $\cC$ to a leaf $N$ is a
polynomial in $x$, possibly zero. If it is not zero, it equals $\psi_0$, and its derivatives of
order larger than its degree vanish. This means $N\subset Z_j$ for some $j$. In particular $N$ is
compact with a stabilizer of finite index, and by Proposition~\ref{leafconstant}(3) $\psi_0$ is
constant. We conclude that all leaves on which $\cC$ is a polynomial lie in $Z_1$, which is a finite
union of leaves. On each of them we choose an order $j$ such that $\psi_j$ is not a polynomial. On
all other leaves $\psi_0$ is not a polynomial. By \eqref{psijnext} there is one $j_0$ such that
$\psi_{j_0}$ is not a polynomial on any leaf.

\emph{Step 2. The scale.} In a chart centered at a leaf put $r_0=r_{j_0}$ and
\begin{equation*}
        \cC_j^*=u^{-r_0}\,\cC_j\qquad(j\ge j_0).
\end{equation*}
These arrays are analytic and $\cC_j^*(0,x)=\pa^{j-j_0}\psi_{j_0}(x)$. We take the boxes so small
that they contain no plaque of $Z_{j_0}$ except possibly $u=0$. Then the condition $\cC_j^*\ne0$ at
a point does not depend on the chart. At every point of the leaf $u=0$ there are derivatives of
$\psi_{j_0}$ of arbitrarily high order that are not zero. By compactness of $M$ we find first $J$
and then $J'>J$ such that at every point of $M$ both ranges $j_0\le j\le J$ and $J<j\le J'$ contain
some $j$ with $\cC_j^*\ne0$. Let $S>0$ be the unique solution of
\begin{equation}\label{twosumsC}
     \sum_{j=j_0}^J|\cC_j^*|^2\,S^{2(J-j)}=\sum_{j=J+1}^{J'}|\cC_j^*|^2\,S^{2(J-j)} .
\end{equation}
As for \eqref{twosums}, $S$ is analytic. Outside of $Z_{j_0}$ we may replace $\cC_j^*$ by $\cC_j$ in
\eqref{twosumsC}, since all terms contain the same factor $u^{-2r_0}$. There \eqref{arraylaw} gives
$S=B\,(\wt S\circ f)$, and by continuity this holds everywhere. With \eqref{lambdaB}
\begin{equation*}
       \rho S=\rho B\,(\wt S\circ f)=\lambda_f\,(\wt\rho\,\wt S)\circ f .
\end{equation*}
For changes of charts $\lambda_f=1$. Hence $\Omega=\rho S$ is a well defined positive analytic
function on $M$ with the required property.
\end{proof}

\section{Exceptional leaves and their covering groups}\label{sec:cover}

\begin{definition}\label{exceptional}
A leaf $N$ of $\cF$ is called \emph{exceptional} if it is compact, if its stabilizer in $G$ is not
compact, and if all coefficients $\psi_j$ that are defined on $N$ are polynomials.
\end{definition}

In this section and the next one $N$ is an exceptional leaf. By Proposition~\ref{leafconstant} all
$\psi_j$ on $N$ are constant, and we may assume $B=t=K=1$ at $u=0$ for all changes of charts. Our
aim is to show that the holonomy of the foliation $\cF$ along $N$ is trivial. This holonomy concerns
the variable $u$. We already know that its first derivative is one, but terms of higher order may
occur.

\subsection{Formal coordinates along the universal cover}\label{ss:formal}
Let $\wt N$ be the universal cover of $N$. By Proposition~\ref{leafconstant} the continued objects
$k$ and $\rho$ are invariant under the deck group, and $x\colon\wt N\to\R^m$ has the generators as
fibers. Fix a complement of $L$ in $TN$. The lifts of $\pa_1,\dots,\pa_m$ to this complement have
bounded length, so they are complete on $\wt N$. Using their flows in a fixed order we get a
diffeomorphism
\begin{equation*}
          \wt N\cong\R^m\times x^{-1}(0).
\end{equation*}
Each fiber of $x$ is therefore connected and simply connected. Hence it is a line, and $k$ is
complete on it.

Now we continue the Walker charts along $\wt N$. By \eqref{wchange} the changes of $(u,x)$ are
defined for all $x\in\R^m$ as germs in $u$ at $u=0$. Since $\wt N$ is simply connected, $u$, $x$,
the metric $h$ and $k$ have single valued continuations as germs along $\wt N$. If $u$ and $x$ are
fixed, the remaining changes of charts are $v\mapsto v+Q(u,x)$, and \eqref{wtrans} shows that $b$
and $\cB$ do not change. They do not depend on $v$, and the fibers of $x$ are connected. Therefore
all Taylor coefficients of $b$ and $\cB$ in $u$ are functions on $\R^m$. For type II we use pp-wave
charts. This is possible, since $K$ and $O$ are constant between them. In this case $b=\cB=0$.

\begin{lemma}\label{polycoeffs}
All Taylor coefficients of $\cC$ in $u$ are polynomials on $\R^m$. For type $\mathrm I$ the Taylor
coefficients of $b$ and $\cB$ are polynomials as well.
\end{lemma}
\begin{proof}
Since the $\psi_j$ are constant, \eqref{psijnext} gives $r_{j+1}>r_j$ whenever $r_j<\infty$. Hence,
for given $i$, the coefficient of $u^i$ in $\cC_j=\pa^j\cC$ vanishes for large $j$. For type I we
have $\cC=(\pa b,\pa\cB)$.
\end{proof}

Since $\cB$ is a closed two-form in $x$, the Poincar\'e lemma gives the potential
\begin{equation}\label{radialA}
        A_i(u,x)=\int_0^1\sigma\sum_jx_j\,\cB_{ji}(u,\sigma x)\,\dd\sigma .
\end{equation}
We take it coefficient by coefficient in $u$. By a change $v\mapsto v+Q(u,x)$ we achieve that the
coefficient $A$ of the Walker metric is given by \eqref{radialA} in every chart, as a formal power
series in $u$. The remaining changes of $v$ depend on $u$ only. At each order they are constants,
and we remove them by continuation, because $\wt N$ is simply connected. In this way we obtain
global coordinates $(x,v)$ on $\wt N$, and $v$ extends to a formal power series in $u$.

Let $\Gamma$ be the deck group of $\wt N\to N$. In these coordinates each $\gamma\in\Gamma$ acts by
\eqref{wchange}, where all coefficients are formal power series in $u$ with $B(0)=t(0)=K(0)=1$. By
\eqref{wtrans} and \eqref{radialA} the coefficients of $Q$ are polynomials in $x$. Therefore
$\Gamma$ acts by automorphisms on the algebra
\begin{equation*}
         \R[x,v][[u]].
\end{equation*}
Only finitely many orders in $u$ enter each identity below. We do not need convergence of the formal
coordinate $v$ away from $N$, and we make no assumption on the function $F$.
For $m=1$ we can continue even $v$ as an analytic coordinate germ. Here we start
directly with the analytic charts of Section~\ref{ss:walker}, with $A=\wt A=0$.
For a transition or a conformal map, \eqref{wtrans} gives
\begin{equation}\label{quadraticshear}
  Q(u,x)=-\frac{PP'}{2t}x^2-\frac{Pc'}{t}x+q(u)
\end{equation}
with $q$ analytic, as is seen by evaluating at any fixed $x$ in the overlap.
Thus all three components of each transition and
its inverse are polynomials in $x,v$ with analytic coefficients in $u$.
The cocycle identities on overlaps extend as polynomial identities.
Continuation along a finite chain of plaques therefore gives germs
independent of the path on $\wt N$. There is no assertion about a
common radius in $u$ on this noncompact cover.

\subsection{The deck group}\label{ss:deck}
\begin{lemma}\label{deckgroup}
There is a subgroup $\Gamma_1\subset\Gamma$ of finite index that acts on $\wt N$ by
\begin{equation}\label{deckform}
      (x,v)\longmapsto(x+a,\ v+Q_0(x)),\qquad a\in\R^m,\ \deg Q_0\le2 .
\end{equation}
The vectors $a$ span $\R^m$. The kernel of the homomorphism $\Gamma_1\to\R^m$, $\gamma\mapsto a$, is
either trivial, or it is infinite cyclic and generated by a translation
$(x,v)\mapsto(x,v+\mathrm{const})$. In the second case it is central in $\Gamma_1$.
\end{lemma}
\begin{proof}
\emph{Degree of $Q_0$.} At $u=0$ an element $\gamma\in\Gamma$ acts by $x\mapsto Ox+a$ and $v\mapsto
v+Q_0(x)$. The array $\pa\cB(0,\cdot)$ is constant, possibly zero. Thus \eqref{radialA} shows that
$A(0,x)$ has degree at most two, and its quadratic part is an expression in the tensor
$\pa\cB(0,\cdot)$ which is equivariant under $O(m)$. This tensor is invariant under $O$. Hence the
quadratic parts of $A(0,x)$ and $O^\T A(0,Ox+a)$ cancel in the second equation of \eqref{wtrans},
and $\pa Q_0$ is affine in $x$.

\emph{Growth.} The group $\Gamma$ is finitely generated and acts freely, properly and cocompactly on
$\wt N$. Let $U$ be a bounded open subset of $\wt N$ with disjoint translates. A group element of
word length $\le l$ in a finite set of generators maps $U$ into
\begin{equation*}
          \{|x|\le C(1+l),\ |v|\le C(1+l)^3\},
\end{equation*}
because each step changes $v$ by a polynomial of degree at most two in the current value of $x$. All
elements of $\Gamma$ preserve the measure $|\dd x\,\dd v|$. Therefore the number of these group
elements is $O(l^{m+3})$. By Gromov's theorem \cite[Main theorem, p.~54]{Gr1} $\Gamma$ has a nilpotent subgroup
$\Gamma_1$ of finite index.

\emph{Translations.} Let $\Delta$ be the image of $\Gamma_1$ in the isometry group of $\R^m$. Every
point of $\R^m$ has bounded distance from the orbit $\Delta0$. If $\delta\in\Delta$ is central, then
its displacement $|\delta(x)-x|$ is constant on $\Delta0$. As it is $2$-Lipschitz, it is bounded on
$\R^m$. Thus $\delta$ is a translation, and its vector is fixed by the linear parts of all elements
of $\Delta$. The projection of the translation parts to the common fixed space of the linear parts
is a homomorphism on $\Delta$. It vanishes on commutators. Hence a central element that lies in the
commutator subgroup is trivial. If $\Delta$ were not abelian, the last nontrivial term of its lower
central series would contradict this. It follows that $\Delta$ is abelian and consists of
translations. By cocompactness their vectors span $\R^m$.

\emph{The kernel.} An element of the kernel acts by $(x,v)\mapsto(x,v+Q_0(x))$. If it is not
trivial, $Q_0$ has no zero, because the action is free. Hence $\gamma\mapsto Q_0(0)$ is an injective
homomorphism from the kernel to $\R$. Its image is discrete, because the action is proper. Let the
kernel be nontrivial and let $\gamma_*$ be the generator with $Q_0>0$. Conjugation by elements of
$\Gamma_1$ preserves the sign of $Q_0$, and we see that $\gamma_*$ is central. Then its polynomial
$Q_0$ is invariant under the translations $a$, which span $\R^m$. Hence it is constant.
\end{proof}

\subsection{Interpolation}\label{ss:interpolation}
Let $\gamma_*$ be the generator of the kernel in Lemma~\ref{deckgroup}, or $\gamma_*=\id$ if the
kernel is trivial. For $\gamma_i,\gamma_j\in\Gamma_1$ there are integers $d_{ij}$ with
\begin{equation}\label{commdeck}
       \gamma_i\gamma_j=\gamma_*^{\,d_{ij}}\,\gamma_j\gamma_i,\qquad\gamma_i\gamma_*=\gamma_*\gamma_i .
\end{equation}
These are identities in the group, so they hold for the formal actions on $\R[x,v][[u]]$ too.

For $\gamma\in\Gamma_1$ put $\mathsf N_\gamma=\gamma^*-\id$. We give $x_i$ the weight $1$ and $v$
the weight $3$. By \eqref{deckform} $\mathsf N_\gamma$ lowers the weighted degree of a polynomial
modulo $u$. Since $U(u)=u+O(u^2)$, the same is true on each quotient
$u^i\R[x,v][[u]]/u^{i+1}\R[x,v][[u]]$. Starting with $i=0$, apply enough powers
to kill the coefficient of $u^i$ and then pass to $i+1$. At every step the new coefficient
is still a polynomial. Thus for any given $f$ only finitely many terms contribute
modulo each power of $u$ in the formula
\begin{equation}\label{interp}
      (\gamma^s)^*f=\sum_{i\ge0}\binom si\,\mathsf N_\gamma^i\,f,\qquad s\in\R .
\end{equation}
At each order in $u$ this is a polynomial in $s$. For $s\in\Z_{\ge0}$ it is the usual power.
Polynomial identities that hold for all nonnegative integers hold for all real numbers. Therefore
$(\gamma^s)^*$ is an algebra automorphism, $\gamma^s\gamma^{s'}=\gamma^{s+s'}$, the $\gamma^s$ have
the form \eqref{wchange} with formal coefficients, and they satisfy \eqref{wtrans} and
\eqref{arraylaw}. From \eqref{commdeck} we get in the same way
\begin{equation}\label{commreal}
       \gamma_i^{\,s}\,\gamma_j^{\,s'}=\gamma_*^{\,ss'd_{ij}}\,\gamma_j^{\,s'}\,\gamma_i^{\,s}\qquad(s,s'\in\R).
\end{equation}

\begin{lemma}\label{central}
The infinitesimal generators of the formal one-parameter groups $\gamma^s$, $\gamma\in\Gamma_1$, lie
in a finite-dimensional Lie algebra $\fn$ of formal vector fields. It contains a field $\mathsf Z_0$
with
\begin{equation}\label{center}
      \mathsf Z_0|_{u=0}=\pa_v,\qquad[\fn,\fn]\subset\R\mathsf Z_0,\qquad[\mathsf Z_0,\fn]=0 .
\end{equation}
At $u=0$ the $\pa_x$-parts of the fields in $\fn$ are constant vectors, and they span $\R^m$.
\end{lemma}
\begin{proof}
We differentiate \eqref{commreal} in $s$ and $s'$. The brackets of the infinitesimal generators are
multiples of the generator of $\gamma_*^s$, which commutes with all of them. At $u=0$ the generators
have the form $a\cdot\pa_x+q(x)\pa_v$. If $\gamma_*\ne\id$, we let $\mathsf Z_0$ be the normalized
generator of $\gamma_*^s$.

Let $\gamma_*=\id$. Then all generators commute. Choose $\mathsf Z_1,\dots,\mathsf Z_m$ among them,
whose vectors $a_1,\dots,a_m$ form a basis of $\R^m$. A linear combination of generators with zero
$\pa_x$-part has the form $q(x)\pa_v$ at $u=0$. It commutes with the $\mathsf Z_i$, so $q$ is
constant. If one of these constants is not zero, we obtain $\mathsf Z_0$. Suppose that all of them
are zero. Write $\mathsf Z_i=a_i\cdot\pa_x+q_i(x)\pa_v$ at $u=0$. Since they commute,
$(a_i\cdot\pa_x)q_j=(a_j\cdot\pa_x)q_i$. Hence there is a polynomial $f(x)$ with
$(a_i\cdot\pa_x)f=q_i$ for all $i$. Then all generators annihilate the function $v-f(x)$ on $\wt N$.
It follows that $\Gamma_1$ preserves this unbounded function, although $\wt N/\Gamma_1$ is compact.
This is a contradiction.

Let $\fn$ be the span of $\mathsf Z_0$ and of the infinitesimal generators for a finite generating
set of $\Gamma_1$. For any word, collect like factors in its integer
powers using \eqref{commdeck}. The additional central exponent is a
polynomial in the power of degree at most two, since each pair of copies
contributes the same commutator. Interpolating this identity by
\eqref{interp} and differentiating at zero puts the generator of the
word in the same span.
\end{proof}

\section{Triviality of the normal holonomy}\label{sec:formal}

\begin{prop}\label{trivial}
The holonomy of $\cF$ along an exceptional leaf $N$ is trivial.
\end{prop}

We work with the algebra $\fn$ of Lemma~\ref{central}.

\subsection{Infinitesimal transformation laws}\label{ss:inflaws}
A field in $\fn$ has the form
\begin{equation}\label{fieldform}
   \mathsf Z=\tau\,\pa_u+(\mathsf Mx+\mathsf h)\cdot\pa_x+(\chi v+q)\,\pa_v,\qquad \mathsf M=\beta I+\mathsf R,\quad\mathsf R^\T=-\mathsf R,\quad\chi=2\beta-\tau' .
\end{equation}
Here $\tau,\beta,\mathsf R,\mathsf h,\chi$ are formal power series in $u$, and $q$ depends on $u$
and $x$. A prime denotes $\dd/\dd u$. The relation for $\chi$ is the infinitesimal version of
$K=B^2/t$. Since $U=u+O(u^2)$ and the elements of $\Gamma_1$ act by translations in $x$ at $u=0$,
\begin{equation}\label{fieldinit}
      \tau=O(u^2),\qquad\mathsf M(0)=0 .
\end{equation}
Differentiating \eqref{wtrans} and \eqref{arraylaw} at the identity we obtain, with $\xi=\mathsf
Mx+\mathsf h$,
\begin{align}
   \pa q&=-\pa_u\xi-\tau\,\pa_uA-(\xi\cdot\pa)A-(\tau'-\beta)A+\mathsf RA, \label{formalq}\\
   0&=\tau\,\pa_u\cC+(\xi\cdot\pa)\cC+(\kappa\beta+\varsigma\tau')\,\cC+\pi_*(\mathsf R)\,\cC . \label{formalC}
\end{align}
These equations are linear in the field, so they hold for all fields in $\fn$. For type II we have
$A=0$.

For two fields we write $[\mathsf Z,\mathsf Z_1]$ in the form \eqref{fieldform}. The $\pa_u$-part is
$(\tau\tau_1'-\tau_1\tau')\pa_u$. If $\tau_1=0$, the linear part and the constant part of the
$\pa_x$-component are
\begin{equation}\label{matrixbr}
     \tau\,\mathsf M_1'+\mathsf M_1\mathsf M-\mathsf M\mathsf M_1,\qquad\tau\,\mathsf h_1'+\mathsf M_1\mathsf h-\mathsf M\mathsf h_1 .
\end{equation}

\subsection{Reduction to one normal vector field}\label{ss:prooftrivial}
We prove Proposition~\ref{trivial} by contradiction.
Suppose that $\tau\ne0$ for some field in $\fn$. The map $\mathsf Z\mapsto\tau\pa_u$ is a
homomorphism of $\fn$ onto a nilpotent Lie algebra of formal vector fields in one variable, by
\eqref{center}. Its center contains some $\tau_*\pa_u\ne0$. All other elements commute with it, so
$(\tau/\tau_*)'=0$. Hence the image has dimension one. We fix a field
\begin{equation}\label{taulead}
     \mathsf Z\in\fn\quad\text{with}\quad\tau=\lambda u^{s+1}+O(u^{s+2}),\qquad\lambda\ne0,\ s\ge1 .
\end{equation}
We call a field \emph{tangential} if its $\pa_u$-part is zero.
\subsection{A one-dimensional screen}\label{ss:rankone}
Assume $m=1$. The higher-dimensional argument in Section~\ref{ss:higher} uses a
second independent screen direction in Step 3b. Here we use the noncompact
stabilizer of $N$ to obtain a contradiction from bounded first derivatives.
Project the fields of $\fn$ to the variables $(u,x)$, and denote the image by
$\mathfrak p$. This is a nilpotent Lie algebra by \eqref{center}. For the
projection of the field in \eqref{taulead} write
\begin{equation*}
      Z=\tau\pa_u+(\beta x+\eta)\pa_x .
\end{equation*}
The array $\cC$ of \eqref{arrays} is now scalar, with $\kappa=1$ and
$\varsigma>0$. Its series is nonzero by analyticity and has polynomial
coefficients in $x$ by Lemma~\ref{polycoeffs}. By \eqref{formalC} we have
\begin{equation}\label{weightedZ}
       Z\cC+(\kappa\beta+\varsigma\tau')\cC=0 .
\end{equation}

\emph{The projected algebra.} We first show that every tangential field
$V=(D(u)x+H(u))\pa_x$ with $D(0)=0$ which commutes with $Z$ and satisfies
$V\cC+\kappa D\cC=0$ must vanish. The coefficient of $x$ in $[Z,V]$
gives $\tau D'=0$, hence $D=0$. The two equations reduce to
\begin{equation*}
              \tau H'=\beta H,\qquad H\pa_x\cC=0 .
\end{equation*}
If $H\ne0$, put $l=\operatorname{ord}_0 H\ge0$. Then
$\beta=\tau H'/H=l\lambda u^s+O(u^{s+1})$ and $\cC$ depends only on $u$.
Write its first term as $c_0u^r$, with $c_0\ne0$. The coefficient of
$u^{r+s}$ in \eqref{weightedZ} gives
\begin{equation*}
       \big(r+\kappa l+\varsigma(s+1)\big)\lambda c_0=0,
\end{equation*}
which is impossible, including when $l=0$.

The kernel of the normal projection of $\mathfrak p$ is an ideal.
If it were nonzero it would contain a nonzero central element, by
taking the last nonzero term of its successive brackets with
$\mathfrak p$. This element would satisfy the conditions just considered,
by \eqref{fieldinit} and \eqref{formalC}. Thus the kernel is zero.
The normal image has dimension one, so $\mathfrak p=\R Z$.
In particular $\eta(0)\ne0$, since the translations in Lemma~\ref{central}
span the screen.

\emph{Lifts of the stabilizer.} Fix $f\in G$ preserving $N$ and a lift
$\wh f$ of $f|_N$ to $\wt N$. This lift extends to a germ along $\wt N$.
Indeed a tubular neighborhood of $N$ is a product with an interval,
by transverse orientation. By compactness $f$ sends a smaller product into it
and lifts to the corresponding products with $\wt N$. Uniqueness of
lifts gives a conjugacy of the deck actions as germs. In the continued
coordinates of Section~\ref{ss:formal}, the projection of $\wh f$ has the form
\begin{equation*}
    P_f(u,x)=(U(u),\varepsilon B(u)x+c(u)),\qquad
    U(0)=0,\quad U'(0)=B(0)=1,\quad \varepsilon\in\{1,-1\}.
\end{equation*}
The normalizations are those of Proposition~\ref{leafconstant}.
On overlapping plaques the coefficients agree by uniqueness of an affine
expression on an interval. Thus this is a single germ on the connected
cover, and \eqref{arraylaw} holds for the continued array.

We claim that $(P_f)_*\mathfrak p=\mathfrak p$. For $\gamma\in\Gamma_1$
choose an integer $b_0>0$ such that
$\delta=\wh f\gamma^{b_0}\wh f^{-1}\in\Gamma_1$. Indeed $\wh f$ normalizes $\Gamma$,
and some positive power of every element of $\Gamma$ belongs to the finite-index
subgroup $\Gamma_1$. This does not require $\Gamma_1$ to be normal.
On $(u,x)$ the identity
\begin{equation*}
             \wh f\gamma^{b_0 t}\wh f^{-1}=\delta^t
\end{equation*}
holds for nonnegative integers $t$. Each coefficient in $u$ on either
side is polynomial in $t$ by \eqref{interp}, since $P_f$ and its inverse
are affine in $x$. The identity holds for real $t$. Differentiating at zero
proves the claim, as the projected generators span $\mathfrak p$.
Thus $(P_f)_* Z$ is a constant multiple of $Z$. Comparing the leading terms
of $U'\tau$ and $\tau\circ U$ shows that the multiple is one. Comparing
the $x$-components at $u=0$ now gives $\varepsilon\eta(0)=\eta(0)$,
so $\varepsilon=1$.

\emph{The centralizer.} Apply \eqref{interp} to $P_f$ itself on
$\R[x][[u]]$. This is legitimate since modulo $u$ the map is a translation
and $U'(0)=1$. At each order in $u$, substitution minus the identity
lowers the degree in $x$ on the corresponding successive quotient.
Consequently the interpolates $P_f^t$ form a formal one-parameter group.
They commute with $Z$ and satisfy \eqref{arraylaw} for $\cC$, by polynomial
continuation from integer powers. The generator
\begin{equation*}
       Y=\sigma\pa_u+(d x+e)\pa_x,\qquad d(0)=0,
\end{equation*}
commutes with $Z$ and satisfies $Y\cC+(\kappa d+\varsigma\sigma')\cC=0$.
The normal bracket gives $(\sigma/\tau)'=0$ in $\R((u))$, so
$\sigma=a\tau$ with $a\in\R$. The field $V=Y-aZ$ is tangential,
commutes with $Z$ and satisfies the linear array equation. Its linear
part at $u=0$ vanishes. Thus $V=0$ by the tangential vanishing argument
above. Since $Y=aZ$, we obtain
\begin{equation}\label{rankflow}
                       P_f=\exp(aZ).
\end{equation}
This equality is formal. Indeed, differentiating the group law determines
the flow successively in each order of $u$, beginning with translation in $x$.

\emph{Compactness.} Fix $\wh p\in\wt N$. For each $f$ choose the lift so
that $\wh f(\wh p)$ belongs to a fixed compact subset of $\wt N$, possible
by cocompactness. Write $x_0=x(\wh p)$. By \eqref{rankflow} the displacement
at $u=0$ is $a\eta(0)$, so $a$ is bounded. At flow time $t$ the orbit of $(0,x_0)$ is
$(0,x_0+t\eta(0))$. Since $\tau=O(u^2)$, its normal variation with initial value one
stays equal to one. As $\beta(0)=0$, the screen variation has initial value zero and
derivative $\beta'(0)(x_0+t\eta(0))+\eta'(0)$. Integration up to time $a$ gives
\begin{equation*}
  z=\pa_u(P_f)_x(0,x_0)
   =a\big(\beta'(0)x_0+\eta'(0)\big)+
       \tfrac12a^2\beta'(0)\eta(0).
\end{equation*}
Here $(P_f)_x$ denotes the second component. This computation uses only
the first jet of the actual projection. In genuine continued charts with $A=0$, as in
\eqref{quadraticshear}, take the Walker frame
$k=\pa_v$, $e=\pa_x$, $l=\pa_u-(bv+F)k$. The differential at $\wh p$
is an isometry for the two chart metrics, since $B(0)=1$. Pairing the
three images gives
\begin{equation*}
 k\longmapsto\wt k,\qquad e\longmapsto\wt e-z\wt k,\qquad
 l\longmapsto\wt l+z\wt e-\tfrac12 z^2\wt k .
\end{equation*}
Finitely many relatively compact continued charts suffice on the compact
target set. Thus at the single source point $p\in N$ below $\wh p$ the differentials
$Df(p)$ and their inverses are uniformly bounded in the auxiliary metric.
Lemma~\ref{fixedjet} makes the stabilizer relatively compact. It is closed
since $N$ is compact, contradicting the definition of an exceptional leaf.

\subsection{Screens of dimension at least two}\label{ss:higher}
We return to \eqref{taulead} and suppose $m\ge2$.

\emph{Step 1. Tangential fields.} Let $\mathsf Z_1$ be tangential. We claim that
\begin{equation}\label{tangent}
       \mathsf M_1=0,\qquad\chi_1=0 .
\end{equation}
Suppose first that $\mathsf M_1'\tau+\mathsf M_1\mathsf M-\mathsf M\mathsf M_1=0$. We take the
product with $\mathsf M_1$ for $\ip XY=\tr(X^\T Y)$. The commutator $[\mathsf M_1,\mathsf
M]=[\mathsf R_1,\mathsf R]$ is orthogonal to $\mathsf M_1=\beta_1I+\mathsf R_1$. Hence
$\tau(|\mathsf M_1|^2)'=0$, and $|\mathsf M_1|^2$ is constant. By \eqref{fieldinit} it is zero. As
the coefficients are real, $\mathsf M_1=0$, and $\chi_1=2\beta_1=0$.

It remains to see that the first expression in \eqref{matrixbr} is zero. By \eqref{center} $[\mathsf
Z,\mathsf Z_1]=c\,\mathsf Z_0$. Let $\tau_0$ be the $\pa_u$-coefficient of $\mathsf Z_0$. If
$\tau_0\ne0$, then $c\tau_0=0$, because the image in the fields $\tau\pa_u$ is commutative. Hence
$c=0$. If $\tau_0=0$, we first apply the argument to $\mathsf Z_1=\mathsf Z_0$, which commutes with
$\mathsf Z$. This gives $\mathsf M_0=0$. Then the linear part of $c\,\mathsf Z_0$ is zero for every
tangential $\mathsf Z_1$.

\emph{Step 2. The case $\tau_0\ne0$.} We take $\mathsf Z=\mathsf Z_0$. Choose $m$ fields in $\fn$
whose vectors $\mathsf h_i(0)$ form a basis of $\R^m$, and subtract multiples of $\mathsf Z_0$ such
that they become tangential. This does not change $\mathsf h_i(0)$, since $\mathsf h_0(0)=0$. They
commute with $\mathsf Z_0$. By \eqref{matrixbr} and \eqref{tangent} the matrix $\mathsf H$ with
columns $\mathsf h_i$ satisfies $\tau_0\mathsf H'=\mathsf M_0\mathsf H$. This gives
\begin{equation*}
        \mathsf M_0=\tau_0\,\mathsf H'\mathsf H^{-1}=O(u^{s+1}).
\end{equation*}
For the tangential fields \eqref{formalC} reads $(\mathsf h_i\cdot\pa)\cC=0$. Hence $\cC$ does not
depend on $x$. Let $u^rc_0$, $c_0\ne0$, be its first term. In \eqref{formalC} for $\mathsf Z_0$ the
coefficient of $u^{r+s}$ is
\begin{equation*}
       \big(r+\varsigma(s+1)\big)\,\lambda\,c_0=0,
\end{equation*}
because $\beta_0$ and $\mathsf R_0$ are $O(u^{s+1})$. This is impossible, since $r\ge0$ and
$\varsigma>0$.

\emph{Step 3. The case $\tau_0=0$.} Now $\mathsf Z_0$ is tangential, and $\mathsf M_0=0$, $\chi_0=0$
by \eqref{tangent}. Choose $\mathsf Z_1\in\fn$ with $\tau_1\ne0$ and $\mathsf h_1(0)\ne0$. If
necessary we add a multiple of another field. We complete to $m$ fields $\mathsf Z_1,\dots,\mathsf
Z_m$ such that the vectors $\mathsf h_i(0)$ form a basis, and $\mathsf Z_2,\dots,\mathsf Z_m$ are
tangential. Let $\tau_1$ be as in \eqref{taulead}. From \eqref{formalq} for $\mathsf Z_0$, and from
$[\mathsf Z_1,\mathsf Z_0]=0$,
\begin{equation}\label{centralcoeff}
     \pa q_0=-\mathsf h_0'-(\mathsf h_0\cdot\pa)A,\qquad\tau_1\,\mathsf h_0'=\mathsf M_1\,\mathsf h_0 .
\end{equation}
The $\pa_v$-components of $[\mathsf Z_i,\mathsf Z_0]=0$ are
\begin{equation}\label{verticalbr}
     \tau_i\,\pa_uq_0+(\xi_i\cdot\pa)q_0-\chi_iq_0-(\mathsf h_0\cdot\pa)q_i=0\qquad(1\le i\le m).
\end{equation}

\emph{Step 3a. $\mathsf h_0=O(u^{s+1})$.} Suppose $\mathsf h_0=u^lw+O(u^{l+1})$ with $w\ne0$. Here
$l\ge1$, since $\mathsf h_0(0)=0$. The product of the second equation in \eqref{centralcoeff} with
$\mathsf h_0$ is $\frac12\tau_1(|\mathsf h_0|^2)'=\beta_1|\mathsf h_0|^2$. Therefore
\begin{equation}\label{betalead}
       \beta_1=l\lambda u^s+O(u^{s+1}).
\end{equation}
Then $\chi_1=2\beta_1-\tau_1'=O(u^s)$, and $\chi_i=0$ for $i\ge2$. If $l\le s$, we compare the
coefficients of $u^{l-1}$ in \eqref{verticalbr}. By \eqref{centralcoeff} $\pa
q_0=-lu^{l-1}w+O(u^l)$, and $\xi_i=\mathsf h_i(0)+O(u)$. All other terms are $O(u^l)$. We get
$-l\,\mathsf h_i(0)\cdot w=0$ for all $i$, so $w=0$. This contradiction shows $l\ge s+1$.

\emph{Step 3b. $\mathsf h_0=0$.} We have $[\mathsf Z_1,\mathsf Z_2]=c\,\mathsf
Z_0$. By \eqref{matrixbr} and \eqref{tangent} its $\pa_x$-part is $\tau_1\mathsf h_2'-\mathsf
M_1\mathsf h_2=c\,\mathsf h_0$. The product with $\mathsf h_2$ gives
\begin{equation*}
      \beta_1|\mathsf h_2|^2=\tfrac12\tau_1(|\mathsf h_2|^2)'-c\,\mathsf h_0\cdot\mathsf h_2=O(u^{s+1}),
\end{equation*}
and $\mathsf h_2(0)\ne0$. It follows that $\beta_1=O(u^{s+1})$. If $\mathsf h_0\ne0$, this
contradicts \eqref{betalead}.

\emph{Step 3c. Contradiction.} Now $\mathsf h_0=0$, so $q_0=q_0(u)$ by \eqref{centralcoeff}, and
$q_0(0)=1$ by \eqref{center}. Equation \eqref{verticalbr} for $i=1$ gives
$\chi_1=\tau_1q_0'/q_0=O(u^{s+1})$. With Step 3b
\begin{equation*}
       (s+1)\lambda u^s+O(u^{s+1})=\tau_1'=2\beta_1-\chi_1=O(u^{s+1}),
\end{equation*}
which is impossible.

\subsection*{Conclusion of the proof of Proposition~\ref{trivial}}
In both cases we have shown that $\tau=0$ for all fields in $\fn$.
The one-parameter groups
$\gamma^s$, $\gamma\in\Gamma_1$, act trivially on $u$. For $s=1$ this says that $U(u)=u$ as a formal
power series, for each $\gamma\in\Gamma_1$. The germs $U$ are analytic, so $U(u)=u$. Every element
of $\Gamma$ has a positive power in $\Gamma_1$. An increasing germ of a homeomorphism of an interval
that has finite order is the identity. Hence the holonomy of $\cF$ along $N$ is trivial.\qed
\begin{remark}\label{parabolicmodel}
The deck equations alone allow nontrivial normal holonomy when $m=1$.
For example, take $F=(1+2ux)^{-1}$ in \eqref{ppwave} where $1+2ux>0$.
The fields
\begin{equation*}
   \pa_v,\qquad Z_*=u^2\pa_u+(1+ux)\pa_x-\tfrac12 x^2\pa_v
\end{equation*}
commute and $\Lie_{Z_*}h=2u h$, since $Z_*F=-2uF$. Here
$C_{uxu}=48u^3/(1+2ux)^4$, so each $x$-derivative has constant
first nonzero normal coefficient. On $u=0$ the time-one maps act
by translations in $(x,v+x^3/6)$ and give a compact quotient of this
plane. The normal germ of the second map is $u/(1-u)$. The example
is local. The noncompact stabilizer in Section~\ref{ss:rankone}
is needed to rule out precisely this kind of holonomy.
\end{remark}

\section{The circle fibration}\label{sec:circle}

\begin{prop}\label{fibers}
If $\cF$ has an exceptional leaf, there is a positive smooth function $\Omega$ on $M$ with
$\Omega=\lambda_f\,(\Omega\circ f)$ for all $f\in G$.
\end{prop}
\begin{proof}
\emph{Step 1. $\cF$ is a fibration.} Let $N$ be an exceptional leaf. By Proposition~\ref{trivial}
its holonomy is trivial. The stability theorem of Reeb \cite[Section~2.6]{Ha} gives a neighborhood
of $N$ that is a union of compact leaves. By a theorem of Haefliger \cite[Section~3.2, second theorem, p.~386]{Ha} a transversely analytic foliation of codimension one on a closed connected manifold
either has finitely many compact leaves, or all its leaves are compact. In our case all leaves are
compact. Since $\cF$ is transversely oriented, it is given by a smooth fibration with connected
fibers \cite[Section~3.3]{Ha},
\begin{equation*}
         \pi\colon M\longrightarrow\R/\Z .
\end{equation*}
From now on $u$ is a lift of the circle coordinate. We keep $h,x$ and change $v$ accordingly. Then
\begin{equation}\label{tone}
        t=1,\qquad K=B^2
\end{equation}
for all changes of charts, as functions of $u$. The charts are now only smooth in $u$, but this does
not affect \eqref{firstnormal} at leading order, nor the analyticity in $x$.
For type II use $-W_{uiuj}$ if $m\ge2$ and $-C_{uxu}$ if $m=1$.
As in Section~\ref{ss:arrays}, \eqref{arraylaw} still holds.

\emph{Step 2. Transverse multipliers.} We claim that $B\asymp1$ for changes of charts composed along
generators, in each fiber.

(a) Suppose that $\cC_i\not\equiv0$ for some $i$ with $i+\kappa>0$. This includes type I and both types for $m=1$. Fix a
fiber and let $\psi_i$ be the first normal coefficient of $\cC_i$ on it. By analyticity in $x$ and
compactness there is $l$ such that $\sum_{j\le l}|\pa^j\psi_i|^2$ has a positive lower bound in
finitely many charts. By \eqref{psijlaw} and \eqref{tone}
\begin{equation*}
        |\pa^j\psi_i|=B^{\,i+\kappa+j}\,|\pa^j\wt\psi_i|\qquad(0\le j\le l).
\end{equation*}
The right hand derivatives are bounded. Therefore $B$ cannot tend to zero. Reversing the path we get
an upper bound.

(b) In the remaining case we have $m\ge2$, type II and $\cC_1\equiv0$. Then $s_0=|\cC|$ depends on $u$ only,
and by \eqref{arraylaw} $s_0^{1/2}|\dd u|$ is a $G$-invariant density on the circle. It is positive
outside of finitely many points. The stabilizer of $N$ fixes a point of the circle and preserves the
orientation. Since it preserves the measure of all arcs that start at this point, it acts trivially
on the circle. Thus the same closed noncompact subgroup preserves every fiber.
For this subgroup as well as for chart changes we have $t=1$. On each fiber
\eqref{simlaw} holds with $p=2$, and Lemma~\ref{holonomy}(2) gives the claim.

\emph{Step 3. No similarities along the fibers.} We apply Proposition~\ref{compactleaf} to each
fiber, with $p=2$. The hypotheses \eqref{leafconn} and \eqref{primitive} are verified as in Step 1
and Step 3 of the proof of Proposition~\ref{leafconstant}. The bound for $a_0=B'/B$ follows from
Remark~\ref{tisone}, since $t=1$. We conclude that the factor $B$ of the change of charts along any
closed path in a fiber is one.

It follows that the leafwise one-form $\dd_\cF\log\rho$, which is well defined because $B$ is
constant on the leaves, has zero periods. We integrate it from a base point in each fiber, over
small intervals of the circle, and patch with a partition of unity on the circle. This gives a
smooth function $w$ on $M$ with $\dd_\cF w=\dd_\cF\log\rho$. The metric
\begin{equation*}
        h=e^{2w}g
\end{equation*}
differs from the metrics \eqref{walkform} by factors that depend on $u$ only. Hence $L$ is parallel
for $h$, and for $k=\grad_hu$
\begin{equation}\label{bglobal}
      \nabla^hk=b\,\dd u\otimes k
\end{equation}
with a smooth function $b$ on $M$. If $\pi_*\dV_h=D(u)|\dd u|$, replace $w$ by
$w-\frac1n\log D(u)$, using the pullback from the circle. The new metric
$h=e^{2w}g$ still satisfies \eqref{bglobal} with its own $k,b$, and now
\begin{equation}\label{volnorm}
      \pi_*\dV_h=|\dd u| .
\end{equation}

\emph{Step 4. The action on the circle.} Let $f\in G$, let $U$ be a lift to $\R$ of the induced
diffeomorphism of the circle, and put $t=U'>0$. Write $f^*h=B^2h$. Since $L$ is parallel for both
metrics, $B=B(u)$ by \eqref{Bofu}. We compare the volumes of the inverse images of arcs. By
\eqref{volnorm}
\begin{equation*}
        B^n=t .
\end{equation*}
Moreover $f$ maps the conditional probability measures of $\dV_h$ on the fibers to each other. With
$K=B^2/t$ the first equation in \eqref{wtrans} is $b=(\log K)'+t\,(b\circ f)$. We average it over
the fibers. Let $\bar b(u)$ be the average of $b$. Then
\begin{equation}\label{avb}
       \Big(\frac2n-1\Big)(\log t)'=\bar b-t\,(\bar b\circ U).
\end{equation}
Let $\varrho>0$ be a function on $\R$ with $(\frac2n-1)(\log\varrho)'=\bar b$. Then \eqref{avb} says
that $t\,(\varrho\circ U)/\varrho$ is constant. Thus there are constants $a_f,a>0$ with
\begin{equation*}
       t\,(\varrho\circ U)=a_f\,\varrho,\qquad\varrho(u+1)=a\,\varrho(u).
\end{equation*}
If $a=1$, we integrate the first equation over a period. This gives $a_f=1$, and we put
$\varrho_1=\varrho$. If $a\ne1$, let
\begin{equation*}
      \mathsf I(u)=\Big|\int_u^{\pm\infty}\varrho(\sigma)\,\dd\sigma\Big|,
\end{equation*}
where we take the end at which $\varrho$ decays exponentially. Then $\mathsf I\circ U=a_f\,\mathsf
I$ and $\mathsf I(u+1)=a\,\mathsf I(u)$. We put $\varrho_1=\varrho/\mathsf I$. In both cases
$\varrho_1$ is a positive smooth function on $\R/\Z$ with
\begin{equation*}
        t\,(\varrho_1\circ U)=\varrho_1 .
\end{equation*}
Therefore the metric $\varrho_1^{2/n}h$ is preserved by all $f\in G$:
\begin{equation*}
      f^*\big(\varrho_1^{2/n}h\big)=(\varrho_1\circ U)^{2/n}B^2h=\big(\varrho_1/t\big)^{2/n}\,t^{2/n}\,h=\varrho_1^{2/n}h .\qedhere
\end{equation*}
\end{proof}

\subsection*{Reduction to a fixed degree}
We collect what remains to be done. If every leaf has a coefficient that is not a polynomial, we use
Proposition~\ref{nonpoly}. Otherwise there is a leaf $N$ on which all defined $\psi_j$ are
polynomials.

Suppose first that no $\cC_j$ vanishes identically. The restriction of $\cC$ to $N$ is zero or equal
to $\psi_0$. In both cases it is a polynomial, and $N\subset Z_j$ for some $j$. Hence $N$ is compact
with a stabilizer of finite index. This means that $N$ is exceptional, and we use
Proposition~\ref{fibers}.

Now let $d\ge0$ be the least integer with $\cC_{d+1}\equiv0$. Then $\cC_d$ is constant in $x$ on
each plaque. All coefficients $\psi_j$ on all leaves are polynomials. If $Z_d\ne\varnothing$, its
leaves are exceptional, and we use Proposition~\ref{fibers} again. We are left with the case
\begin{equation}\label{top}
       \cC_{d+1}\equiv0,\qquad\cC_d\ne0\quad\text{at every point of }M .
\end{equation}
This case is treated in the next four sections.

\section{A Weyl connection}\label{sec:weyl}

From now on we assume \eqref{top}. The norm $s_d=|\cC_d|$ is positive and depends on $u$ only.

\subsection{Normalization}\label{ss:weylnorm}
We choose a new first integral $u$ whose derivative with respect to the old one is
$s_d^{1/\varsigma}$, keep $h,x$ and change $v$ accordingly. By \eqref{arraylaw} this gives $s_d=1$.
For type II we use the curvature components of Section~\ref{sec:circle},
so $b$ depends on $u$ only. Now \eqref{arraylaw} for $j=d$ says
$1=B^{d+\kappa}t^\varsigma$. Hence
\begin{equation}\label{globalpowers}
      t=B^{-q},\qquad K=\frac{B^2}t=B^p,\qquad q=\frac{d+\kappa}\varsigma\ge0,\qquad p=2+q .
\end{equation}
In contrast to \eqref{qp} these are identities of functions of $u$. Put
\begin{equation}\label{alpha}
     \alpha=\rho^q\,\dd u,\qquad k_\alpha=\alpha^{\sharp_g}=\rho^p\,k,\qquad\beta=\dd\log\rho+\frac1p\,b\,\dd u .
\end{equation}

\begin{lemma}\label{weylglobal}
The one-forms $\alpha$, $\beta$ and the null vector field $k_\alpha$ are globally defined on $M$.
For $f\in G$
\begin{equation}\label{weyllaw}
      f^*\alpha=\lambda_f^{-q}\,\alpha,\qquad Df\,k_\alpha=\lambda_f^p\;k_\alpha\circ f,\qquad\dd\log\lambda_f=\beta-f^*\beta .
\end{equation}
\end{lemma}
\begin{proof}
We use \eqref{lambdaB} in the form $\wt\rho\circ f=B\rho/\lambda_f$. For $f$ between two Walker
charts
\begin{equation*}
  \begin{split}
   f^*\wt\alpha&=(\wt\rho\circ f)^q\,t\,\dd u=\lambda_f^{-q}B^q\rho^q\,B^{-q}\,\dd u=\lambda_f^{-q}\alpha,\\
   f^*\wt\beta&=\dd\log\frac{B\rho}{\lambda_f}+\frac1p\,(\wt b\circ f)\,t\,\dd u
      =\dd\log\frac{B\rho}{\lambda_f}+\frac1p\big(b-(\log K)'\big)\dd u=\beta-\dd\log\lambda_f .
  \end{split}
\end{equation*}
In the last step $(\log K)'=p\,(\log B)'$. The law for $k_\alpha$ follows from that of $\alpha$. For
changes of charts $\lambda_f=1$, and the equations say that the forms are globally defined.
\end{proof}

By \eqref{confchange} and \eqref{weyllaw} $G$ preserves the torsion free connection
\begin{equation}\label{WDdef}
    \WD_UV=\nabla^g_UV+\beta(U)V+\beta(V)U-g(U,V)\,\beta^\sharp .
\end{equation}
It is a \emph{Weyl connection}, which means that it preserves the conformal class. In the scale
$h=\rho^2g$ it is given by the same formula with $\nabla^h$ and with the one-form
$\beta-\dd\log\rho=\frac1pb\,\dd u$.

Along a leaf, in continued charts, $\beta=\dd\log\rho$. Consider the holonomy of $\cF$ along a path
$c$ in a leaf. It preserves $\dd u$. Therefore its derivative, measured with $\alpha=\rho^q\dd u$ at
both ends, is
\begin{equation}\label{normalhol}
        \exp\Big(q\int_c\beta\Big).
\end{equation}

\subsection{Affine arrays}\label{ss:affine}
\begin{lemma}\label{affine}
Suppose $q>0$. Then either Theorem~\ref{main} holds, or for each Walker chart there is an array
$\mathsf U_h$ of functions that is affine in $x$ with nonzero linear part on each plaque, does not
depend on $v$, and satisfies
\begin{equation}\label{affinebound}
         |\mathsf U_h|\le C\rho
\end{equation}
with a uniform constant. Under a change of charts the target value at the
corresponding point is $B$ times the source value up to an orthogonal
action. In particular the affine functions continue along paths in the leaves.
\end{lemma}
\begin{proof}
\emph{The case $d\ge1$.} Put $\mathsf U_h=\cC_{d-1}$. Its derivative is $\cC_d\ne0$, which is
constant on plaques. By \eqref{arraylaw} and \eqref{globalpowers}
\begin{equation*}
     |\cC_{d-1}|=B^{d-1+\kappa}t^\varsigma\,|\wt\cC_{d-1}\circ f|=B^{-1}\,|\wt\cC_{d-1}\circ f| .
\end{equation*}
Thus $|\mathsf U_h|/\rho$ is a well defined continuous function on $M$, hence bounded.

\emph{The case $d=0$ and $m=1$.} We may assume there is no exceptional
leaf, by Proposition~\ref{fibers}. We use $A=0$ as in
Section~\ref{ss:walker}. The two types now require different arguments.

In type II, $|F_{xxx}|=1$, $t=B^{-1/2}$ and $p=5/2$. Put $a=B'/B$.
Here $b=b(u)$, because the normalization of the first integral may
have changed the pp-wave coordinates. By \eqref{quadraticshear},
$Q_{xx}=-K a$. Comparing the terms independent of $v$ in the
$\dd u^2$ coefficient of $f^*\wt h=B^2h$ gives
\begin{equation*}
 B^2F=tQ_u+t^2\big((\wt b\circ f)Q+\wt F\circ f\big)
                 +\tfrac12(P'x+c')^2 .
\end{equation*}
Differentiating twice in $x$ and using $b=pa+t(\wt b\circ f)$, we obtain
\begin{equation*}
 \begin{split}
    F_{xx}&=t^2(\wt F_{xx}\circ f)-a'-ba+a^2,\\
    b'&=pa'-\tfrac12 at(\wt b\circ f)+t^2(\wt b'\circ f).
 \end{split}
\end{equation*}
The terms involving $a$ and $a'$ cancel in the combination
\begin{equation}\label{cottonaffine}
    \mathsf U_h=F_{xx}+\tfrac25 b'+\tfrac6{25}b^2
                 =B^{-1}(\mathsf U_{\wt h}\circ f).
\end{equation}
It is affine in $x$ with slope $F_{xxx}$ of absolute value one.

In type I we have $|b_x|=1$, $t=B^{-1}$ and $p=3$. By
\eqref{cottonthree} only $D=C_{uxu}$ and its skew mate can be nonzero,
and $D$ is independent of $v$. Thus $D\not\equiv0$, and for every $j\ge0$
\begin{equation}\label{cottonweights}
       |\pa_x^jD|=B^{j-1}|(\pa_{\wt x}^j\wt D)\circ f|.
\end{equation}
If $\pa_x^jD\not\equiv0$, the leaves where it vanishes identically
form a finite union of compact leaves, by the analytic argument in
Section~\ref{ss:leadcoef}. Their stabilizers have finite index and are
noncompact. Each such leaf would be exceptional, since $b_x$ is locally
constant in the normalized charts. There are therefore no such leaves.

If $D_{xx}\not\equiv0$, analyticity along the screen now implies that
at each point some $\pa_x^jD$ with $j\ge2$ is nonzero. Compactness
gives a common finite range $2\le j\le J$. Let $L_0$ be a positive
common multiple of $1,\ldots,J-1$. Set
\begin{equation}\label{cottonscale}
     S=\left(\sum_{j=2}^{J}(\pa_x^j D)^{2L_0/(j-1)}\right)^{1/(2L_0)} .
\end{equation}
This is positive and smooth. Equation \eqref{cottonweights} gives
$S=B(\wt S\circ f)$, so $\Omega=\rho S$ solves \eqref{scale}
by \eqref{lambdaB}. If $D_x\equiv0$, then $D$ is nowhere zero since
it is constant on each plaque. Take $S=1/|D|$ to obtain the same conclusion.
In the remaining case $D_{xx}\equiv0$ and $D_x\not\equiv0$. The slope
is constant on each plaque and nowhere zero, so take $\mathsf U_h=D$.

In both affine cases $|\mathsf U_h|/\rho$ is independent of the chart
by \eqref{lambdaB}, \eqref{cottonaffine} and \eqref{cottonweights}.
It is bounded by compactness. This proves the lemma for $m=1$.

\emph{The case $d=0$ and $m\ge2$.} Since $q>0$, we have type I with $\kappa=\varsigma=1$, $q=1$, $p=3$. The
array $\cC=(\pa b,\pa\cB)$ depends on $u$ only and has norm one. By \eqref{arraylaw} its two entries
transform separately.

(i) Suppose that $\pa\cB$ vanishes on some leaves, but not identically. As for $Z_j$ these leaves
form a finite union of compact leaves with stabilizers of finite index. All coefficients on them are
constant. Hence they are exceptional, and Proposition~\ref{fibers} proves Theorem~\ref{main}.

(ii) Suppose that $\pa\cB\ne0$ everywhere. The connection $\WD$ preserves $L$ and $L^\perp$, so it
induces a connection on the screen bundle $L^\perp/L$. In the scale $h$ we subtract $\frac13b\,\dd
u$ times the identity. The result is a metric connection for $h$. For another scale $B^2h$ it
corresponds to this one under the isometry $V\mapsto B^{-1}V$. In the coordinate frame $\pa_i$ of
the screen the connection form vanishes on the leaves, and in the direction $\pa_u$ it is the skew
matrix
\begin{equation}\label{Jmatrix}
     \mathsf J(u,x),\qquad\ip{\mathsf J\pa_i}{\pa_j}=\tfrac12\cB_{ij} .
\end{equation}
This follows from the Koszul formula for \eqref{walkform}. By \eqref{globalpowers} $Bt=1$, so $\cC$
changes only by the orthogonal action on the screen. Let $\mathsf U_h$ be the covariant derivative
of $\cC$ in the direction $\pa_u$,
\begin{equation*}
      \mathsf U_h=\cC'(u)+\mathsf J(u,x)\cdot\cC .
\end{equation*}
The covariant derivative of $\cC$ is the one-form $\mathsf U_h\,\dd u$. Hence a change of charts
multiplies $\mathsf U_h$ by $1/t=B$ and acts orthogonally on the indices. As in the first case we
get \eqref{affinebound}. Since $\pa\cB$ is constant on plaques, $\mathsf J$ is affine in $x$, and so
is $\mathsf U_h$.

We show that the linear part of $\mathsf U_h$ is not zero. For $a\in\R^m$ let $\mathsf
J_a=(a\cdot\pa)\mathsf J$, a skew matrix, linear in $a$. If the linear part of $\mathsf U_h$ is
zero, then all $\mathsf J_a$ annihilate the tensor $\pa\cB$. This means that the map
$a\mapsto\mathsf J_a$ is equivariant:
\begin{equation}\label{Jequi}
      [\mathsf J_a,\mathsf J_y]=\mathsf J_{\mathsf J_ay}\qquad(a,y\in\R^m).
\end{equation}
Since $\cB$ is closed in $x$, we also have
\begin{equation}\label{Jcyc}
      \ip{\mathsf J_ay}z+\ip{\mathsf J_yz}a+\ip{\mathsf J_za}y=0 .
\end{equation}
Let $\mathsf E=\{a:\mathsf J_a=0\}$. By \eqref{Jequi} each $\mathsf J_a$ preserves $\mathsf E$, and
hence $\mathsf E^\perp$. For $y,z\in\mathsf E$ \eqref{Jcyc} gives $\ip{\mathsf J_ay}z=0$, so
$\mathsf J_a\mathsf E=0$. For $a,y\in\mathsf E^\perp$ the left side of \eqref{Jequi} is skew in
$(a,y)$. This shows that $\mathsf J_ay+\mathsf J_ya\in\mathsf E\cap\mathsf E^\perp=0$. Hence the
form $\ip{\mathsf J_ay}z$ on $\mathsf E^\perp$ is alternating in all three arguments. By
\eqref{Jcyc} three times this form is zero. Thus $\mathsf J_a=0$ for all $a$, which contradicts
$\pa\cB\ne0$.

(iii) Suppose finally that $\pa\cB\equiv0$. We show that then $G$ is compact, which is excluded. Put
$w=\frac1m\pa b$, so $|w|=\frac1m$, and use the frame
\begin{equation*}
     k=\pa_v,\qquad E_i=\pa_i-A_ik,\qquad l=\pa_u-(bv+F)k .
\end{equation*}
We use the indices $v,i,u$ for $k,E_i,l$. From \eqref{recurrent} and \eqref{decomp} we compute
\begin{equation}\label{Wcomp}
  \begin{gathered}
    R_{uvui}=-\pa_ib,\qquad R_{uijs}=\tfrac12\pa_i\cB_{js}=0,\qquad(\Sch_h)_{ui}=w_i,\\
    W_{uvui}=-(m-1)w_i,\qquad W_{uijs}=\delta_{ij}w_s-\delta_{is}w_j .
  \end{gathered}
\end{equation}
All components of $W$ other than those related to \eqref{Wcomp} by symmetries and $W_{uiuj}$ are
zero. Consider a null rotation $k\mapsto k$, $E_i\mapsto E_i-z_ik$, $l\mapsto
l+\sum_iz_iE_i-\frac12|z|^2k$ with $z\in\R^m$. By \eqref{WCdegree} only terms linear in $z$ change
the component $W_{uiuj}$, and it changes by
\begin{equation}\label{injective}
     m\,(z_iw_j+w_iz_j)-2(z\cdot w)\,\delta_{ij} .
\end{equation}
In an orthonormal basis with $w=\frac1me_1$ the square of the norm of \eqref{injective} is
\begin{equation*}
      \frac{4(m-1)}m\,z_1^2+2\sum_{i\ge2}z_i^2 .
\end{equation*}
As $m\ge2$, this controls $|z|$.

Let $f\in G$. Since $\int_M\lambda_f^n\,\dV_g=\vol_g(M)$ and $M$ is connected, there is a point
$p_f$ with $\lambda_f(p_f)=1$. We use finitely many charts. By \eqref{lambdaB} and
\eqref{globalpowers} the numbers $B,t,K$ of $f$ at $p_f$ are bounded with bounded inverses. Hence
$Df(p_f)$ is the product of bounded maps and a null rotation with some parameter $z$. The components
of $W$ are bounded in these charts, both at $p_f$ and at $f(p_f)$. Therefore \eqref{injective}
bounds $z$, and $Df(p_f)$, $Df(p_f)^{-1}$ are bounded. By the last equation in \eqref{weyllaw}
$\dd\log\lambda_f(p_f)$ is bounded too. By Lemma~\ref{twojets} $G$ is compact, a contradiction.
\end{proof}

\subsection{A contracting chain of plaques}\label{ss:contract}
\begin{lemma}\label{contract}
Suppose $q>0$ and that the arrays $\mathsf U_h$ of Lemma~\ref{affine} exist. From every point of $M$
we can follow a path in its leaf to a point of a transverse interval $\mathsf T$ with the following
property. A finite chain of plaques induces a holonomy map that sends $\mathsf T$ into its interior,
with derivative less than $\frac12$.
\end{lemma}
\begin{proof}
\emph{Step 1. A path with growing $\rho$.} At the given point choose a unit vector $a\in\R^m$ with
$(a\cdot\pa)\mathsf U_h\ne0$. Replacing $a$ by $-a$ we may assume $\ip{\mathsf
U_h}{(a\cdot\pa)\mathsf U_h}\ge0$. We lift the ray $x=x_0+\sigma a$, $\sigma\ge0$, to a path in the
leaf that is tangent to a fixed smooth complement of $L$ in $L^\perp$, and we continue the charts
along it. Then $\mathsf U_h(\sigma)=\mathsf U_h(0)+\sigma\,(a\cdot\pa)\mathsf U_h$. By
\eqref{affinebound}
\begin{equation*}
       \rho(\sigma)\ge c_1\sigma,\qquad c_1>0 .
\end{equation*}
The $g$-length of the velocity is $1/\rho$, so its auxiliary length is at most $C/\rho$. Since
$\beta=\dd\log\rho$ along the path, $|\rho'(\sigma)|\le C'$. The path cannot end at a finite
$\sigma_0>0$, because its length near $\sigma_0$ is finite and $\rho$ stays bounded and positive
there. Hence it is defined for all $\sigma\ge0$, and $\rho(\sigma)\asymp\sigma$ for $\sigma\ge1$.

\emph{Step 2. Contraction.} Divide the path at $\sigma=2^j$. Each piece has uniformly bounded
length. By \eqref{normalhol} the holonomy from the point $\sigma=2^j$ back to $\sigma=2^i$, $i<j$,
including projections to finitely many fixed transversals, has derivative at most
$C_1\,2^{-q(j-i)}$. Cover $M$ by smaller boxes relatively compact in larger
foliation boxes. By a Lebesgue number and the length bound, each piece requires only
a bounded number of these boxes. Hence the one-piece holonomies have domains of
a common radius and their logarithmic derivatives $\log U'$ are uniformly Lipschitz.
By the usual distortion estimate
there is $\eps>0$ such that all backward holonomies are defined on intervals of radius $\eps$, with
derivative at most twice the value at the center. Indeed, if this holds for the first steps, the
total distortion is at most
\begin{equation*}
        C_2\,\eps\sum_{i\ge0}2^{-qi},
\end{equation*}
which is less than $\log2$ for small $\eps$, and the images fit into the next domains.

There are $i<j$ with $j-i$ arbitrarily large such that the two corresponding points project to
points of the same transversal with distance less than $\eps/4$. For large $j-i$ the backward
holonomy maps the closed interval of radius $\eps/2$ about the later point into its interior, with
derivative less than $\frac12$. We take this interval as $\mathsf T$.
\end{proof}

\section{Comparison of paths under conformal maps}\label{sec:comparison}

We keep the assumption \eqref{top} and the notation \eqref{globalpowers}, \eqref{alpha}. The case
$q=0$ is included. In this section we compare a path $c$ in a leaf with its image under $f\in G$.
The differential $Df$ can contain a large null rotation. We perturb $c$ in the normal direction so
that this null rotation has no effect.

\begin{lemma}\label{minimal}
Let $p=q+2$, $q\ge0$.
\begin{enumerate}
\item Let $f_i\in G$ and let $p_i$ be a point where $\lambda_{f_i}$ is minimal. Suppose
$\lambda_{f_i}(p_i)\to0$ and $p_i\to p_*$. Then $\int_c\beta\ge0$ for every piecewise smooth path
$c$ in a leaf that starts at $p_*$.
\item Suppose there is $\Lambda_0\ge1$ with $\Lambda_0^{-1}\le\lambda_f\le\Lambda_0$ on $M$ for all
$f\in G$. Then $\big|\int_c\beta\big|\le2\log\Lambda_0$ for every segment $c$ of a generator.
\end{enumerate}
\end{lemma}
\begin{proof}
\emph{Step 1. The perturbation.} Let $l$ be a smooth null vector field on $M$ with $\alpha(l)=1$. We
obtain it from any field with $\alpha=1$ by adding a multiple of $k_\alpha$. Then $g(k_\alpha,l)=1$.
Let $\Phi_r$ be the flow of $l$. For a path $c$ in a leaf and a function $r$ of the path time, with
$r(0)=0$, consider
\begin{equation*}
      y=\Phi_r(c),\qquad z=f(y),\qquad \dot y=V+e\,l,\quad V\in\ker\alpha,\quad e=\dot r+a,\quad a=\alpha\big((\Phi_r)_*\dot c\big).
\end{equation*}
We write $\lambda=\lambda_f(y)$. For $|r|\le1$ the vector $V=(\Phi_r)_*\dot c-a\,l$ is bounded
independently of $\dot r$, and $|a|\le C|r|$, since $\alpha(\dot c)=0$. By \eqref{weyllaw} and
conformality
\begin{equation}\label{split}
 \begin{split}
    Df\,l&=\lambda^{-q}\big(l+\mathsf s-\tfrac12|\mathsf s|^2k_\alpha\big),\\
    Df\,V&=\mathsf w+\mu\,k_\alpha,\qquad\mu=\lambda^p\,g(l,V)-\mathsf s\cdot\mathsf w,\qquad|\mathsf w|=\lambda\,|V|_g\le C\lambda .
 \end{split}
\end{equation}
Here $\mathsf s$ and $\mathsf w$ lie in the positive definite space $\{l,k_\alpha\}^\perp$ at $z$.
The vector $\mathsf s$ is the parameter of the null rotation. The formula for $\mu$ follows from
$g(Df\,l,Df\,V)=\lambda^2g(l,V)$. We now choose $r$ as the solution of
\begin{equation}\label{perturb}
      \dot r=-a+\frac{2\lambda^q\mu}{1+|\mathsf s|^2},\qquad r(0)=0,\qquad\text{so that}\qquad e=\frac{2\lambda^q\mu}{1+|\mathsf s|^2} .
\end{equation}
Inserting this into $\dot z=Df\,V+e\,Df\,l$ we get
\begin{equation}\label{zdot}
     \dot z=\mathsf w+\frac{\mu}{1+|\mathsf s|^2}\,k_\alpha+\frac{2\mu}{1+|\mathsf s|^2}\,(l+\mathsf s).
\end{equation}

\emph{Step 2. Proof of (1).} Suppose $\lambda\le1$ and $|r|\le1$. As $|\mu|\le
C(\lambda^p+\lambda|\mathsf s|)$ and $p\ge2$, \eqref{perturb} and \eqref{zdot} give
\begin{equation}\label{estone}
      |e|\le C\lambda^{q+1},\qquad|\dot z|\le C\lambda,
\end{equation}
with constants that do not depend on $\mathsf s$. By \eqref{weyllaw}
\begin{equation}\label{loglam}
      \frac{\dd}{\dd\sigma}\log\lambda_f(y)=\beta(\dot y)-\beta(\dot z),
\end{equation}
where $\sigma$ is the path time. In particular this derivative is bounded.

Let $c$ start at $p_*$. Extend its velocity piecewise to a smooth time-dependent
field tangent to the foliation. Its trajectories $c_i$ starting at $p_i$ converge
to $c$ piecewise in $C^1$. We apply Step 1 to $f_i$ and $c_i$.
By \eqref{loglam} and Gronwall's inequality,
as long as $\lambda\le1$ and $|r|\le1$,
\begin{equation*}
    \lambda_{f_i}(y_i)\le C'\,\lambda_{f_i}(p_i)\longrightarrow0,\qquad|r_i|\le C'\,\lambda_{f_i}(p_i)^{q+1}\longrightarrow0 .
\end{equation*}
Hence, for large $i$, the two conditions hold along the whole path. By \eqref{estone} $\dot r_i\to0$
and $\dot z_i\to0$ uniformly. We integrate \eqref{loglam} and use that $\lambda_{f_i}$ is minimal at
$y_i(0)=p_i$:
\begin{equation*}
    0\le\log\frac{\lambda_{f_i}(y_i(1))}{\lambda_{f_i}(p_i)}=\int_{y_i}\beta-\int_{z_i}\beta\longrightarrow\int_c\beta .
\end{equation*}

\emph{Step 3. Proof of (2).} Since $G$ is not compact, there is a sequence $f_i$ in $G$ without
convergent subsequence. Let $\mathsf s_i$ be the null rotation parameters in \eqref{split}, as
functions on $M$. Then $\inf_M|\mathsf s_i|\to\infty$. Otherwise, by \eqref{split} and the bounds
for $\lambda$, there are points where $Df_i$ and $Df_i^{-1}$ are bounded for a subsequence. By
\eqref{weyllaw} $\dd\log\lambda_{f_i}$ is bounded as well, and Lemma~\ref{twojets} gives a
convergent subsequence.

Let $c$ be a segment of a generator and apply Step 1 to $f_i$ and $c$. At $r=0$
the vector $V=\dot c$ lies in $L$. Its projection to the screen depends smoothly on
$r$ and vanishes at zero. Therefore $|V|_g=O(|r|)$, and
\begin{equation*}
     |\mathsf w|\le C_c|r|,\qquad|\mu|\le C_c(1+|\mathsf s|\,|r|),\qquad|e|+|\dot z|\le C_c\big(|r|+|\mathsf s|^{-1}\big).
\end{equation*}
By \eqref{perturb} $|\dot r|\le C_c(|r|+|\mathsf s_i|^{-1})$. Hence $r_i,\dot r_i,\dot z_i\to0$
uniformly along $c$. We integrate \eqref{loglam} and obtain
\begin{equation*}
      \Big|\int_c\beta\Big|=\lim_{i\to\infty}\Big|\log\frac{\lambda_{f_i}(y_i(1))}{\lambda_{f_i}(y_i(0))}\Big|\le2\log\Lambda_0 .\qedhere
\end{equation*}
\end{proof}

\begin{cor}\label{uniformbounds}
Suppose $q>0$ and that the affine arrays of Lemma~\ref{affine} exist. Then there is $\Lambda_0\ge1$
with $\Lambda_0^{-1}\le\lambda_f\le\Lambda_0$ for all $f\in G$.
\end{cor}
\begin{proof}
Suppose there are $f_i\in G$ with $\min_M\lambda_{f_i}\to0$. After passing to a subsequence we are
in the situation of Lemma~\ref{minimal}(1). Starting at $p_*$ we follow the path of
Lemma~\ref{contract} to the interval $\mathsf T$. Then we run through the chain of plaques again and
again. This gives paths in the leaf of $p_*$. Each circuit multiplies the derivative of the holonomy
by a factor less than $\frac12$. Measuring it with $\alpha$ changes it by a bounded factor only. By
\eqref{normalhol} the integrals of $q\beta$ along these paths tend to $-\infty$. This contradicts
Lemma~\ref{minimal}(1). Thus $\lambda_f$ is bounded below by a positive constant, uniformly in $f\in
G$. For the upper bound we use $\lambda_{f^{-1}}\circ f=\lambda_f^{-1}$.
\end{proof}

\section{Almost every leaf has a complete transverse space}\label{sec:complete}

In this section we assume \eqref{top}, $q\ge0$, and that there is $\Lambda_0$ with
$\Lambda_0^{-1}\le\lambda_f\le\Lambda_0$ for all $f\in G$, as in Lemma~\ref{minimal}(2).

\subsection{The radius function on the leaves}\label{ss:leafradius}
On the universal cover $\wt N$ of a leaf $N$ we continue $x,k,\rho$ by \eqref{globalpowers}. Since
$\beta=\dd\log\rho$ on leaves, Lemma~\ref{minimal}(2) gives
\begin{equation}\label{rhobound}
       \Lambda_0^{-2}\le\frac{\rho(p_1)}{\rho(p_2)}\le\Lambda_0^2\qquad\text{if }p_1,p_2\text{ lie on the same generator of }\wt N .
\end{equation}
The field $k_\alpha=\rho^pk$ is complete, because $M$ is compact. By \eqref{rhobound} $k$ is also
complete on $\wt N$, and the transverse multipliers of all generator segments are bounded above and
below. As in Lemma~\ref{orbitspace} it follows that the space of generators
\begin{equation*}
      \mathsf Q=\wt N/\{\text{generators}\}
\end{equation*}
is a Hausdorff manifold with a local diffeomorphism $x\colon\mathsf Q\to\R^m$. Here $N$ need not be
compact. The common radius of the transverse balls comes from the finitely many Walker charts of
$M$, and the holonomies of generators inside a leaf are similarities in $x$.

Write $\delta_{\rm dev}$ for the radius of Section~\ref{ss:radius} in a continued
coordinate $x$ on $\wt N$, pulled back from $\mathsf Q$, and $\rho_{\rm dev}$ for
the corresponding scale. In a Walker chart $W$ put
\begin{equation}\label{localradius}
  \delta_W(p)=\rho_W(p)\,
     \frac{\delta_{\rm dev}(\wh p)}{\rho_{\rm dev}(\wh p)},\qquad \wh p\in\wt N
     \text{ over }p .
\end{equation}
Indeed, a similarity of ratio $B$ multiplies the radii of inverse branches by $B$.
By \eqref{decklaw} both terms in the quotient acquire the same factor under a deck
transformation or a change of the initial developing chart. Equivalently, continue
the coordinates of $W$ from a lift of the plaque and use the radius in those coordinates.
In particular $\delta_W$ is independent of $v$. We omit the subscript when the chart is
understood. The law on overlaps is $\wt\delta\circ f=B\delta$, and the smaller boxes
give a uniform positive lower bound for $\delta$.

\begin{lemma}\label{measurable}
In a Walker chart the set $\{\delta>R\}$ is open for each $R>0$. In particular $\delta$ is
measurable.
\end{lemma}
\begin{proof}
We use the Weyl connection $\WD$ of \eqref{WDdef}. In the scale $h$ its one-form is $\frac1pb\,\dd
u$. With \eqref{walkerleaf} we get on the leaves
\begin{equation}\label{WDleaf}
    \WD_{\pa_i}\pa_j=\Gamma_{ij}(u,x)\,k,\quad\Gamma_{ij}=\tfrac12(\pa_iA_j+\pa_jA_i)-\tfrac1pb\,\delta_{ij},\qquad\WD_k\pa_i=\WD_{\pa_i}k=\WD_kk=0 .
\end{equation}
In particular the leaves are totally geodesic for $\WD$. A $\WD$-geodesic in a leaf satisfies
\begin{equation}\label{WDgeod}
      \ddot x=0,\qquad\ddot v=-\sum_{i,j}\Gamma_{ij}(u,x)\,\dot x_i\dot x_j .
\end{equation}

Let $z$ be a point with $\delta(z)>R$ and choose $R'$ with $R<R'<\delta(z)$. Near $z$ choose linear
maps $\mathsf E_y\colon\R^m\to T_y\cF$, depending smoothly on $y$, with $\dd x\circ\mathsf E_y=\id$.
We claim that for $|a|\le R'$ the $\WD$-geodesic with initial velocity $\mathsf E_za$ exists up to
time one. We lift it to the universal cover of the leaf. By definition of $\delta$ the segment
$x(z)+ta$, $0\le t\le1$, has a lift to $\mathsf Q$. We divide it into finitely many arcs over which
$\wt N\to\mathsf Q$ has a smooth section. The complete flow of $k$ from such a section defines a local diffeomorphism
from the product of a screen disk with $\R$. Pull back the connection to
this product. Equation~\eqref{WDgeod} holds locally, and its coefficients
are independent of $v$ along each entire line, since changing the local
section adds only a function of $x$ to $v$.
Hence the solution exists over each arc, and we can continue it to the next one.

The set of initial vectors for which a geodesic exists up to time one is open in $TM$. By
compactness of $\{|a|\le R'\}$ the geodesics with initial velocity $\mathsf E_ya$, $|a|\le R'$,
exist up to time one for all $y$ near $z$. They stay in the leaf of $y$. By \eqref{WDgeod} their
endpoints, lifted to the universal cover and projected to $\mathsf Q$, have coordinates $x(y)+a$ and
depend smoothly on $a$. They define a section of $x$ over the ball of radius $R'$ about $x(y)$.
Hence $\delta(y)\ge R'>R$.
\end{proof}

\subsection{An integral formula}\label{ss:integral}
\begin{prop}\label{almost}
For almost every point of $M$ the map $x\colon\mathsf Q\to\R^m$ of its leaf is a diffeomorphism.
\end{prop}
\begin{proof}
Put $f=\delta^{-m}$, with $f=0$ where $\delta=\infty$. This function is measurable and locally
bounded in each Walker chart. By \eqref{weaklap} with $a=m$, on each plaque
\begin{equation}\label{leaflap}
       \Delta_xf\ge2m\,\delta^{-m-2}\ge0
\end{equation}
in the sense of distributions. This is also true if $\delta=\infty$ on the leaf. By Fubini's theorem
\eqref{leaflap} holds in the chart. Consider the vector density
\begin{equation*}
      \mathcal X=\Big(\grad_hf-\frac mp\,f\,b\,k\Big)\dV_h
\end{equation*}
with distributional coefficients. It does not depend on the chart. To see this, let $\wt h=B^2h$ and
$\wt f=B^{-m}f$ at corresponding points. Since $n=m+2$,
\begin{equation*}
     \grad_{\wt h}\wt f\;\dV_{\wt h}=\big(\grad_hf-m(\log B)'f\,k\big)\dV_h .
\end{equation*}
For the second term we use $k=K\wt k$, $K=B^2/t$ and \eqref{wtrans}, where $(\log K)'=p(\log B)'$:
\begin{equation*}
     -\frac mp\,\wt f\,\wt b\,\wt k\,\dV_{\wt h}=-\frac mp\,f\,t\,\wt b\,k\,\dV_h=\Big(-\frac mp\,f\,b\,k+m(\log B)'f\,k\Big)\dV_h .
\end{equation*}
The sum of the right sides is the expression in the first chart.

In the coordinates of \eqref{walkform} $\dV_h=|\dd u\,\dd x\,\dd v|$ and
\begin{equation*}
     \grad_hf=\sum_i(\pa_if)\,\pa_i+\Big(\pa_uf-\sum_iA_i\pa_if\Big)\pa_v+(\pa_vf)\big(\dots\big).
\end{equation*}
As $f$, $b$ and $A$ do not depend on $v$, only the first sum contributes to the divergence:
\begin{equation*}
       \diver\mathcal X=(\Delta_xf)\,\dV_h .
\end{equation*}
We integrate over the closed manifold $M$, that is, we test with the function one. With
\eqref{leaflap}
\begin{equation*}
      0=\int_M\diver\mathcal X\ge2m\int_M\delta^{-m-2}\,\dV_h\ge0 .
\end{equation*}
The measure $\delta^{-m-2}\dV_h$ is defined on $M$, because $\delta^{-m-2}$ is multiplied by
$B^{-n}$. We conclude that $\delta=\infty$ almost everywhere.
\end{proof}

\subsection{The case \texorpdfstring{$q>0$}{q>0}}\label{ss:qpositive}
\begin{prop}\label{positiveq}
Theorem~\ref{main} holds in the case \eqref{top} with $q>0$.
\end{prop}
\begin{proof}
By Lemma~\ref{affine} we may assume that the affine arrays $\mathsf U_h$ exist. By
Corollary~\ref{uniformbounds} the factors $\lambda_f$ are uniformly bounded, so
Proposition~\ref{almost} applies. We show that this situation is impossible.

Consider the chain of plaques of Lemma~\ref{contract}. Its holonomy maps the interval $\mathsf T$
into itself and has a fixed point. We use one Walker chart at $\mathsf T$, center $u$ at the fixed
point, and shrink $\mathsf T$. Then the holonomy is a map $U$ of $\mathsf T$ into itself with
$U(0)=0$ and $U'\le a<1$. By \eqref{globalpowers} the corresponding change of charts satisfies
\begin{equation*}
          B(u)=U'(u)^{-1/q}\ge b_*>1\qquad\text{on }\mathsf T .
\end{equation*}
The leaf of the fixed point itself may belong to the null set in Proposition~\ref{almost}. But by
Fubini's theorem there is $u_0\in\mathsf T$ whose leaf $N$ satisfies $\mathsf Q\cong\R^m$, because
this property only depends on the leaf.

Put $u_j=U^j(u_0)$ and $B_j=\prod_{i<j}B(u_i)\ge b_*^{\,j}$. We run through the chain infinitely
often, starting at $u_0$, and lift the path to the universal cover of $N$. Let $p_j$ be the point
reached after $j$ circuits. Each circuit runs through the same finite chain of relatively
compact boxes and can be chosen with uniformly bounded auxiliary length. At $p_j$ the
change from the continued chart to the original chart multiplies screen lengths and
$\rho$ by $B_j$. Thus the continued $\rho$ is comparable to $B_j^{-1}$ there. Since
$\dd\log\rho=\beta$ along the leaf and $\beta$ is bounded, the same estimate holds
throughout the next circuit. Measuring screen length with $h=\rho^2g$ gives
\begin{equation}\label{geomseries}
      \rho(p_j)\asymp B_j^{-1},\qquad|x(p_{j+1})-x(p_j)|\le\text{length}_x\le C\,B_j^{-1} .
\end{equation}
Thus the projection of the path to $\mathsf Q\cong\R^m$ has finite Euclidean length, and it
converges to a point of $\mathsf Q$. Over a neighborhood of this point there is a section of $\wt
N\to\mathsf Q$, and $\rho$ is bounded below on it. By \eqref{rhobound} $\rho$ is bounded below on
all generators over this neighborhood. For large $j$ the point $p_j$ lies on such a generator. This
contradicts $\rho(p_j)\to0$.
\end{proof}

\section{The remaining case and the end of the proof}\label{sec:periods}

It remains to treat \eqref{top} with $q=0$. By \eqref{globalpowers} this means $d=\kappa=0$, so we
have type II with $m\ge2$. In the normalized charts of Section~\ref{ss:weylnorm} $A=0$, $b=b(u)$, and the
trace-free Hessian $(\pa^2F)^\circ$ depends on $u$ only and has norm one. Moreover $t=1$, $K=B^2$,
$p=2$. The one-form $\alpha=\dd u$ is closed and nowhere zero, and
\begin{equation}\label{alphainv}
       f^*\alpha=\alpha\qquad(f\in G).
\end{equation}
The one-form $\beta=\dd\log\rho+\frac12b\,\dd u$ is closed too, because $b$ depends on $u$ only. We
compare the periods of these two forms. The period group of $\alpha$ may be dense in $\R$.

On the universal cover $\wt M$ of $M$ write $\alpha=\dd s$ and $\beta=\dd w$. Let $l$ be the null
field with $\alpha(l)=1$ from the proof of Lemma~\ref{minimal}. Its lift to $\wt M$ is complete, and
its flow increases $s$ with unit speed. This gives a product decomposition
\begin{equation}\label{product}
      \wt M\cong\R\times s^{-1}(0).
\end{equation}
Hence each level of $s$ is connected and simply connected, and it is the universal cover of a leaf
of $\cF$. A deck transformation $\gamma$ of $\wt M\to M$ satisfies
\begin{equation*}
       s\circ\gamma=s+a_\gamma,\qquad w\circ\gamma=w+c_\gamma .
\end{equation*}
On a level of $s$ the function $e^w$ is a constant multiple of a continued function $\rho$, since
$\beta=\dd\log\rho$ on leaves. We measure the transverse length of paths in the levels, that is, the
length of their $x$-components, with $e^{2w}g$. A deck transformation $\gamma$ multiplies this
length by $e^{c_\gamma}$.

\begin{lemma}\label{periodchar}
There is $b_*\in\R$ such that $c_\gamma=b_*a_\gamma$ for all deck transformations $\gamma$.
\end{lemma}
\begin{proof}
A closed one-form without zeros on a closed manifold is not exact. Therefore there is $\gamma_0$
with $a_0=a_{\gamma_0}>0$. Put $b_*=c_{\gamma_0}/a_0$. If the claim fails, there is $\eta$ with
$c_\eta-b_*a_\eta=-\eps<0$, if necessary after replacing $\eta$ by $\eta^{-1}$. Let $n_j=\lfloor
ja_\eta/a_0\rfloor$ and define
\begin{equation*}
     \eta_0=1,\qquad\eta_{j+1}=\eta_j\,\eta\,\gamma_0^{-(n_{j+1}-n_j)} .
\end{equation*}
Since $\gamma\mapsto a_\gamma$ and $\gamma\mapsto c_\gamma$ are homomorphisms,
\begin{equation}\label{etaj}
      a_{\eta_j}=ja_\eta-n_ja_0\in[0,a_0),\qquad c_{\eta_j}=jc_\eta-n_jb_*a_0=-\eps j+b_*a_{\eta_j}\le C-\eps j .
\end{equation}
The increments $\eta_j^{-1}\eta_{j+1}$ take only finitely many values. We do not assume that the
deck group is commutative.

Let $z(\sigma)$ be an integral curve of the lift of $l$, parametrized by $s(z(\sigma))=\sigma$. For
any $s_*\in\R$ the points
\begin{equation*}
        P_j=\eta_j\,z(s_*-a_{\eta_j})
\end{equation*}
lie on the level $s=s_*$, and $w(P_j)=w(z(s_*-a_{\eta_j}))+c_{\eta_j}\to-\infty$.

\emph{Case 1. There is a sequence $f_i\in G$ with $\min_M\lambda_{f_i}\to0$.} Take $p_*$ as in
Lemma~\ref{minimal}(1), a lift $\wh p_*$ of $p_*$ and $s_*=s(\wh p_*)$. The level $s=s_*$ is
connected. For each point $P$ on it we integrate $\beta=\dd w$ along a path in the level and get
$w(P)-w(\wh p_*)\ge0$. This contradicts $w(P_j)\to-\infty$.

\emph{Case 2. There is no such sequence.} Then the factors $\lambda_f$ are bounded below, uniformly
in $f\in G$, and also above, since $\lambda_{f^{-1}}\circ f=\lambda_f^{-1}$. By
Proposition~\ref{almost} there is $s_*$ such that the space of generators $\mathsf Q$ of the level
$s=s_*$ is diffeomorphic to $\R^m$ by $x$. We claim that $P_j$ and $P_{j+1}$ can be joined in this
level by a path of transverse length at most $C'e^{-\eps j}$. Put $A_j=\eta_j^{-1}\eta_{j+1}$. The
points
\begin{equation*}
       z(s_*-a_{\eta_j})\qquad\text{and}\qquad A_j\,z(s_*-a_{\eta_{j+1}})
\end{equation*}
lie on the same level. Deck transformations commute with the lifted flow of $l$. Hence, in the
product \eqref{product}, the second components of these points are a fixed point and one of finitely
many points. We join them in $s^{-1}(0)$ by finitely many paths and transport these paths with the
flow for times in a bounded interval. This gives paths of bounded transverse length. We apply
$\eta_j$, which multiplies this length by $e^{c_{\eta_j}}\le e^{C-\eps j}$. The endpoints become
$P_j$ and $\eta_{j+1}z(s_*-a_{\eta_{j+1}})=P_{j+1}$.

It follows that the projections of the $P_j$ to $\mathsf Q\cong\R^m$ converge. Over a neighborhood
of the limit there is a section of the projection to $\mathsf Q$, and $w$ is bounded below on it. By
Lemma~\ref{minimal}(2) the oscillation of $w$ along generators is at most $2\log\Lambda_0$. Hence
$w(P_j)$ is bounded below for large $j$, a contradiction.
\end{proof}

\begin{proof}[End of the proof of Theorem~\ref{main}]
In the case \eqref{top} with $q=0$ Lemma~\ref{periodchar} shows that $w-b_*s$ is invariant under
deck transformations. Hence there is a smooth function $w_0$ on $M$ with
\begin{equation*}
         \beta=b_*\alpha+\dd w_0 .
\end{equation*}
By \eqref{weyllaw} and \eqref{alphainv} $\dd\log\lambda_f=\dd w_0-\dd(w_0\circ f)$. Thus
$\lambda_f\,e^{w_0\circ f-w_0}$ is constant, which means that $f$ is a homothety of $e^{2w_0}g$.
Since $M$ has finite volume, the constant is one. This shows that $\Omega=e^{w_0}$ satisfies
\eqref{scale}.

All cases are now covered. If $\Sigma=\varnothing$, we use Lemma~\ref{empty}. If
$\varnothing\ne\Sigma\ne M$, we use Section~\ref{sec:remove}. If $\Sigma=M$, the reduction at the
end of Section~\ref{sec:circle} leads to Proposition~\ref{nonpoly}, to Proposition~\ref{fibers}, or
to \eqref{top}. In the last case Proposition~\ref{positiveq} applies
when $q>0$. This includes both types in dimension three since
$q=(d+1)/\varsigma$ there. For $q=0$ we use the argument above.
The averages of Section~\ref{ss:finite} lead back to the original
manifold and to the full group $\Conf(M,[g])$.
\end{proof}

\section{Closed Brinkmann manifolds}\label{sec:brink}

We prove Theorem~\ref{brink}. This section does not depend on the previous ones. All objects are
smooth, $n\ge3$, and $(M,g)$ is a closed connected Lorentzian manifold with a parallel null vector
field $k\ne0$. Conformal maps do not have to preserve the line $\R k$. This is the main point in the
proof.

\subsection{Choice of the metric}\label{ss:brinkmetric}
The one-form $\omega=g(k,\cdot)$ is parallel, hence closed. Let
\begin{equation*}
       \Per(\omega)=\Big\{\int_c\omega:\ c\text{ a closed curve in }M\Big\}\subset\R
\end{equation*}
be its period group. It is not zero, because a primitive of $\omega$ on $M$ would have critical
points. On the universal cover we write $\omega=\dd u$. A vector field $T$ on $M$ with $\omega(T)=1$
lifts to a complete field whose flow increases $u$ with unit speed. Hence the universal cover is a
product $\R\times u^{-1}(0)$, and the levels of $u$ are connected. Deck transformations translate
$u$ by elements of $\Per(\omega)$. There are two cases.
\begin{itemize}
\item \emph{Dense case.} $\Per(\omega)$ is dense in $\R$. Then every leaf of $\ker\omega$ is dense
in $M$. We put $\Omega=1$.
\item \emph{Circle case.} $\Per(\omega)=a\Z$ with $a>0$. Then $u$ induces a fibration $\pi\colon
M\to\R/a\Z$, whose fibers are the leaves of $\ker\omega$. We put
\begin{equation}\label{brinkscale}
      \pi_*\dV_g=V(u)\,|\dd u|,\qquad\Omega=(V\circ\pi)^{-1/(n-2)} .
\end{equation}
\end{itemize}
In the second case the flow of $T$ gives local trivializations of $\pi$. Hence $V$ is smooth and
positive. In both cases put
\begin{equation*}
       h=\Omega^2g,\qquad\alpha=h(k,\cdot)=\Omega^2\omega .
\end{equation*}

\begin{lemma}\label{brinkparallel}
We have $\nabla^hk=0$. In the circle case let $s$ be the parameter with $\dd s=V^{-2/(n-2)}\dd u$.
Then
\begin{equation}\label{brinkvol}
       \alpha=\pi^*\dd s,\qquad\pi_*\dV_h=|\dd s| .
\end{equation}
\end{lemma}
\begin{proof}
Since $k\Omega=0$, $k$ is a Killing field of $h$. Since $\dd\Omega\wedge\omega=0$, $\alpha$ is
closed. The symmetric part of $\nabla^h\alpha$ is $\frac12\Lie_kh=0$, and the skew part is
$\frac12\dd\alpha=0$. In the circle case $\alpha=\Omega^2\,\pi^*\dd u=\pi^*\dd s$, and
$\pi_*\dV_h=V^{-n/(n-2)}\,V\,|\dd u|=V^{-2/(n-2)}|\dd u|=|\dd s|$.
\end{proof}

\subsection{Conformal vector fields}\label{ss:brinkfields}
\begin{lemma}\label{brinkfields}
Every conformal vector field $Y$ on $M$ is a Killing field of $h$, commutes with $k$, and has
constant product $h(k,Y)$.
\end{lemma}
\begin{proof}
All derivatives refer to $h$. Write $\Lie_Yh=2\chi h$, $f=h(k,Y)$ and $Z=[k,Y]=\nabla_kY$. For a
vector $U$
\begin{equation*}
     Uf=h(k,\nabla_UY)=2\chi\,h(k,U)-h(\nabla_kY,U).
\end{equation*}
Hence
\begin{equation}\label{Zf}
     Z=2\chi k-\grad f,\qquad kf=0 .
\end{equation}
The second equation holds because $h(k,\nabla_kY)=\chi h(k,k)=0$.

\emph{Step 1. $\grad f$ is a multiple of $k$.} Since $\Lie_Zh=[\Lie_k,\Lie_Y]h=2(k\chi)h$, the
divergence of $Z$ is $n\,k\chi$. By \eqref{Zf} it is also $2k\chi-\Delta f$. This gives $\Delta
f=-(n-2)\,k\chi$. We integrate by parts, using $\diver k=0$ and $kf=0$:
\begin{equation*}
   \int_Mh(\grad f,\grad f)\,\dV_h=-\int_Mf\,\Delta f\,\dV_h=(n-2)\int_Mf\,k\chi\,\dV_h=-(n-2)\int_M\chi\,kf\,\dV_h=0 .
\end{equation*}
By \eqref{Zf} $\grad f\in k^\perp$, where $h$ is positive semidefinite with radical $\R k$. Thus the
integrand is nonnegative. Hence it vanishes, and $\grad f$ is a multiple of $k$.

\emph{Step 2. $Z=ck$ with a constant $c$.} By Step 1 and \eqref{Zf} $Z=ck$ with a function $c$.
Since $Z$ is conformal, $\Lie_{ck}h=\dd c\otimes\alpha+\alpha\otimes\dd c$ is a multiple of $h$. Its
rank is at most two and $n\ge3$. Therefore it is zero, and $\dd c=0$. Now \eqref{Zf} reads
\begin{equation}\label{dfchi}
       [k,Y]=ck,\qquad\dd f=(2\chi-c)\,\alpha .
\end{equation}

\emph{Step 3. The dense case.} By \eqref{dfchi} $f$ is constant on the leaves of $\ker\alpha$, which
are dense. Hence $f$ is constant and $2\chi=c$ is constant. From $\int_M\diver
Y\,\dV_h=n\chi\vol_h(M)=0$ we get $\chi=c=0$.

\emph{Step 4. The circle case.} By \eqref{dfchi} $f=f_0\circ\pi$ and $2\chi=f_0'\circ\pi+c$, where
the prime is $\dd/\dd s$. Write $\chi=\chi_0\circ\pi$. By \eqref{brinkvol} $Y$ projects to
$f_0\pa_s$. For every smooth function $\varphi$ on the circle
\begin{equation*}
    \int n\chi_0\,\varphi\,|\dd s|=\int_M(\varphi\circ\pi)\diver Y\,\dV_h=-\int_MY(\varphi\circ\pi)\,\dV_h=-\int f_0\,\varphi'\,|\dd s| .
\end{equation*}
This means $n\chi_0=f_0'=2\chi_0-c$. As $n>2$, $\chi_0$ is constant. Its integral is $\frac1n\int
f_0'|\dd s|=0$. Hence $\chi_0=0$, $c=0$ and $f_0$ is constant.
\end{proof}

\subsection{Proof of Theorem~\ref{brink}}\label{ss:brinkproof}
Let $f\in\Conf(M,[g])$. The field $Y=f_*k$ is conformal, since its flow is conjugate to that of $k$.

\emph{Step 1. $Y=f_*k$ is parallel for $h$.} By Lemma~\ref{brinkfields} $h(k,Y)$ is constant. If it
is zero, then $Y=ck$, since two orthogonal null vectors are proportional. As in Step 2 above $c$ is
constant. If $h(k,Y)\ne0$, put $\eta=h(Y,\cdot)$. The distribution $\ker\eta=f_*(\ker\alpha)$ is
integrable, so $\dd\eta$ vanishes on $\ker\eta\times\ker\eta$. Moreover Lemma~\ref{brinkfields}
gives
\begin{equation*}
      \iota_k\,\dd\eta=\Lie_k\eta-\dd\big(h(k,Y)\big)=h([k,Y],\cdot)=0 .
\end{equation*}
Since $k\notin\ker\eta$, it follows that $\dd\eta=0$. By the Killing equation the symmetric part of
$\nabla^h\eta$ is zero as well. Thus $Y$ is parallel.

\emph{Step 2. The conformal factors.} Write $f^*h=\lambda^2h$.

(a) Suppose there is some $f_1\in\Conf(M,[g])$ such that $Y=(f_1)_*k$ is not proportional to $k$ at
some point. Then $h(k,Y)$ is a nonzero constant. By Step 1 the fields $f_*k$ and $f_*Y=(ff_1)_*k$
are both parallel. Hence the left side of
\begin{equation*}
        h(f_*k,f_*Y)\circ f=\lambda^2\,h(k,Y)
\end{equation*}
is constant, and $\lambda$ is constant. Comparing volumes we get $\lambda=1$.

(b) Otherwise $f_*k=c_fk$ with a constant $c_f\ne0$ for every $f$. Then
$f^*\alpha=(\lambda^2/c_f)\alpha$. As $\alpha$ is closed, $\dd\lambda\wedge\alpha=0$. Therefore
$\lambda$ is constant on the leaves of $\ker\alpha$. In the dense case $\lambda$ is constant, hence
$\lambda=1$. In the circle case $\lambda=\lambda_0\circ\pi$, and $f$ induces a diffeomorphism
$\mathsf F$ of the circle. By \eqref{brinkvol}, comparing the forms and the volumes of inverse
images of arcs,
\begin{equation*}
       \mathsf F'=\frac{\lambda_0^2}{c_f},\qquad|\mathsf F'|=\lambda_0^n .
\end{equation*}
It follows that $\lambda_0^{n-2}=|c_f|^{-1}$ is constant, and again $\lambda=1$.

In all cases $f\in\Isom(M,h)$. Conversely $\Isom(M,h)\subset\Conf(M,[g])$, since $h\in[g]$. By
Lemma~\ref{brinkparallel} $\nabla^hk=0$.\qed

\subsection{Finite covers and examples}\label{ss:brinkexamples}
\begin{cor}\label{finbrink}
Let $M$ be a closed connected manifold of dimension $n\ge3$ with a smooth Lorentzian conformal class
$[g]$. If the pullback of $[g]$ to some finite cover contains a Brinkmann metric, then
$\Conf(M,[g])$ preserves a smooth metric in $[g]$.
\end{cor}
\begin{proof}
We may assume that the cover is connected, of degree $d$. The group $\pi_1(M)$ is finitely
generated, so it has finitely many subgroups of index $d$. Their intersection is a characteristic
subgroup of finite index. The corresponding cover $M'\to M$ is regular and factors through the given
one. Hence the conformal class on $M'$ contains a Brinkmann metric. By Theorem~\ref{brink}
$\Conf(M')$ preserves a metric $h'$ in this class. In particular the deck group preserves $h'$, so
$h'$ descends to a metric $h$ on $M$ in the class $[g]$. Every $f\in\Conf(M,[g])$ lifts to $M'$, and
the lift preserves $h'$. This proves that $f$ preserves $h$.
\end{proof}

The corollary applies to a metric with a parallel null line bundle whose induced connection has
finite holonomy.

\begin{example}\label{torus}
On the torus $\R^n/\Z^n$ with coordinates $(u,v,x^1,\dots,x^{n-2})$ let
\begin{equation*}
      g=2\,\dd u\,\dd v+\sum_i(\dd x^i)^2+F(x^1)\,\dd u^2,
\end{equation*}
where $F\not\equiv0$ is a smooth function on $\R/\Z$ with support in a proper closed arc. Here
$k=\pa_v$ is parallel, $\omega=\dd u$ and $V=1$. By \eqref{brinkscale} $\Omega=1$, and
Theorem~\ref{brink} gives $\Conf(M,[g])=\Isom(M,g)$. We have $R_{u1u1}=-\frac12F''$. For $n\ge4$ the
trace-free part of $(R_{uiuj})$ is a part of the Weyl tensor. For $n=3$ the Cotton tensor has the
component $C_{u1u}=-\frac12F'''$. Thus $g$ is not locally conformally flat, although it is flat on
an open set.
\end{example}

\begin{remark}\label{connected}
Theorem~\ref{main} is false for manifolds that are not connected, if local conformal flatness is
required on all components. Use the metric formula of Example~\ref{torus} with
$F(x^1)=\sin(2\pi x^1)$, dropping the support condition. This gives a real analytic
torus that is not locally conformally flat. Let the second component be
$\{x\in\R^{2,n}\setminus0:\ip xx=0\}/\R_{>0}\cong S^1\times S^{n-1}$ with its flat conformal
structure. A Lorentz boost in $O(2,n)$ with $x_0\mapsto e^sx_0$ for a null vector $x_0$ fixes the
class of $x_0$, and its conformal factor there is $e^{-s}\ne1$. By \eqref{scale} no invariant metric
exists near this point. We extend the boost by the identity on the torus and obtain an essential
conformal map.
\end{remark}

\section*{Use of AI}
ChatGPT was used during the preparation of this manuscript. We have verified
all AI-produced contents, and take the full responsibility for  this work.

\raggedbottom

\end{document}